\documentclass{wsbart/wsbart}
\usepackage{lmodern}
\usepackage{amsmath,amssymb,amsthm,mathtools,bm,stmaryrd}
\usepackage{IEEEtrantools}
\usepackage{booktabs,microtype,dsfont}
\usepackage{xurl}
\usepackage{needspace}
\usepackage[maxnames=99,style=trad-plain,backend=biber,isbn=false,
uniquename=init]
{biblatex}

\DeclareSourcemap{
  \maps[datatype=bibtex]{
    \map[overwrite]{
      \step[fieldsource=eprinttype, match=\regexp{\Aarxiv\Z}, replace={arXiv}]
      \step[fieldsource=eprint, final]
      \step[fieldset=url, null]
    }
    \map[overwrite]{
      \step[fieldsource=title,
        match=\regexp{\bHamiltonian\b},
        replace=\regexp{\{Hamiltonian\}}]
    }
  }
}

\DeclareRedundantLanguages{English}{english}

\usepackage{titling}
\predate{}
\postdate{}

\usepackage{changes}
\definechangesauthor{wsb}
\definechangesauthor{ywb}

\renewcommand{\mathbb}{\mathds}

\renewcommand{\le}{\leqslant}
\renewcommand{\ge}{\geqslant}

\newtheorem{thm}{Theorem}
\newtheorem{prop}[thm]{Proposition}
\newtheorem{lem}[thm]{Lemma}
\newtheorem{cor}[thm]{Corollary}
\theoremstyle{definition}

\newtheorem*{defn*}{Definition}
\newtheorem{innertextassu}{Assumption}
\newenvironment{textassu}[1]
  {\renewcommand\theinnertextassu{#1}\innertextassu}
  {\endinnertextassu}
\theoremstyle{remark}
\newtheorem{rem}[thm]{Remark}

\newcommand{\R}{\mathbb R}
\newcommand{\T}{\mathbb T}
\newcommand{\X}{\mathcal X}
\newcommand{\vect}[1]{\bm{#1}}
\newcommand{\x}{\bm{x}}

\DeclareMathOperator{\Expect}{\mathbb E}
\DeclareMathOperator{\Law}{\mathcal L}
\DeclareMathOperator{\Osc}{Osc}
\DeclareMathOperator{\Var}{Var}
\newcommand{\dd}{\mathop{}\!\mathrm{d}}
\newcommand{\adjustbin}{\negmedspace{}}
\newcommand{\Id}{\mathrm{Id}}

\newcommand{\tr}{\operatorname{tr}}
\newcommand{\one}{\mathbf 1}
\newcommand{\cP}{\mathcal P}

\newcommand{\Dcoer}{\Delta_F^-}
\newcommand{\Dup}{\Delta_F^+}
\newcommand{\Drel}{\Delta_{\mathrm{rel}}}
\newcommand{\Dent}{\Delta_{\mathrm{ent}}}
\newcommand{\bd}{\mathrm b}
\newcommand{\qd}{\mathrm q}
\title{Turnpike-type chaoticity\\for mean-field Schrödinger problems}
\author{Songbo Wang and Wenbin Yan}
\affil{CEREMADE, Université Paris-Dauphine, Université PSL, Paris, France}
\date{}
\datefootnote{\today}

\begin{document}
\maketitle

\begin{abstract}
We study the long-time behavior of optimal $N$-particle bridges for the
mean-field
Schr\"odinger problem.
We prove a quantitative form of turnpike-type chaoticity.
Up to a finite-particle error, the influence of endpoint correlations
decays exponentially with distance from the endpoints.
For symmetric endpoint laws, chaos propagates uniformly in time if the
relative entropy per particle vanishes at both endpoints as $N\to\infty$.
If the relative entropy per particle stays bounded at both endpoints,
chaos still emerges at times whose distances from both endpoints tend
to infinity with $N$.
Our estimates cover flat convexity, displacement convexity, and mild
flat semiconvexity.
At equilibrium, the ergodic corrector yields a free energy structure.
Under a mean-field Polyak--\L ojasiewicz inequality and suitable regularity,
the decay exponent can approach the free energy dissipation rate as $N$
grows.
Both estimates rely on first-order functional inequalities, which we
transfer from the mean-field limit to the particle system by extending
conditional approximation to nonpairwise functionals.
\end{abstract}

\setcounter{tocdepth}{1}
\tableofcontents

\section{Introduction}
\label{sec:intro}

How do many independent diffusing particles most likely evolve between
two prescribed distributions at times $0$ and $T > 0$?
Let $\X$ be the state space ($\X = \T^d$ or $\R^d$), let $m_0$ and $m_T$
be the two distributions on $\X$, and let $R$ be the law of Brownian
motion with generator $\Delta$ and initial law $m_0$ on $[0,T]$.
By Sanov's theorem, the most likely evolution is the path law $P$ that
minimizes the relative entropy
\[
\mathcal{H}(P\vert R) = \int \log \frac{\dd P}{\dd R}\dd P
\]
among all path laws satisfying $P_0 = m_0$ and $P_T = m_T$,
where $P_t$ is the marginal distribution at time
$t$~\cite{Schroedinger1931,Schroedinger1932}.
This is the classical Schr\"odinger problem, surveyed
by~\textcite{LeonardSurvey}.
By Girsanov's theorem (see~\cite{ChenGeorgiouPavonControl}),
if $P_0 = m_0$ and $\mathcal{H}(P\vert R) < \infty$,
then $2\mathcal{H}(P\vert R)$ equals the quadratic drift cost
$\frac12\Expect\int_0^T{\lvert b_t\rvert^2}\dd t$ for the dynamics
\[
\dd X_t = b_t\dd t + \sqrt2\dd B_t.
\]
Adding a running cost $F_t$ on probability measures gives the mean-field
Schr\"odinger problem
\begin{equation}
\label{eq:mf-schrodinger}
\inf_{P_0=m_0,\,P_T=m_T} \biggl\{2\mathcal{H}(P\vert R) + \int_0^T F_t(P_t)\dd
t\biggr\}.
\end{equation}
Via semiduality, \eqref{eq:mf-schrodinger} is related to mean-field control,
where the terminal constraint $P_T = m_T$ replaces a conventional terminal
cost.
For background on mean-field control, see~\cite[Chapter~6]{CarmonaDelarueMFG1}.

For the $N$-particle problem, write $\x = (x^1,\dots,x^N)$ for a
configuration in $\X^N$, $[N] = \{1,\dots,N\}$, and $\nu^{\otimes N}$
for the $N$-fold product of a probability measure $\nu$.
Given endpoint laws $m_0^N$ and $m_T^N$ on $\X^N$, we seek
\begin{equation}
\label{eq:ps-schrodinger}
\inf_{P_0^N=m_0^N,\,P_T^N=m_T^N} \biggl\{2\mathcal{H}(P^N\vert R^{\otimes N})
+ N\int_0^T \Expect_{\vect X\sim P_t^N}[F_t(\mu_{\vect X})]\dd t\biggr\},
\end{equation}
where $P^N$ is a path law on $\X^N$ with marginal distribution $P_t^N$ at time
$t$, and the empirical measure of $\x$ is defined by
$\mu_{\x} = \frac1N\sum_{i\in[N]}\delta_{x^i}$.
If $m_0^N$ and $m_T^N$ are chaotic with limiting marginals $m_0$ and $m_T$,
we expect the minimizer of~\eqref{eq:ps-schrodinger} for large $N$ to
approximate $N$ independent copies of the minimizer
of~\eqref{eq:mf-schrodinger}.

In the classical initial value problem, propagation of chaos means that
chaoticity at $t = 0$ persists in the large-$N$ limit
(see~\textcite{KacFoundations} and~\textcite{SznitmanPOC}).
Here both endpoint laws are fixed, so chaos must propagate from $t = 0$
and $t = T$ into the interior of $[0,T]$.

For fixed $T$, the drift representation casts~\eqref{eq:ps-schrodinger}
as a cooperative $N$-particle control problem with terminal marginal
constraints.
For related McKean--Vlasov dynamics,
\textcite{HernandezTangpiMFSP} use terminal penalization and propagation
of chaos for forward-backward systems to study particle approximations.
Here both endpoint constraints prescribe the full joint laws.
For McKean--Vlasov transport with a marginal constraint $X_T^i \sim m_T$
on each particle, the optimal cost converges~\cite{HernandezTangpiOTMV}.
For general mean-field control problems, relaxed controls yield a
qualitative limit theorem~\cite{LackerLimitTheory}.
Smoothness of the limiting value function gives quantitative rates on
$[0,T]$
\cite{GPWRateConvergence,CardaliaguetSouganidisRegularity,CJMSPSharpConvergence}.
Rates for the value function also hold without uniqueness or stability
of the limiting minimizers~\cite{DDJOptimal}.
Smooth terminal costs and independent initial conditions yield sharp
local estimates for propagation of chaos~\cite{ArneseLackerSharp}.
These arguments rely on finite-horizon stability, and the bounds
deteriorate as $T \to \infty$.

Little is known about the convergence of~\eqref{eq:ps-schrodinger}
to~\eqref{eq:mf-schrodinger} over long horizons.
In dissipative control problems, optimal trajectories typically stay close
to a steady state throughout $[0,T]$ except near $t = 0$ and $t = T$.
This turnpike property is well established for finite-dimensional nonlinear
control problems~\cite{TrelatZuazuaTurnpike} and for linear and generalized
Schr\"odinger bridges
\cite{ConfortiSecondOrder,ConfortiTamaniniDerivative,CCGLongTime}.
For a McKean--Vlasov reference diffusion with a uniformly convex pair
potential, displacement convexity of the free energy yields a similar
result~\cite{BCGLMeanFieldSchroedinger}.
Long-time convergence and exponential turnpike estimates for monotone
mean-field game systems are established in~\cite{CLLPLongTime,CLLPNonlocal}
and~\cite{PorrettaTurnpike} via duality and Riccati stabilization,
and an ergodic limit is analyzed via the master
equation~\cite{CardaliaguetPorrettaLongTime}.
There is also recent work on diffusion stabilization in mild nonmonotonicity
regimes~\cite{CirantPorrettaMildNonmonotonicity} and a coupling method
exploiting the ergodicity of the uncontrolled
dynamics~\cite{ConfortiCouplReflControlDiffusion},
including turnpike estimates for weakly interacting mean-field
games~\cite{CCDETurnpike}.

For a smooth minimizer of~\eqref{eq:mf-schrodinger} with marginals $m_t$
and drift $-\nabla u_t$, the formal optimality conditions couple the
Hamilton--Jacobi--Bellman and Fokker--Planck equations between $m_0$ and
$m_T$:
\[
\begin{cases}
-\partial_t u_t
= \Delta u_t - \frac12\lvert\nabla u_t\rvert^2 + \delta F_t(m_t,\cdot),\\
 \partial_t m_t = \Delta m_t + \nabla\cdot(m_t\nabla u_t),
\end{cases}
\]
where $\delta F_t$ is the flat derivative of $F_t$ with respect to the measure
argument.
This system also arises in mean-field control and potential mean-field
games.
Since the fixed-horizon estimates deteriorate as $T \to \infty$,
splicing them cannot yield a bound uniform in $T$.
For McKean--Vlasov initial value problems, uniform-in-time propagation
of chaos relies on relative entropy dissipation along the forward
dynamics~\cite{ulpoc,crmfl}.
In~\eqref{eq:ps-schrodinger}, however, the optimal drift anticipates the
terminal constraint, and the marginal entropy typically increases near
$t = T$.

We compare the optimal $N$-particle bridge with the mean-field reference
law over the entire interval $[0,T]$.
We call the resulting relaxation \emph{turnpike-type chaoticity}.
Away from the endpoints, the joint law approaches the moving product law
$m_t^{\otimes N}$ with a rate and an error independent of $N$ and $T$.
Let $P_{\mathrm{ref}}$ satisfy the first-order
optimality conditions of~\eqref{eq:mf-schrodinger},
with marginals $m_t = P_{\mathrm{ref},t}$,
and let $P_{\mathrm{opt}}^N$ be a minimizer of~\eqref{eq:ps-schrodinger},
with marginals $m_t^N = P_{\mathrm{opt},t}^N$.
Under suitable conditions on $m_t$ and $F_t$, we prove
\begin{equation}
\label{eq:intro-turnpike}
\mathcal{H}(m_t^N\vert m_t^{\otimes N})
\le C\bigl(e^{-ct}\mathcal{H}(m_0^N\vert m_0^{\otimes N})+e^{-c(T-t)}
\mathcal{H}(m_T^N\vert m_T^{\otimes N})+1\bigr),
\end{equation}
for all large enough $T$ and all $t \in [0,T]$,
with $C,c > 0$ independent of $N$ and $T$.

Suppose that both endpoint laws are symmetric.
If their relative entropies with respect to the corresponding product laws
are $o(N)$, then~\eqref{eq:intro-turnpike} and the superadditivity of
relative entropy yield propagation of chaos uniformly in time:
for every fixed $k$, the relative entropy of the $k$-particle marginal
with respect to $m_t^{\otimes k}$ tends to zero uniformly in $t$.
If both endpoint relative entropies are $O(1)$,
this marginal bound is $O(k/N)$ throughout the interval.
Even if the endpoint relative entropies are only $O(N)$,
we obtain the same $O(k/N)$ bound whenever
$\min\{t,T-t\}\ge c^{-1}\log N$.
Thus chaos can arise in the bulk even when the particles are strongly
correlated at both endpoints.

To prove~\eqref{eq:intro-turnpike}, we change the reference law
in~\eqref{eq:ps-schrodinger} from $R^{\otimes N}$ to
$P_{\mathrm{ref}}^{\otimes N}$.
Up to an additive constant independent of $P^N$, the objective becomes
\[
2 \mathcal{H}(P^N \vert P_{\mathrm{ref}}^{\otimes N}) + N \int_0^T
\Expect_{\vect X \sim P_t^N} [F_t(\mu_{\vect X} \vert m_t)] \dd t,
\]
where, with the duality pairing $\langle f, \mu \rangle = \int f \dd \mu$,
\[
F_t(\nu \vert m_t)
\coloneqq F_t(\nu) - F_t(m_t) - \langle \delta F_t(m_t, \cdot), \nu - m_t
\rangle.
\]
We call $F_t(\nu \vert m_t)$ the modulated interaction.
The first-order optimality condition for $P_{\mathrm{ref}}$ cancels the
linear variation of $F_t$ at $m_t$.
Both $F_t(\nu \vert m_t)$ and its first variation vanish at $\nu = m_t$,
as in the modulated free energy method
(see, e.g., \cite{SerfatyME,BJWMFE,BJWAttractive}).

We next express the bridge problem in terms of the marginal flow
$\nu_t^N = P_t^N$ and its relative velocity.
Let $v_t$ be the current velocity of the reference flow, so that
\[
\partial_t m_t + \nabla \cdot (m_t v_t) = 0.
\]
For a vector field $b$ on $\X$, write $b^{\oplus N}$ for its direct sum,
$b^{\oplus N}(\x) = (b(x^1), \dots, b(x^N))$.
The product law $m^{\otimes N}_t$ moves with velocity $v^{\oplus N}_t$.
The velocity $w^N_t$ of $\nu_t^N$ relative to this flow satisfies
\[
\partial_t \nu_t^N + \nabla \cdot\bigl(\nu_t^N(v^{\oplus N}_t + w^N_t)\bigr)
= 0.
\]
Following the variational formulation of generalized Schr\"odinger
bridges~\cite{GLRGeneralizedSchroedinger,CCGLongTime},
we reduce~\eqref{eq:ps-schrodinger} to minimizing the relative action
\begin{equation}
\label{eq:intro-action}
\int_0^T \biggl(\frac12 \int {\lvert w^N_t \rvert^2}\dd \nu_t^N + \frac12
\mathcal{I}(\nu_t^N \vert m^{\otimes N}_t) + N \Expect_{\vect X \sim \nu_t^N}
[F_t(\mu_{\vect X} \vert m_t)] \biggr) \dd t
\end{equation}
over pairs $(\nu_t^N, w_t^N)$ connecting $m_0^N$ to $m_T^N$,
where $\mathcal{I}(\nu \vert \nu') = \int {\lvert \nabla \log(\dd \nu / \dd
\nu') \rvert^2} \dd \nu$
denotes the relative Fisher information.

The $N$-particle effective potential is
\[
\nu^N \mapsto \frac12 \mathcal{I}(\nu^N \vert m_t^{\otimes N})
+ N \Expect_{\nu^N} [F_t(\mu_{\vect X} \vert m_t)].
\]
Its mean-field counterpart is
\[
\nu \mapsto \frac12 \mathcal{I}(\nu \vert m_t) + F_t(\nu \vert m_t).
\]
As in finite-dimensional control, the quadratic cost of $w_t^N$ is the
kinetic energy.
Coercivity of the $N$-particle effective potential and a logarithmic
Sobolev inequality for $m_t$ yield exponential relaxation in the interior
of $[0,T]$, as in~\eqref{eq:intro-turnpike}.
The argument uses only first-order derivatives in the measure variable.
It covers flat convexity (convexity along linear mixtures of measures),
mild flat semiconvexity, and displacement convexity (convexity along
transport interpolations).
The $\Gamma_2$ approach of~\textcite{BCGLMeanFieldSchroedinger} requires
second-order derivatives and more restrictive assumptions on the costs.

The exponent $c$ in~\eqref{eq:intro-turnpike} is usually not sharp.
For an autonomous cost $F_t = F$ and an equilibrium reference $m_t = m_*$,
we refine the estimate using the modulated free energy
$\mathcal F_* (\nu) = \mathcal H(\nu \vert m_*) + \chi(\nu \vert m_*)$,
where we define $\chi(\nu \vert m_*)$ from $\chi$ as we defined
$F_t (\nu \vert m_t)$.
The corrector $\chi$ solves a stationary Hamilton--Jacobi equation on
the space of measures and serves as the value function of a related
ergodic control problem.
At equilibrium the effective potential equals half the squared norm
of the Wasserstein gradient of $\mathcal F_*$, where
$D\mathcal F_* (\nu,x) = \nabla_x \delta \mathcal F_* (\nu,x)$.
That is,
$\frac12 \mathcal{I}(\nu \vert m_*) + F(\nu \vert m_*) = \frac12 \lVert
D\mathcal F_* (\nu,\cdot)\rVert^2_{L^2(\nu)}$.
The $N$-particle analog holds up to an error.
This gradient flow structure of~\eqref{eq:intro-action} yields two-sided
free energy relaxation along $m_t^N$ and can improve the exponent $c$
under a Polyak--\L ojasiewicz inequality.

For pairwise interactions, the conditional approximation
in~\cite{crmfl} replaces the empirical measure by conditional laws given
the preceding particles.
It transfers functional inequalities from the mean-field limit to the
particle system, including the Polyak--\L ojasiewicz inequality and the
$N$-particle coercivity estimate.
We extend this method to general nonlinear functionals.
Neither the running cost $F$ nor the ergodic corrector $\chi$ need be
pairwise, and even a pairwise $F$ can yield a nonpairwise $\chi$.
Combined with free energy relaxation, this gives turnpike rates arbitrarily
close to the mean-field dissipation rate as $N \to \infty$.
Both the relaxation estimates and the particle inequalities allow additive
errors.

By semiduality, a similar variational argument applies to mean-field
control without common noise.
Common noise breaks the time-reversal symmetry of~\eqref{eq:intro-action}.
In a companion paper~\cite{tcmfc}, we treat this case using one-sided
dissipation.

\paragraph{Organization.} Section~\ref{sec:mr} states our main results:
(i)~two relative formulations of the $N$-particle Schr\"odinger problem,
(ii)~an entropy turnpike estimate along general reference flows,
(iii)~a free energy turnpike estimate based on equilibrium references,
and (iv)~a transfer of functional inequalities from the mean-field limit to the
$N$-particle law.
Section~\ref{sec:exm} treats mildly flat semiconvex costs on $\T^d$
and displacement convex costs on $\R^d$.

In Sections~\ref{sec:relative-formulations}--\ref{sec:transfer},
we prove results (i)--(iv) from Section~\ref{sec:mr} in this order.
In Appendix~\ref{app:torus-estimates},
we construct regular stationary correctors on $\T^d$ and establish mean-field
bridge estimates.
In Appendix~\ref{app:displacement-estimates},
we prove equilibrium curvature and coercivity estimates for displacement convex
costs on $\R^d$.
In Appendix~\ref{app:finite-entropy-diffusions},
we collect lemmas for finite-entropy diffusions and their marginal flows.

\paragraph{Acknowledgments.} S.\,W. thanks Pierre Cardaliaguet and Zhenjie Ren
for fruitful discussions in 2024 on quantitative large deviation estimates for
McKean--Vlasov systems, which inspired this article.

\paragraph{AI usage.} The main ideas of this work were conceived by the authors
in March--April 2026 without the assistance of AI.
Subsequently, the authors directed AI to produce an initial draft of this
manuscript.
They then substantially revised the generated text to make it their own,
and have used AI systems to assist with checking the correctness of the
manuscript and language polishing.
The authors have carefully read and edited the material and take full
responsibility for all mathematical content.

\paragraph{Funding.} Both authors gratefully acknowledge the support of the
European Research Council (ERC) under the European Union's Horizon Europe
research and innovation program (ELISA project, grant agreement No.~101054746).
This support funded W.\,Y.'s visit to Nice upon the invitation of S.\,W. The
opinions expressed herein are solely those of the authors and do not
necessarily reflect those of the European Union or the European Research
Council Executive Agency.
Neither the European Union nor the granting authority can be held responsible
for them.
S.\,W. also gratefully acknowledges the support of the French State
administered by the French National Research Agency (ANR) under the France 2030
program, reference ANR-23-IACL-0008.

\section{Main results}
\label{sec:mr}

We state the assumptions for~\eqref{eq:mf-schrodinger}
and~\eqref{eq:ps-schrodinger} and give equivalent formulations of the
particle problem in terms of path laws and marginal flows.
We derive turnpike estimates for relative entropy along a general reference
flow and for modulated free energy at equilibrium.
Both rely on defective particle inequalities that we obtain from their
mean-field counterparts by conditional approximation.

\subsection{Schrödinger problems}
\label{sec:mr-schrodinger-problems}

Throughout, $\X$ denotes either $\T^d$ or $\R^d$.
For a metric space $Y$, $\cP_2(Y)$ denotes the space of probability measures on
$Y$ with finite second moment, equipped with the distance $W_2$.
The path space $\mathcal C([0,T];\X)$ carries the uniform
distance.
When a density exists, we identify measures with their densities.

We write $\mathcal H(\nu\vert m)$ for relative entropy, with value
$+\infty$ unless $\nu\ll m$.
For Fisher information on $\X$ or $\X^N$, we use reference measures $m$
with a density locally bounded above and locally bounded away from zero,
including Lebesgue measure.
For $\nu=fm$ we set
\[
\mathcal I(\nu\vert m)=4\int\lvert\nabla\sqrt f\rvert^2\dd m
\]
using the weak gradient, with value $+\infty$ if $\nu\not\ll m$ or
$\sqrt f\notin H^1_{\mathrm{loc}}$.
When the information is finite the relative score is
$2\nabla\sqrt f/\sqrt f$ on $\{f>0\}$, defined $\nu$-almost everywhere.
For a time-dependent reference we only use Fisher information at interior
times, where Lemma~\ref{lem:reference-properties}(i) gives a positive
$\mathcal C^1$ density.

We write $x_t$ for the value at time $t$ of a trajectory
$x_{[0,T]}\in\mathcal C([0,T];\X)$ and $x_{[s,t]}$ or $P_{[s,t]}$ for the
restriction of $x_{[0,T]}$ or $P$ to $[s,t]\subset[0,T]$.
We use boldface for elements of $\X^N$ or $\mathcal C([0,T];\X^N)$,
e.g.,\ $\x=(x^1,\dots,x^N)\in\X^N$ and $\vect X=(X^1,\dots,X^N)$.
We write $\nabla_i$ for the gradient with respect to $x^i$.
A law on $\X^N$ or $\mathcal C([0,T];\X^N)$ is symmetric if it is
invariant under permutations of the $N$ coordinates.

The data in~\eqref{eq:mf-schrodinger} and~\eqref{eq:ps-schrodinger} are the
endpoint laws $m_0,m_T\in\cP_2(\X)$ and $m_0^N,m_T^N\in\cP_2(\X^N)$
and the running costs $F_t\colon\cP_2(\X)\to\R$.
We take the infima over
$P\in\cP_2(\mathcal C([0,T];\X))$ and $P^N\in\cP_2(\mathcal C([0,T];\X^N))$,
respectively, in the effective domain of each objective.
Thus all integrals and sums must be well defined
(excluding $+\infty+(-\infty)$), and the objective must be less than
$+\infty$.

We use this convention throughout and set $\inf\varnothing=+\infty$.
In functional inequalities we use $0\cdot(+\infty)=0$.
We call a competitor finite-cost if its objective value is finite.

The first-order and second-order flat derivatives of a mean-field functional
$A\colon\cP_2(\X)\to\R$ are functions $\delta A\colon\cP_2(\X)\times\X\to\R$
and $\delta^2A\colon\cP_2(\X)\times\X^2\to\R$, Borel and integrable against
every measure in $\cP_2(\X)$ in each space variable, such that for all
$\nu,\nu'\in\cP_2(\X)$ the integrand below is continuous in $t\in[0,1]$ and
\begin{gather*}
A(\nu')-A(\nu)
=\int_0^1{\bigl\langle\delta A\bigl((1-t)\nu+t\nu'\bigr),\nu'
-\nu\bigr\rangle}\dd t,\\
\delta^2A\ \text{is\ defined\ by\ applying\ the\ same\ condition\ to\ }
\nu\mapsto\delta A(\nu,x).
\end{gather*}
The intrinsic first-order and second-order derivatives are defined by
\[
D A(\nu,x)=\nabla_x\delta A(\nu,x),\quad D^2A(\nu,x,y)
=\nabla_x\nabla_y\delta^2A(\nu,x,y).
\]

Differentiating along segments toward $\delta_x$ shows that this definition
uniquely determines $\delta A(\nu,x)$ up to a $\nu$-dependent additive constant
and, without fixing a representative of $\delta A$, determines
$\delta^2A(\nu,x,y)$ up to a sum $g_1(\nu,x)+g_2(\nu,y)$ of functions of at
most one space variable (or $g_1(\nu,x)$ once $\delta A$ is fixed).
We do not fix a normalization in the present work,
so that our assumptions on a flat derivative mean that there exists a flat
derivative with the stated properties; in particular, $DA$, $D^2A$, and
pairings of $\delta^2A(\nu)$ with zero-mass signed measures of finite second
moment in both arguments do not depend on the choice of representative.

A functional on $\cP_2(\X^N)$ is defined to have derivatives in the same way.

We denote by $\langle x\rangle_\X$ the weight $1$ on $\T^d$ and
$(1+\lvert x\rvert^2)^{1/2}$ on $\R^d$.
We denote by $M_2(\nu)=\int{\langle x\rangle_\X^2}\dd\nu$ the weighted second
moment.

\begin{textassu}{Cost}[Running costs]
\label{assu:Cost}
The functional $F_t$ is measurable in time and has first- and second-order flat
derivatives on $\cP_2(\X)$, jointly continuous in the measure and space
variables and measurable in time, satisfying the following bounds.
We assume $t\mapsto F_t(\bar\nu)\in L^1(0,T)$ for some fixed
$\bar\nu\in\cP_2(\X)$, and
\[
F_t(\nu)\le C\bigl(1+M_2(\nu)\bigr)
\]
for some $C\ge0$.
Moreover, for all $A\ge0$ there exists $C_A\ge0$ such that for all
$\nu\in\cP_2(\X)$ with $M_2(\nu)\le A$ and all $x,y\in\X$,
\[
\lvert\delta F_t(\nu,x)\rvert\le C_A\langle x\rangle_\X^2,
\quad\lvert\delta^2F_t(\nu,x,y)\rvert
\le C_A\langle x\rangle_\X^2\langle y\rangle_\X^2.
\]
\end{textassu}

Assumption~\ref{assu:Cost} does not impose any convexity,
but it ensures that the objective functionals and the flat derivatives used
below are well-defined.
Convexity-like information is introduced through the functional inequalities
below.

\subsection{Relative formulations}
\label{sec:mr-relative-formulations}

For a general flat differentiable functional $A\colon \cP_2(\X) \to \R$ and
$m\in\cP_2(\X)$, we can define the so-called \emph{Bregman divergence} of $A$
at $m$ as
\[
A(\nu\vert m) = A(\nu) - A(m) -  \langle \delta A(m,\cdot),\nu-m \rangle.
\]

We reformulate~\eqref{eq:ps-schrodinger} in two ways:
\begin{itemize}
\item as a path problem relative to independent copies of the mean-field
reference law,
\item as a control problem for the marginal flow.
\end{itemize}
Both formulations use the Bregman divergence, which generalizes the
modulated interaction $F_t(\nu\vert m_t)$ of Section~\ref{sec:intro}.
The first requires the reference law to satisfy the first-order condition
for~\eqref{eq:mf-schrodinger}.
Formally, varying the objective gives the exponential factor below,
while $a_0$ and $a_T$ arise from the two marginal constraints.

\begin{textassu}{Ref}[Mean-field reference]
\label{assu:Ref}
We assume there is a competitor $P_{\mathrm{ref}}$
for~\eqref{eq:mf-schrodinger} with finite cost,
whose marginal distributions are $m_t=P_{\mathrm{ref},t}$.
There exist nonnegative Borel endpoint factors $a_0, a_T \colon \X \to \R$ such
that
\begin{equation}
\label{eq:reference-tilt}
\frac{\dd P_{\mathrm{ref}}}{\dd R}(x_{[0,T]})
=a_0(x_0)a_T(x_T) \exp\biggl(-\frac12\int_0^T\delta F_t(m_t,x_t)\dd t\biggr)
\end{equation}
for $R$-almost all $x_{[0,T]} \in \mathcal C([0,T];\X)$.
Moreover, we assume that for $e=0, T$,
the endpoint factor $a_e$ is finite and positive $m_e$-a.e., and we define
\[
\varphi_e\coloneqq2\log a_e \in L^1(m_e).
\]
\end{textassu}

Note that the assumptions made so far do not require $P_{\mathrm{ref}}$ to be a
minimizer.
In the examples presented in Section~\ref{sec:exm},
$P_{\mathrm{ref}}$ is indeed the unique finite-cost minimizer by
Corollary~\ref{cor:mf-uniqueness}.

By Lemma~\ref{lem:reference-properties} in
Appendix~\ref{app:finite-entropy-diffusions},
the factorization in~\eqref{eq:reference-tilt} makes $P_{\mathrm{ref}}$ Markov,
and the assumption that $\mathcal{H}(P_{\mathrm{ref}}\vert R)<\infty$ gives a
Borel forward drift $b_{\mathrm{ref}}\colon [0,T]\times \X\to \R^d$ such that
the canonical process under $P_{\mathrm{ref}}$ solves weakly
\[
\dd X_t=b_{\mathrm{ref},t}(X_t)\dd t+\sqrt2\dd B_t.
\]

The velocity in Section~\ref{sec:intro} is thus
\[
v_t=b_{\mathrm{ref},t}-\nabla\log m_t,
\]
and $m_t$ solves the continuity equation with velocity field $v_t$ on $(0,T)$.

We also assume that the particle endpoint laws are consistent with this
reference law, which is what we state next.

\begin{textassu}{End}[Particle endpoints]
\label{assu:End}
We assume the endpoint laws $m_0^N,m_T^N$ in~\eqref{eq:ps-schrodinger} belong
to $\cP_2(\X^N)$ and that, for $e=0,T$,
\[
\mathcal{H}(m_e^N\vert m_e^{\otimes N})<\infty\quad\text{and}
\quad\int\sum_{i\in[N]}{\lvert\varphi_e(x^i)\rvert}\,m^N_e(\dd\vect x)<\infty.
\]
\end{textassu}

For product endpoints $m_e^N=m_e^{\otimes N}$, Assumption~\ref{assu:End}
holds automatically.
The relative entropy vanishes and the integral equals
$N\lVert\varphi_e\rVert_{L^1(m_e)}$.

We modulate~\eqref{eq:ps-schrodinger} around $P_{\mathrm{ref}}$ to obtain the
path problem
\begin{equation}
\label{eq:ps-schrodinger-modulated}
\inf_{P_0^N=m_0^N,\,P_T^N=m_T^N}
\biggl\{2\mathcal{H}(P^N\vert P_{\mathrm{ref}}^{\otimes N})
+N\int_0^T\Expect_{P_r^N}[F_r(\mu_{\vect X}\vert m_r)]\dd r\biggr\},
\end{equation}
with the infimum taken over $P^N\in\cP_2(\mathcal C([0,T];\X^N))$.

Let $0\le s<t\le T$, and let $\nu^N\in\mathcal C([s,t];\cP_2(\X^N))$ be a
marginal flow with $\mathcal{H}(\nu_s^N\vert m_s^{\otimes N})<\infty$.
Let $w^N\colon[s,t]\times\X^N\to\R^{dN}$ be a Borel field.
We say that the pair $(\nu^N,w^N)$ is \emph{admissible} if it satisfies the
continuity equation
\begin{equation}
\label{eq:relative-continuity}
\partial_r\nu_r^N+ \nabla\cdot\bigl(\nu_r^N(v_r^{\oplus N}+w_r^N)\bigr)=0
\end{equation}
in the distributional sense, and
\begin{equation}
\label{eq:relative-admissibility}
\int_s^t\biggl(\frac12\int{\lvert w_r^N\rvert^2}\dd\nu_r^N
+\mathcal{I}(\nu_r^N\vert m_r^{\otimes N})\biggr)\dd r
<\infty.
\end{equation}
We define the \emph{relative action} by
\begin{equation}
\label{eq:relative-action}
\mathcal A_N^{s,t}(\nu^N,w^N)
=\int_s^t\biggl(\frac12\int{\lvert w_r^N\rvert^2}\dd\nu_r^N
+\frac12\mathcal{I}(\nu_r^N\vert m_r^{\otimes N})
+N\Expect_{\nu_r^N}[F_r(\mu_{\vect X}\vert m_r)]\biggr)\dd r.
\end{equation}
Write $\mathcal L_r(\nu^N,w^N)$ for the integrand.
Its first term is the kinetic energy of the relative velocity.
The last two form the effective potential of Section~\ref{sec:intro}.
For endpoints $\nu_s^N,\nu_t^N\in\cP_2(\X^N)$ with
$\mathcal{H}(\nu_e^N\vert m_e^{\otimes N})<\infty$, $e=s,t$,
we define the minimal action by
\[
\mathsf V_N(s,\nu_s^N;t,\nu_t^N)
=\inf_{\substack{(\tilde\nu^N,w^N)\ \text{admissible}\\ \tilde\nu_s^N
=\nu_s^N,\ \tilde\nu_t^N=\nu_t^N}}
\mathcal A_N^{s,t}(\tilde\nu^N,w^N).
\]

The next theorem and corollary, proved in
Section~\ref{sec:relative-formulations}, justify the change of reference
and the equivalence of the two formulations.

\begin{thm}[Relative path and control formulations]
\label{thm:relative-formulations}
Assume Assumptions~\ref{assu:Cost} and \ref{assu:Ref}.
\begin{enumerate}[(a)]
\item
If Assumption~\ref{assu:End} holds,
then the objective functionals in~\eqref{eq:ps-schrodinger} and
\eqref{eq:ps-schrodinger-modulated},
on path measures $P^N\in\cP_2(\mathcal C([0,T];\X^N))$ with $P_0^N=m_0^N$ and
$P_T^N=m_T^N$, have the same effective domain and differ by a finite constant
on that domain.
This constant is independent of the competing path law.
\item
For all $P^N\in\cP_2(\mathcal C([0,T];\X^N))$ with
$\mathcal{H}(P^N\vert P_{\mathrm{ref}}^{\otimes N})<\infty$,
there exists an admissible control $(\nu^N,w^N)$ with the same marginals as
$P^N$ and such that
\begin{equation}
\label{eq:path-action-comparison}
\begin{aligned}
&\mathcal{H}(\nu_0^N\vert m_0^{\otimes N})+\mathcal{H}(\nu_T^N\vert
m_T^{\otimes N})\\
&\quad+\int_0^T\biggl(\frac12\int{\lvert w_r^N\rvert^2}\dd\nu_r^N
+\frac12\mathcal{I}(\nu_r^N\vert m_r^{\otimes N})\biggr)\dd r\\
&\le 2\mathcal{H}(P^N\vert P_{\mathrm{ref}}^{\otimes N}).
\end{aligned}
\end{equation}
If $P^N$ is a Markov process with forward drift $\beta^N$,
it is attained for the relative velocities
$w_r^N=\beta_r^N-(b_{\mathrm{ref},r})^{\oplus N}
-\nabla\log(\nu_r^N/m_r^{\otimes N})$.
\item
For every admissible control $(\nu^N,w^N)$ on $[0,T]$,
there exists a Markov diffusion measure $P^N$ with the same marginals and noise
coefficient $\sqrt 2$, such that
$\mathcal{H}(P^N\vert P_{\mathrm{ref}}^{\otimes N})<\infty$,
and equality in~\eqref{eq:path-action-comparison} holds.
The drift of $P^N$ is given by
\[
\beta_r^N=(b_{\mathrm{ref},r})^{\oplus N}+w_r^N
+\nabla\log\frac{\nu_r^N}{m_r^{\otimes N}}.
\]
\item
For any $0\le s<t\le T$ and any admissible control $(\nu^N,w^N)$ on $[s,t]$,
the map $r\mapsto \mathcal{H}(\nu_r^N\vert m_r^{\otimes N})$ is absolutely
continuous on $[s,t]$, and
\[
\frac{\dd}{\dd r}\mathcal{H}(\nu_r^N\vert m_r^{\otimes N})
=\int \nabla\log\frac{\nu_r^N}{m_r^{\otimes N}}\cdot w_r^N \dd\nu_r^N
\]
for almost all $r$.
\end{enumerate}
\end{thm}

\begin{cor}[Equivalence and local optimality]
\label{cor:relative-equivalence}
Assume Assumptions~\ref{assu:Cost},~\ref{assu:Ref}, and \ref{assu:End}.
The infima of~\eqref{eq:ps-schrodinger},
\eqref{eq:ps-schrodinger-modulated} and the control problem
$\mathsf V_N(0,m_0^N;T,m_T^N)$ differ by fixed finite constants,
which may depend on $N$, $T$, the endpoints, $F$ and $P_{\mathrm{ref}}$.
Hence, one is finite if and only if the others are.
Moreover, the two path problems~\eqref{eq:ps-schrodinger} and
\eqref{eq:ps-schrodinger-modulated} share the same minimizers of finite cost,
and their marginals coincide with the marginals of optimal controls of finite
cost.
Every such control has finite relative entropy at all times,
and minimizes relative action among \emph{all\/} admissible controls with the
same endpoints over every subinterval $[s,u]\subset [0,T]$.
\end{cor}

For the turnpike estimates we use local optimality to compare the
marginal flow of a minimizer of~\eqref{eq:ps-schrodinger} with any
admissible control sharing its endpoints on a given subinterval.

\subsection{Turnpike-type chaoticity}
\label{sec:mr-chaoticity}

Section~\ref{sec:mr-entropic-turnpike} bounds the relative entropy of the
optimal marginals along a general reference flow.
At equilibrium, Section~\ref{sec:mr-free-energetic-turnpike} bounds the
modulated free energy with decay rates arbitrarily close to its
dissipation rate.

\subsubsection{Entropic turnpike}\label{sec:mr-entropic-turnpike}
The entropic turnpike estimates rely on the modulated energy bound and the
logarithmic Sobolev inequality, imposed for all $\nu\in \cP_2(\X)$,
$\nu^N\in\cP_2(\X^N)$, and $0<t<T$:
\begin{align}
\label{eq:eb}
-\frac{1-\eta_N}{2}\mathcal{I}(\nu^N\vert m_t^{\otimes N}) -\Dcoer
&\le N\Expect_{\nu^N}[F_t(\mu_{\vect X}\vert m_t)]
\le M_N\mathcal{H}(\nu^N\vert m_t^{\otimes N})+\Dup,
\tag{EB} \\
\label{eq:ls}
\mathcal{I}(\nu\vert m_t)  &\ge 2\rho \mathcal{H}(\nu\vert m_t),
\tag{LS}
\end{align}
where $\rho>0$, $\eta_N\in(0,1]$, $M_N\ge0$,
and $\Dcoer,\Dup\ge0$ are the nonnegative additive defects in the lower and
upper modulated energy bounds, respectively.

The lower bound in~\eqref{eq:eb} makes the effective potential
$\nu^N\mapsto\frac12 \mathcal{I}(\nu^N\vert m_t^{\otimes N})
+N\Expect_{\nu^N}[F_t(\mu_{\vect X}\vert m_t)]$
in the relative action~\eqref{eq:relative-action} coercive in the relative
Fisher information up to a defect $\Dcoer$.
In the case where $F_t$ is flat convex, we have $F_t(\cdot\vert m_t)\ge0$,
so the lower bound in~\eqref{eq:eb} is automatic,
and we can reach $\eta_N=1$ and $\Dcoer=0$.

The log-Sobolev inequality~\eqref{eq:ls} tensorizes to $m_t^{\otimes N}$,
so that the relative Fisher information controls the joint relative entropy
uniformly over $(0,T)$.
The upper bound in~\eqref{eq:eb} controls the modulated interaction by the
relative entropy, which is in the spirit of Jabin--Z.~Wang's estimates,
cf.~\cite{JabinWang} and \cite[Corollary~3 and Remark~5]{crmfl}.

The decay exponent is
\[
c_N=\frac{\eta_N\rho}{8\sqrt{1+M_N/\rho}}.
\]

\begin{thm}[Entropic turnpike estimate]
\label{thm:entropic-turnpike}
Under Assumptions~\ref{assu:Cost}, \ref{assu:Ref} and \ref{assu:End},
and if~\eqref{eq:eb}, \eqref{eq:ls} and $T\ge c_N^{-1}$ hold,
then for the $N$-particle Schr\"odinger problem~\eqref{eq:ps-schrodinger} there
is a unique optimal solution $P_{\mathrm{opt}}^N$ of finite cost.
The process $P_{\mathrm{opt}}^N$ is Markov,
and is symmetric if both endpoint measures are symmetric.
Moreover, if we write $m^N_t = P^N_{\mathrm{opt},t}$ and
$h_t = \mathcal{H}(m^N_t\vert m_t^{\otimes N})$, then
\begin{equation}
\label{eq:entropic-turnpike}
h_t \le C_N \biggl(e^{-c_Nt}h_0 +e^{-c_N(T-t)}h_T
+\frac{\Dcoer+\Dup}{\eta_N\rho} \biggr), \qquad C_N
=100\sqrt{\frac{1+M_N/\rho}{\eta_N}},
\end{equation}
for any $t\in[0,T]$.
\end{thm}

We prove Theorem~\ref{thm:entropic-turnpike} in
Section~\ref{sec:discrete-comparison} by comparing upper and lower bounds
on the relative action.

Equation~\eqref{eq:entropic-turnpike} only involves the constants
in~\eqref{eq:eb} and \eqref{eq:ls}.
In particular, if $\rho$ and $\eta_N$ are bounded away from zero uniformly,
and if $M_N$, $\Dcoer$ and $\Dup$ are uniformly bounded in $N$ and $T$,
then the joint distribution relaxes to $m_t^{\otimes N}$ on a time scale
independent of $N$ and $T$ up to some finite particle defect of order $O(1)$.

Under these uniform bounds, suppose that both endpoint laws are symmetric.
Then $m_t^N$ is symmetric, and superadditivity of relative entropy gives,
for every $k$-particle marginal $m_t^{N,k}$ with $1\le k\le N$,
\[
\mathcal{H}(m_t^{N,k}\vert m_t^{\otimes k})
\le \frac{h_t}{\lfloor N/k\rfloor}
\le \frac{2k}{N}h_t.
\]
If $h_0+h_T=o(N)$, then~\eqref{eq:entropic-turnpike} gives
$\sup_{0\le t\le T}h_t=o(N)$.
Hence, for every fixed $k$, the marginal relative entropy tends to zero
uniformly in time.
If $h_0+h_T=O(1)$, it is $O(k/N)$ uniformly in time.
In particular, for product endpoints $m_e^N=m_e^{\otimes N}$, $e=0,T$,
only the defect term in~\eqref{eq:entropic-turnpike} remains.
If $h_0+h_T=O(N)$, the marginal relative entropy is still $O(k/N)$
whenever $\min\{t,T-t\}\ge c_N^{-1}\log N$.

\subsubsection{Free-energetic turnpike}\label{sec:mr-free-energetic-turnpike}
The decay exponent $c_N$ is typically not sharp.
But when the mean-field reference is in equilibrium,
the free-energetic structure yields a nearly optimal decay rate in the sense of
the Near-optimality paragraph in Section~\ref{sec:mr-transfer},
if we add the following assumption.

\begin{textassu}{Eq}[Equilibrium reference and corrector]
\label{assu:Eq}
Assume the cost is autonomous $F_t=F$ and that the reference marginals in
Assumption~\ref{assu:Ref} are stationary $m_t=m_*$.
Assume there exists a mean-field functional $\chi\colon\cP_2(\X)\to\R$ with
jointly continuous first and second flat derivatives and intrinsic derivatives
jointly continuous in the measure and space variables such that
\begin{equation}
\label{eq:ergodic-corrector}
\int\biggl(\nabla_x\cdot D\chi(\nu,x) - \frac12\lvert
D\chi(\nu,x)\rvert^2\biggr)\nu(\dd x) + F(\nu)  = \text{const}
\end{equation}
for all $\nu\in\cP_2(\X)$.
Furthermore, assume that for some $C\ge0$,
and for every $A\ge0$ some $C_A\ge0$,
\[
\begin{aligned}
&-C\le \chi(\nu) \le C(1+M_2(\nu)),\\
&\lvert\delta\chi(\nu,x)\rvert \le C_A\langle x\rangle_\X^2,
\quad \lvert\delta^2\chi(\nu,x,y)\rvert
\le C_A \langle x\rangle_\X^2\langle y\rangle_\X^2,
\quad \text{whenever $M_2(\nu)\le A$},\\
&\lvert D\chi(\nu,x)\rvert\le C(\langle x\rangle_\X + M_2(\nu)^{1/2}),
\quad \lvert \nabla_xD\chi(\nu,x)\rvert
\le C(1+M_2(\nu)+\langle x\rangle_\X^2),\\
&\lvert D^2\chi(\nu,x,y)\rvert
\le C(1+M_2(\nu) + \langle x\rangle_\X^2 + \langle y\rangle_\X^2).
\end{aligned}
\]
Assume also the compatibility condition with the equilibrium reference
\[
D\chi(m_*,x) = -\nabla\log m_*(x)
\]
for all $x\in\X$.
Finally, assume there exists $C_\chi\ge0$ such that
\begin{equation}
\label{eq:diagonal-bound}
\lvert\tr D^2\chi(\nu,x,x)\rvert\le C_\chi
\end{equation}
for all $\nu\in\cP_2(\X)$ and $x\in\X$.
\end{textassu}

We call a functional $\chi$ satisfying Assumption~\ref{assu:Eq} an
\emph{ergodic corrector} of $(F,m_*)$,
and we define the modulated free energies at the mean-field and particle
levels, respectively,
\begin{equation}
\label{eq:def-modulated-free-energies}
\mathcal F_*(\nu) = \mathcal{H}(\nu\vert m_*) + \chi(\nu\vert m_*),
\qquad \mathcal F_{*,N}(\nu^N)
= \mathcal{H}(\nu^N\vert m_*^{\otimes N}) + N
\Expect_{\nu^N}[\chi(\mu_{\vect X}\vert m_*)].
\end{equation}
For $\nu\in\cP_2(\X)$ with $\mathcal{I}(\nu\vert m_*)<\infty$, we define the
Wasserstein gradient
$D\mathcal F_*(\nu,\cdot)=\nabla\log(\nu/m_*)+D\chi(\nu\vert m_*,\cdot)$,
where $\nabla\log(\nu/m_*)=2\nabla\sqrt f/\sqrt f$ for $f=\dd\nu/\dd m_*$ is
understood in the weak-gradient sense of
Section~\ref{sec:mr-schrodinger-problems} (and similarly
$D\mathcal F_{*,N}(\nu^N,\x)=\nabla\log(\nu^N/m_*^{\otimes N})(\x)
+\nabla(N\chi(\mu_{\x}\vert m_*))$ when
$\mathcal{I}(\nu^N\vert m_*^{\otimes N})<\infty$).
Then~\eqref{eq:ergodic-corrector} turns the mean-field effective potential into
a squared gradient, as noted in Section~\ref{sec:intro} and
Proposition~\ref{prop:free-energy}(a):
\[
\frac12 \mathcal{I}(\nu\vert m_*)+F(\nu\vert m_*)
=\frac12\lVert D\mathcal F_*(\nu,\cdot)\rVert_{L^2(\nu)}^2.
\]
The compatibility condition is a first-order condition for $m_*$ to minimize
the free energy $\nu\mapsto\int\log\nu\dd\nu+\chi(\nu)$,
and the growth and derivative bounds ensure that the free energy computations
in Section~\ref{sec:free-energy} are rigorous; among their constants,
only $C_\chi$ from~\eqref{eq:diagonal-bound} appears in the following
free-energetic estimates.

At the particle level, we assume that there exist $\alpha_N,\lambda_N>0$ and
$\Dent,\Drel\ge0$ such that for all $\nu^N\in\cP_2(\X^N)$,
\begin{align}
\label{eq:pl}
\frac12\mathcal{I}(\nu^N\vert m_*^{\otimes N})+N
\Expect_{\nu^N}[F(\mu_{\vect X}\vert m_*)]&
\ge \lambda_N\mathcal F_{*,N}(\nu^N) - \Drel,\tag{PL}\\
\label{eq:ent}
\mathcal F_{*,N}(\nu^N)&
\ge \alpha_N \mathcal{H}(\nu^N\vert m_*^{\otimes N}) - \Dent.\tag{Ent}
\end{align}

Note that the left-hand side of~\eqref{eq:pl} is precisely the effective
potential of the relative action~\eqref{eq:relative-action}.
Recall the particle free energy identity~\eqref{eq:ps-free-energy-identity}
(proved in Section~\ref{sec:free-energy}) that relates the left-hand side
of~\eqref{eq:pl} to
$\frac12 \int {\lvert D\mathcal F_{*,N}(\nu^N,\cdot)\rvert^2}\dd\nu^N$ up to a
constant $C_\chi$.
Then~\eqref{eq:pl} is a defective Polyak--\L ojasiewicz inequality on
Wasserstein space, which implies the free-energy relaxation along the gradient
flow of $\mathcal F_{*,N}$ at rate $2\lambda_N$,
up to a defect of $(\Drel+C_\chi)/\lambda_N$.
The inequality~\eqref{eq:ent} lets the free energy control the relative
entropy.
The following theorem establishes a two-sided counterpart along the optimal
bridge with every exponent $2\beta<2\lambda_N$,
with~\eqref{eq:pl} taking the place of the lower bound in~\eqref{eq:eb}.

\begin{thm}[Free-energetic turnpike estimate]
\label{thm:free-energetic-turnpike}
Suppose that Assumptions~\ref{assu:Cost}, \ref{assu:Ref},~\ref{assu:End},
and \ref{assu:Eq} hold, and that~\eqref{eq:ls},
the upper bound of~\eqref{eq:eb}, \eqref{eq:ent}, \eqref{eq:pl},
and $T\ge\lambda_N^{-1}$ hold.
Then there exists a unique finite-cost optimizer $P_{\mathrm{opt}}^N$
to~\eqref{eq:ps-schrodinger}, which is Markovian,
and it is symmetric if both endpoint measures are symmetric.
Denote by $m_t^N=P_{\mathrm{opt},t}^N$ its time-$t$ marginal.
Define $f_t=\mathcal F_{*,N}(m_t^N)$ and let
\[
A_N=16\max\biggl\{1,\frac{\sqrt{1+M_N/\rho}+2\lambda_N/\rho}{\alpha_N}\biggr\}.
\]
Then for any $0<\beta<\lambda_N$, $\varepsilon>0$, and $t\in[0,T]$,
\begin{equation}
\label{eq:free-energetic-turnpike}
\begin{aligned}
f_t+\Dent
&\le C_{N,\varepsilon,T}\bigl(e^{-2\beta t}(f_0+\Dent)
+e^{-2\beta(T-t)}(f_T+\Dent)\bigr)\\
&\quad+20A_N(1+\varepsilon^{-1})^2D_{N,\beta},
\end{aligned}
\end{equation}
where
\begin{align*}
D_{N,\beta}&=\Dent+\frac{\Drel+\Dup+C_\chi}{\lambda_N}
+\frac{C_\chi}{\lambda_N-\beta},\\
C_{N,\varepsilon,T}
&=\min\bigl\{A_N,\,1+\varepsilon+32A_N^3(1
+\varepsilon^{-1})^3e^{-(\lambda_N-\beta)T}\bigr\}.
\end{align*}
If both endpoint measures are symmetric, it suffices to
assume~\eqref{eq:pl} for symmetric joint laws.
\end{thm}

In Section~\ref{sec:continuous-comparison} we prove the theorem by
comparing the optimal action with that of a gradient flow competitor.

The parameters $\varepsilon$ and $\beta$ control the trade-off between
the prefactor, the exponent, and the additive error.
For $\varepsilon\le1$, we have $C_{N,\varepsilon,T}\to1+\varepsilon$
as $T\to\infty$, at the cost of a factor $(1+\varepsilon^{-1})^2$ in
the error.
The exponent $2\beta$ approaches $2\lambda_N$ at the cost of the term
$C_\chi/(\lambda_N-\beta)$ in $D_{N,\beta}$.

By~\eqref{eq:ent}, the estimate~\eqref{eq:free-energetic-turnpike}
also controls relative entropy:
\[
\mathcal H(m_t^N\vert m_{*}^{\otimes N})\le (f_t+\Dent)/\alpha_N.
\]

\subsection{Transfer of functional inequalities}
\label{sec:mr-transfer}

We give conditions on $F$ and $\chi$ under which the mean-field
inequalities imply~\eqref{eq:eb}, \eqref{eq:ent}, and~\eqref{eq:pl}
with an arbitrarily small multiplicative loss and an $O(1)$ additive
defect.
To treat nonpairwise $F$ and $\chi$, we extend the approximation method
of~\cite{crmfl} using uniform kernel bounds on the second flat derivatives.

Let $\mathcal M_0(\X)$ denote the space of finite signed measures of total mass
zero, with finite second moment on $\R^d$ with respect to their total
variation.
We say a symmetric kernel $K \colon \X \times \X \to \R$ is positive if
$\langle K,\sigma^{\otimes2}\rangle \ge0$ for any
$\sigma \in \mathcal M_0(\X)$.
The \emph{double oscillation} of a kernel $K$ is
\[
\Osc_2K=\sup_{x,y,z,w\in\X}{\langle K,(\delta_x-\delta_y)\otimes(\delta_z
-\delta_w)\rangle},
\]
which satisfies $\Osc_2K\le4\sup\lvert K\rvert$.

Let $A\colon\cP_2(\X) \to \R$ be twice continuously flat differentiable,
meaning that $\delta A$ and $\delta^2A$ are jointly continuous and satisfy
the local quadratic bounds of Assumption~\ref{assu:Cost}.
For $M_A, L_A\ge0$, we say $A$ is \emph{$(M_A,L_A)$-regular} if there exists a
symmetric positive kernel $K_A\colon\X\times\X \to \R$ such that for all
$\nu \in \cP_2(\X)$ and $\sigma \in \mathcal M_0(\X)$,
\begin{equation}
\label{eq:flat-hessian-control}
\lvert \langle \delta^2A(\nu),\sigma^{\otimes2} \rangle \rvert
\le \langle K_A, \sigma^{\otimes2}\rangle.
\end{equation}
For $\X=\T^d$, we require the kernel to satisfy $\Osc_2K_A\le4M_A$,
and $L_A=0$.
For $\X=\R^d$, the kernel $K_A$ should decompose as a sum of symmetric positive
kernels
\[
K_A=K_{A,\bd}+K_{A,\qd},
\]
with bounded part $K_{A,\bd}$ and quadratic part $K_{A,\qd}$,
satisfying $\Osc_2 K_{A,\bd} \le 4 M_A$ and
$\lVert \nabla_{1,2}^2 K_{A,\qd} \rVert_\infty \le L_A$,
where the matrix norm is the operator norm and $\nabla_{1,2}^2$ is the mixed
derivative with respect to both variables.

For the pairwise model $A(\nu)= \frac12\langle W,\nu^{\otimes2}\rangle$ with
$W$ a symmetric positive kernel, we have $\delta^2A= W$.
So $A$ is $(M_A,0)$-regular with $K_A=W$ on $\T^d$,
provided $\sup\lvert W\rvert\le M_A$.
In general, the kernel $K_A$ controls the second flat variation of $A$
uniformly in $\nu$.
In the case of $\X=\T^d$, we construct it in Section~\ref{sec:exm-torus},
using Sobolev norms.

Fix $m\in\cP_2(\X)$ with density locally bounded above and locally bounded
away from zero, and $\rho>0$ such that
\[
\mathcal{I}(\nu\vert m) \ge 2\rho \mathcal{H}(\nu\vert m).
\]
In this subsection, we denote by $F$ and $\chi$ generic functionals on
$\cP_2(\X)$, not with a temporal index, and write $\ell_A= L_A/\rho$.
The \emph{mean-field modulated free energy} with reference measure $m$ is
defined as
\[
\mathcal F(\nu\vert m)=\mathcal{H}(\nu\vert m)+\chi(\nu\vert m),
\]
and the \emph{particle-level modulated free energy} is defined as
\[
\mathcal F_N(\nu^N;m)
= \mathcal{H}(\nu^N\vert m^{\otimes N}) + N\Expect_{\nu^N}
\chi(\mu_{\vect X}\vert m).
\]
For $m=m_*$, the above definitions reduce to $\mathcal F_*$ and
$\mathcal F_{*,N}$ in~\eqref{eq:def-modulated-free-energies}.

The mean-field hypotheses involve constants $\eta,\alpha\in(0,1]$, $M\ge0$,
and $\lambda>0$, and are imposed for all $\nu\in \cP_2(\X)$:
\begin{align}
\label{eq:mf-eb}
-\frac{1-\eta}{2}\mathcal{I}(\nu\vert m) &\le F(\nu\vert m)
\le M\mathcal{H}(\nu\vert m),\tag{MF-EB}\\
\label{eq:mf-pl}
\frac12 \mathcal{I}(\nu\vert m) + F(\nu\vert m) &
\ge \lambda \mathcal F(\nu\vert m),\tag{MF-PL}\\
\label{eq:mf-ent}
\mathcal F(\nu\vert m) &\ge \alpha \mathcal{H}(\nu\vert m).\tag{MF-Ent}
\end{align}

In Section~\ref{sec:exm-torus}, we check these inequalities,
and the regularity of $F$ and $\chi$,
for mildly flat semiconvex costs on $\T^d$.
In Section~\ref{sec:exm-displacement},
we derive~\eqref{eq:eb} directly for displacement convex costs on $\R^d$.
The following result transfers these mean-field inequalities to the
$N$-particle level.

\begin{thm}[Transfer of mean-field inequalities]
\label{thm:transfer}
Let $m$ be as above, with log-Sobolev constant $\rho>0$.

\begin{enumerate}[(a)]

\item Assume that $F$ is $(M_F,L_F)$-regular and that the lower bound
in~\eqref{eq:mf-eb} holds.
Then for any $\theta>0$, we have for all $\nu^N\in \cP_2(\X^N)$,
\[
\frac12 \mathcal{I}(\nu^N\vert m^{\otimes N}) +N\Expect_{\nu^N}
[F(\mu_{\vect X}\vert m)]
\ge \frac{\eta_N}{2}\mathcal{I}(\nu^N\vert m^{\otimes N})-\Dcoer,
\]
with
\begin{align*}
\eta_N&=\eta-\frac{\theta(M_F+\ell_F)}{\rho}
-\frac{2(1+\theta^{-1})\ell_F}{\rho N},\\
\Dcoer&=2(1+\theta^{-1})(M_F+d\ell_F).
\end{align*}

\item Assume that $F$ is $(M_F,L_F)$-regular and that the upper bound
in~\eqref{eq:mf-eb} holds.
Then for any $\theta>0$, we have for all $\nu^N\in \cP_2(\X^N)$,
\[
N\Expect_{\nu^N} [F(\mu_{\vect X}\vert m)]
\le M_N\mathcal{H}(\nu^N\vert m^{\otimes N})+\Dup,
\]
with
\begin{align*}
M_N&=M+\theta (M_F+\ell_F)+\frac{2(1+\theta^{-1})\ell_F}{N},\\
\Dup&=2(1+\theta^{-1})(M_F+d\ell_F).
\end{align*}

\item Assume that $\chi$ is $(M_\chi,L_\chi)$-regular and
that~\eqref{eq:mf-ent} holds.
Then for any $\theta>0$, we have for all $\nu^N\in \cP_2(\X^N)$,
\[
\mathcal F_N(\nu^N;m) \ge \alpha_N \mathcal{H}(\nu^N\vert m^{\otimes N})-\Dent,
\]
with
\begin{align*}
\alpha_N&= \alpha-\theta(M_\chi+\ell_\chi)
-\frac{2(1+\theta^{-1})\ell_\chi}{N},\\
\Dent&=2(1+\theta^{-1})(M_\chi+d\ell_\chi).
\end{align*}

\item Assume that the lower bound in~\eqref{eq:mf-eb} and \eqref{eq:mf-pl} hold
and that $F$ is $(M_F, L_F)$-regular and $\chi$ is
$(M_\chi, L_\chi)$-regular.
Pick $\theta>0$ in (a) so that $\eta_N>0$.
Set $M_\lambda=M_F+\lambda M_\chi$ and $\ell_\lambda=\ell_F+\lambda \ell_\chi$.
Then for any $\zeta>0$, we have for all symmetric $\nu^N\in \cP_2(\X^N)$,
\[
\frac12 \mathcal{I}(\nu^N\vert m^{\otimes N}) +N\Expect_{\nu^N}
[F(\mu_{\vect X}\vert m)]
\ge \lambda_N \mathcal F_N(\nu^N;m)  -\Drel,
\]
with
\begin{align*}
z_N&=\frac{\zeta(M_\lambda+\ell_\lambda)+5(1
+\zeta^{-1})\ell_\lambda/N}{\rho\eta_N},\\
\lambda_N&=\frac{\lambda}{1+z_N},\\
\Drel&=\frac{5(1+\zeta^{-1})(M_\lambda+d\ell_\lambda)+z_N \Dcoer}{1
+z_N}.
\end{align*}

\end{enumerate}
\end{thm}

In Section~\ref{sec:transfer}, we will approximate $\mu_{\vect X}$ by using
conditional distributions and their empirical average.
When $N\to \infty$, the multiplicative loss in the constants is of order
$O(\theta)$ and $O(\zeta)$, while the additive defect grows like $\theta^{-1}$
and $\zeta^{-1}$.

Parts~(a)--(b) of the previous theorem yield~\eqref{eq:eb} when we take $m=m_t$
and $F=F_t$, which is uniform in time in the case we have the same kernel and
the same constants for all $t$.
With $m=m_*$ and an ergodic corrector $\chi$ satisfying
Assumption~\ref{assu:Eq}, we have $\mathcal F_N(\cdot;m_*)=\mathcal F_{*,N}$,
so part~(c) yields~\eqref{eq:ent} and part~(d) yields~\eqref{eq:pl} on
symmetric distributions.

\paragraph{Near-optimality.} In the equilibrium case we have $m=m_*$ and
$\lambda$ is the optimal constant in~\eqref{eq:mf-pl}.
As in the discussion after \cite[Theorem~5]{crmfl},
the transfer from~\eqref{eq:mf-pl} to~\eqref{eq:pl} is asymptotically optimal,
that is, $\lambda_N$ in Theorem~\ref{thm:transfer}(d) goes to $\lambda$ when
$N$ tends to infinity first, then $\zeta$ tends to zero.
Hence, we have
\[
\begin{array}{ccccc}
\eqref{eq:mf-pl}
& \xRightarrow[\lambda>\lambda_N]{\text{Theorem~\ref{thm:transfer}}}
& \eqref{eq:pl} &
\xRightarrow[\lambda_N>\beta]{\text{Theorem~\ref{thm:free-energetic-turnpike}}}
& \eqref{eq:free-energetic-turnpike}
\end{array}
\]
for any $0<\beta<\lambda$ and all $N$ sufficiently large,
where we assume all the above assumptions.
Moreover, the additive defect remains $O(1)$ for each fixed $\lambda-\beta>0$
and $0<\varepsilon\le1$, and the convergence
$C_{N,\varepsilon,T}\to1+\varepsilon$ is uniform for sufficiently large $N$ as
$T\to\infty$.

Informally, we argue that the exponent $2\lambda$ is sharp.
Suppose that the exponent $2\beta$ in~\eqref{eq:free-energetic-turnpike} can be
replaced by some $2\gamma>2\lambda$, independent of $N$ and $T$,
with an additive error bounded uniformly in $N$ and $T$ for each fixed
$\varepsilon>0$, and the prefactors at the endpoints equal to
$1+\varepsilon+o_{T\to\infty}(1)$ uniformly in $N$ for large $N$.
Consider a regular distribution $\nu$ with finite relative Fisher information,
and let the endpoints be $m_0^N=\nu^{\otimes N}$ and $m_T^N=m_*^{\otimes N}$.
Under current regularity assumptions,
we have $f_0/N\to\mathcal F_*(\nu)$ and $f_T=O(1)$
(see~\cite[Lemma~16]{crmfl}).
Dividing the assumed estimate by $N$, we have
\[
f_t/N\le(1+\varepsilon+o_{T\to\infty}(1))e^{-2\gamma t}f_0/N
+O_\varepsilon(N^{-1}).
\]
In particular, fixing $t$ and formally taking the limit $N\to\infty$ first,
then $T\to\infty$, would produce an optimal solution $\tilde\nu$ to the
infinite-horizon mean-field ergodic problem starting from $\nu$,
and passing to the limit $\varepsilon\downarrow0$,
\[
\mathcal F_*(\tilde\nu_t)\le e^{-2\gamma t}\mathcal F_*(\nu)
\qquad t\ge 0.
\]
In view of the analogous results for the long-time convergence of entropic
interpolations to the gradient flow
(see~\cite[Theorems~4.2 and~4.7]{CCGLongTime}),
we expect that $\tilde\nu$ follows the gradient flow of $\mathcal F_*$:
\[
\partial_t\tilde\nu_t
=\nabla\cdot\bigl(\tilde\nu_tD\mathcal F_*(\tilde\nu_t,\cdot)\bigr),
\quad\tilde\nu_0=\nu.
\]
Hence, for every regular initial distribution $\nu$,
differentiating the decay bound along the gradient flow at $t=0$, we have
\[
\lVert D\mathcal F_*(\nu,\cdot)\rVert_{L^2(\nu)}^2
=-\frac{\dd}{\dd t}\mathcal F_*(\tilde\nu_t)\bigr|_{t=0}
\ge2\gamma\mathcal F_*(\nu).
\]
But this is exactly~\eqref{eq:mf-pl} with constant $\gamma$,
forcing $\gamma\le\lambda$, a contradiction (recall
Proposition~\ref{prop:free-energy}(a)).

\begin{rem}
The Polyak--\L ojasiewicz constant $\lambda$ in~\eqref{eq:mf-pl} can be
interpreted as a global nonlinear counterpart of the spectral gap in the
linearized optimality system around the stationary solution,
which was used by \textcite{PorrettaTurnpike} and
\textcite{CirantDeBernardiLocalTurnpike} to analyze the long-time convergence
rate for mean-field control.
\end{rem}

\section{Examples}
\label{sec:exm}

We apply the results of Section~\ref{sec:mr} to two classes of costs:
\begin{itemize}
\item For \emph{mildly flat semiconvex} costs on $\T^d$,
Section~\ref{sec:exm-torus} presents \emph{entropic} turnpike bounds along
general mean-field bridges, as well as \emph{free-energetic} turnpike bounds
around equilibrium with exponents approaching the mean-field
Polyak--\L ojasiewicz rate.
\item For \emph{displacement convex} costs on $\R^d$,
Section~\ref{sec:exm-displacement} presents \emph{entropic} turnpike bounds
around the equilibrium state.
\end{itemize}
The main task in each case is to verify the hypotheses of
Section~\ref{sec:mr}.
Appendices~\ref{app:torus-estimates} and~\ref{app:displacement-estimates}
give the required estimates.

\subsection{Mildly flat semiconvex costs on the torus}
\label{sec:exm-torus}

Let $\X=\T^d=(\R/\mathbb Z)^d$.
We fix $s>d/2$ and we denote by $\mathcal H^{-s}_0$ the space of zero-mean
distributions in $\mathcal H^{-s}(\T^d)$,
endowed with the norm $\lVert\cdot\rVert_{-s}$.
We recall the reproducing kernel $k_s$ of $\mathcal H^s(\T^d)$ and its diagonal
value $\mathsf{c}_s=k_s(0,0)<\infty$;
see Appendix~\ref{app:torus-estimates} for more details.
The running cost $(F_t)_{t\in [0,T]}$ satisfies Assumption~\ref{assu:Cost}.
Moreover, for some $C_1,B_F,\kappa\ge 0$,
it holds that for all $t\in [0,T]$,
$\nu\in \cP(\T^d)$ and $\sigma\in \mathcal H^{-s}_0$,
\begin{equation}
\label{eq:torus-hyp}
\Osc\delta F_t(\nu,\cdot)\le 2C_1,\qquad
-\kappa\lVert\sigma\rVert_{-s}^2
\le \langle\delta^2F_t(\nu),\sigma^{\otimes2}\rangle
\le B_F\lVert\sigma\rVert_{-s}^2.
\end{equation}

The lower bound on the second derivative of $F_t$ is a flat semiconvexity
condition quantified with respect to the $\mathcal H^{-s}$ norm and the
parameter $\kappa$.
A typical example of cylindrical cost satisfying these assumptions is
$F_t(\nu)=\int V_t\dd \nu+\Phi_t\bigl(\langle \ell,\nu\rangle\bigr)$,
where $V_t$ is uniformly bounded in $\mathcal H^s(\T^d)$,
$\ell\in \mathcal H^s(\T^d;\R^r)$ and $\Phi_t$ is $\mathcal C^2$ uniformly
bounded on a neighborhood of the convex hull of $\ell(\T^d)$.
If $-a\Id\le\nabla^2\Phi_t\le b\Id$ there with $a,b\ge 0$,
\eqref{eq:torus-hyp} holds with
$\kappa=a\lVert \ell\rVert_{\mathcal H^s}^2$,
$B_F=b\lVert \ell\rVert_{\mathcal H^s}^2$, and some finite $C_1$.

We fix endpoint marginals $m_0,m_T\in \cP(\T^d)$ with
$\log m_0,\log m_T\in L^\infty(\T^d)$.
To apply Theorem~\ref{thm:entropic-turnpike}, we verify the reference
and endpoint conditions, the log-Sobolev inequality~\eqref{eq:ls},
and the energy bound~\eqref{eq:eb}.
By Lemma~\ref{lem:torus-bridge}(a) in Appendix~\ref{app:torus-estimates},
with $\max\{B_F,\kappa\}$ in place of $B_F$, the mean-field
problem~\eqref{eq:mf-schrodinger} admits a minimizer
$P_{\mathrm{ref}}$ of finite cost satisfying~\eqref{eq:reference-tilt} with
$\varphi_0,\varphi_T\in L^\infty(\T^d)$.
Thus, $P_{\mathrm{ref}}$ satisfies Assumption~\ref{assu:Ref} and
Assumption~\ref{assu:End} reduces to
$\mathcal{H}(m_e^N\vert m_e^{\otimes N})<\infty$ for $e=0,T$ as
$\varphi_0,\varphi_T$ are bounded.

We need~\eqref{eq:ls} for each marginal $m_t=P_{\mathrm{ref},t}$
with a constant independent of $t$ and $T$.
If $T\ge 2/\pi^2$, Lemma~\ref{lem:torus-bridge}(b) bounds
$\sup_{t\in [0,T]} \Osc \log m_t$,
so the Holley--Stroock perturbation principle~\cite{HolleyStroockLSI}
on $(\T^d,\dd x)$ gives~\eqref{eq:ls} throughout
$[0,T]$ with constant $\rho\in (0,4\pi^2]$ as in~\eqref{eq:torus-bridge-lsi}.

Suppose next that $\kappa\mathsf{c}_s<\rho$,
so that diffusion dominates the flat concavity of the cost.
By Taylor's formula, we have
$-\kappa\mathsf{c}_s \mathcal{H}(\nu\vert m_t)\le F_t(\nu\vert m_t)\le
B_F\mathsf{c}_s \mathcal{H}(\nu\vert m_t)$
for any $\nu\in \cP(\T^d)$, by~\eqref{eq:torus-hyp} and
\eqref{eq:sobolev-pinsker} in Appendix~\ref{app:torus-estimates}.
Then the mean-field energy bounds~\eqref{eq:mf-eb} follow from the bounds on
$F_t$ and the logarithmic Sobolev inequality~\eqref{eq:ls},
with lower bound constant $\eta=1-\kappa\mathsf{c}_s/\rho>0$ and upper bound
constant $M=B_F\mathsf{c}_s$.
It follows that $P_{\mathrm{ref}}$ is the unique finite-cost minimizer
of~\eqref{eq:mf-schrodinger} by Corollary~\ref{cor:mf-uniqueness} in
Section~\ref{sec:relative-formulations}.
It remains to check the regularity constant for $F_t$,
which is $\max\{B_F,\kappa\}\mathsf{c}_s$ by~\eqref{eq:sobolev-kernel} in
Appendix~\ref{app:torus-estimates} and \eqref{eq:torus-hyp}.
This constant is independent of $t$,
so $F_t$ is $(M_F,0)$-regular for each $t$ with
$M_F=\max\{B_F,\kappa\}\mathsf{c}_s$.
Theorem~\ref{thm:transfer}(a)--(b) then shows that the particle energy
bounds~\eqref{eq:eb} hold with constants independent of $N$ and $T$,
so that Theorem~\ref{thm:entropic-turnpike} applies.
For later reference, note that the exponent $c_N$ in
Theorem~\ref{thm:entropic-turnpike} satisfies $c_N\le\eta_N\rho/8\le \pi^2/2$
since $\eta_N\le 1$ and $\rho\le 4\pi^2$,
so the time horizon condition $T\ge c_N^{-1}$ implies $T\ge 2/\pi^2$ which is
what was used for~\eqref{eq:ls}.
If $\kappa\mathsf{c}_s\ge \rho$,
then strong attractive interactions may give rise to multiple stationary states
and break global coercivity about a single reference state.
We do not address this regime here.

\begin{prop}[Entropic turnpike on the torus]
\label{prop:exm-torus-entropic}
Let $\X=\T^d$, let $(F_t)_{t\in [0,T]}$ satisfy Assumption~\ref{assu:Cost} and
\eqref{eq:torus-hyp}, and let $m_0,m_T\in\cP(\T^d)$ with
$\log m_0,\log m_T\in L^\infty(\T^d)$.
Let $\rho$ be as in~\eqref{eq:torus-bridge-lsi} and assume that
$\kappa\mathsf{c}_s<\rho$.
Let $P_{\mathrm{ref}}$ be the unique finite-cost minimizer
of~\eqref{eq:mf-schrodinger}, and let $m_t = P_{\mathrm{ref},t}$ be its
marginals.
There exist constants $c,C>0$ independent of $N$ and $T$,
such that for all $N\ge 1$, $T\ge c^{-1}$,
all $m_0^N,m_T^N\in\cP((\T^d)^N)$ with
$\mathcal{H}(m_e^N\vert m_e^{\otimes N})<\infty$ for $e=0$, $T$,
and all $t\in[0,T]$, the unique finite-cost minimizer $P_{\mathrm{opt}}^N$
of~\eqref{eq:ps-schrodinger} with marginals $m_t^N=P_{\mathrm{opt},t}^N$
satisfies
\[
\mathcal{H}(m_t^N\vert m_t^{\otimes N})
\le C\bigl(e^{-ct}\mathcal{H}(m_0^N\vert m_0^{\otimes N}) + e^{-c(T-t)}
\mathcal{H}(m_T^N\vert m_T^{\otimes N})+1\bigr).
\]
\end{prop}

We now show that the hypotheses of Theorem~\ref{thm:free-energetic-turnpike}
are satisfied for an autonomous cost $F_t = F$ together with the reference that
corresponds to the equilibrium state.
We assume that $F$ has Sobolev regularity with constants $C_F,B_F<\infty$ in
the sense of Appendix~\ref{app:torus-estimates}.
In particular, we assume that $\delta F(\nu)$ and $\delta^2F(\nu)$ depend
continuously on $\nu$, and are bounded by $C_F$ in $\mathcal H^s/\R$ and by
$B_F$ as quadratic forms on $\mathcal H^{-s}_0$, respectively.
We also assume that $F$ satisfies~\eqref{eq:torus-hyp} and that
$\kappa\le \kappa_0$, where $\kappa_0 = \kappa_0(d,s,C_F,B_F) >0$ is the
threshold of Proposition~\ref{prop:torus-corrector} in
Appendix~\ref{app:torus-estimates}.
By this proposition, the unique minimizer $m_*$ of
$\frac12\mathcal{I}(\cdot\vert\dd x) + F$ satisfies
$\log m_*\in \mathcal H^{s+2}(\T^d)$,
and \eqref{eq:ls} and $\kappa\mathsf{c}_s\le \rho/2$ hold for
some $\rho\ge \rho_0(d,s,C_F)>0$.
The proposition also provides an ergodic corrector $\chi$ that satisfies
Assumption~\ref{assu:Eq} together with $(M_\chi,0)$-regularity.

Consider $m_0 = m_T = m_*$, and let $P_{\mathrm{ref}}$ be the stationary
diffusion with invariant distribution $m_*$ and drift $\nabla\log m_*$.
We show that Assumption~\ref{assu:Ref} is satisfied,
with a decomposition of the density of $P_{\mathrm{ref}}$ with respect to the
reference Brownian motion $R$, defined by $\dd X_t = \sqrt2\dd B_t$,
as in~\eqref{eq:reference-tilt}, and that $P_{\mathrm{ref}}$ is of finite cost.
We start by observing that $m_*$ minimizes
$\frac12\mathcal{I}(\cdot\vert\dd x) + F$,
and that $\log m_* \in \mathcal H^{s+2}(\T^d) \hookrightarrow \mathcal
C^2(\T^d)$.
It then follows that there exists a constant $c_* \in \R$ such that
\[
-2\Delta w_* + \delta F(m_*,\cdot)w_* = c_*w_*,
\]
where $w_* = \sqrt{m_*}$, which is equivalent to
\[
\Delta u_* + \lvert\nabla u_*\rvert^2 = \frac{\Delta w_*}{w_*}
= \frac12\bigl(\delta F(m_*,\cdot) - c_*\bigr),
\]
with $u_* = \frac12\log m_* = \log w_*$.
It turns out that the drift $\nabla\log m_* = 2\nabla u_*$ is bounded,
and that the density of $P_{\mathrm{ref}}$ with respect to $R$ can be written
as
\begin{align}
\frac{\dd P_{\mathrm{ref}}}{\dd R}(X_{[0,T]})
&= \exp\biggl(\int_0^T\nabla u_*(X_t)\cdot\dd X_t -
\int_0^T{\lvert\nabla u_*(X_t)\rvert^2}\dd t\biggr) \nonumber \\
&= \exp\biggl(u_*(X_T) - u_*(X_0) - \int_0^T\bigl(\Delta u_* + \lvert\nabla
u_*\rvert^2\bigr)(X_t)\dd t\biggr) \nonumber \\
&= \sqrt{\frac{m_*(X_T)}{m_*(X_0)}} \exp\biggl(\frac{c_*T}{2} - \frac12
\int_0^T\delta F(m_*,X_t)\dd t\biggr), \label{eq:stationary-tilt}
\end{align}
where the first equality is provided by Girsanov's theorem and the second by
It\^o's formula.
It follows that~\eqref{eq:reference-tilt} is satisfied with the factors
$a_0(x) = m_*(x)^{-1/2}$ and $a_T(x) = e^{c_*T/2}m_*(x)^{1/2}$,
which correspond to the functions $\varphi_0 = -\log m_*$ and
$\varphi_T = \log m_* + c_*T$ and are bounded.
This guarantees that $P_{\mathrm{ref}}$ is of finite cost,
as it is for a diffusion with bounded drift.
We finally remark that the lower bound of~\eqref{eq:mf-eb} holds at $m_*$ with
$\eta = 1 - \kappa\mathsf{c}_s/\rho \ge 1/2$,
since $\kappa\mathsf{c}_s\le \rho/2$.
It follows from Corollary~\ref{cor:mf-uniqueness} that $P_{\mathrm{ref}}$ is
the unique finite-cost minimizer of~\eqref{eq:mf-schrodinger},
as it is for the time-dependent case.
We finally note that Assumption~\ref{assu:End} reduces to
$\mathcal{H}(m_e^N\vert m_*^{\otimes N}) < \infty$ for $e = 0,T$.

We first observe that~\eqref{eq:mf-ent} holds at $m = m_*$ with constant
$\alpha = 1/2$, as follows from the estimates~\eqref{eq:chi-lower-bound} and
\eqref{eq:chi-upper-bound}, together with~\eqref{eq:sobolev-pinsker} in
Appendix~\ref{app:torus-estimates},
\[
-\frac12\mathcal{H}(\nu\vert m_*) \le \chi(\nu\vert m_*)
\le \frac{B_F\mathsf{c}_s}{2\rho}\mathcal{H}(\nu\vert m_*),
\]
for all $\nu\in\cP(\T^d)$, provided $\mathcal{H}(\nu\vert m_*) < \infty$.
Note that the lower bound is valid for all $\nu$,
and can be improved to $0$ when $F$ is flat convex.
We now prove that~\eqref{eq:mf-pl} holds at $m = m_*$,
with $\lambda \in (0, \infty)$, for
\begin{equation}
\label{eq:torus-mf-lambda}
\lambda = \inf_{\substack{\nu\in\cP(\T^d)\setminus\{m_*\}\\
\mathcal{H}(\nu\vert m_*)<\infty}}
\frac{\frac12 \mathcal{I}(\nu\vert m_*)+F(\nu\vert m_*)}{\mathcal F_*(\nu)},
\end{equation}
which is the optimal constant in~\eqref{eq:mf-pl} at $m_*$.
First, $\lambda$ is finite as we can test with a smooth strictly positive
density $\nu \ne m_*$.
In the other direction, $\mathcal{H}(\nu\vert m_*) < \infty$ implies that
\begin{align*}
\mathcal F_*(\nu) &
\le (1 + B_F\mathsf{c}_s/(2\rho))\mathcal{H}(\nu\vert m_*),\\
\frac12 \mathcal{I}(\nu\vert m_*) + F(\nu\vert m_*) &
\ge \eta\rho \mathcal{H}(\nu\vert m_*),
\end{align*}
and hence $\lambda$ has a positive lower bound,
\[
\lambda \ge \frac{\eta\rho}{1 + B_F\mathsf{c}_s/(2\rho)} > 0.
\]
We finally note that $F$ is $(M_F, 0)$-regular and $\chi$ is
$(M_\chi, 0)$-regular, by Proposition~\ref{prop:torus-corrector}(c).
Therefore, for every $0 < \beta < \lambda$,
Theorem~\ref{thm:transfer} implies that the upper bound of~\eqref{eq:eb} and
\eqref{eq:ent} hold on $\cP((\T^d)^N)$,
and \eqref{eq:pl} holds on symmetric distributions with
$\lambda_N \in (\beta, \lambda)$, with constants independent of $N$.
Theorem~\ref{thm:free-energetic-turnpike} then applies.
If $F$ is flat convex, $\alpha$ can be taken to be one
in~\eqref{eq:mf-ent}.

\begin{prop}[Free-energetic turnpike on the torus]
\label{prop:exm-torus-free}
Let $\X = \T^d$, and $F$ satisfy Assumption~\ref{assu:Cost} and Sobolev
regularity, and \eqref{eq:torus-hyp} with $\kappa \le \kappa_0$.
For $m_*, \chi$ as in Proposition~\ref{prop:torus-corrector},
let $P_{\mathrm{ref}}$ be the stationary diffusion with invariant distribution
$m_*$, and let $\lambda \in (0, \infty)$ be the optimal constant
in~\eqref{eq:mf-pl} at $m = m_*$ given by~\eqref{eq:torus-mf-lambda}.
There exists $\Dent \ge 0$ such that for every $0 < \beta < \lambda$,
there exists $C_\beta > 0$, both independent of $N$ and $T$,
such that for all $N\ge 1$, $T \ge \beta^{-1}$,
all symmetric distributions $m_0^N, m_T^N \in\cP((\T^d)^N)$ such that
$\mathcal{H}(m_e^N\vert m_*^{\otimes N})<\infty$ for $e = 0, T$,
and all $t \in [0, T]$,
\[
f_t + \Dent \le C_\beta\bigl(e^{-2\beta t}(f_0 + \Dent) + e^{-2\beta(T-t)}(f_T
+ \Dent) + 1\bigr),
\]
where $P_{\mathrm{opt}}^N$ is the unique finite-cost optimal solution
to~\eqref{eq:ps-schrodinger} with $m_0 = m_T = m_*$ and
$m_t^N = P_{\mathrm{opt},t}^N$, with modulated free energies
$f_t = \mathcal F_{*,N}(m_t^N)$.
The same bound also holds with the left-hand side replaced with
$\mathcal{H}(m_t^N\vert m_*^{\otimes N})$.
\end{prop}

\begin{rem}
\label{rem:torus-euclidean}
We work on $\T^d$ here for two reasons.
First, Theorems~\ref{thm:entropic-turnpike}
and~\ref{thm:free-energetic-turnpike} require~\eqref{eq:ls} uniformly
in time and horizon.
On $\R^d$ this is delicate without convexity.
Possible approaches include the perturbation method of~\cite{lsiut}
and weak log-concavity estimates~\cite{CCEWeakLogConcavity}.
Second, to obtain particle PL constants arbitrarily close to the mean-field
optimal constant in Theorem~\ref{thm:free-energetic-turnpike},
Theorem~\ref{thm:transfer} needs $(M, L)$-regularity of both the running cost
and the ergodic corrector, which appears difficult on $\R^d$.
\end{rem}

\subsection{Displacement convex costs on Euclidean space}
\label{sec:exm-displacement}

Let $\X = \R^d$, and assume that the running cost $F$ is autonomous and
satisfies Assumption~\ref{assu:Cost}.
We assume that $F$ is strongly displacement convex along any coupling
interpolation, as well as semiconcave,
in the sense that for some $0 < \lambda \le K$,
\begin{multline}
\label{eq:disp-hyp}
\frac\lambda2 r(1-r)\int{\lvert y-x\rvert^2}\,\pi(\dd x,\dd y)\\
\le (1-r)F(\nu_0) + rF(\nu_1) - F(\nu_r)\\
\le \frac K2 r(1-r)\int{\lvert y-x\rvert^2}\,\pi(\dd x,\dd y)
\end{multline}
for all $\nu_0,\nu_1\in\cP_2(\R^d)$,
for every coupling $\pi$ of $\nu_0$ and $\nu_1$,
and for every $r\in[0,1]$, where $\nu_r = ((x,y)\mapsto(1-r)x+ry)_\#\pi$.
The mixed intrinsic derivative $D^2F$ is jointly continuous and satisfies
\begin{equation}
\label{eq:disp-regularity}
\lVert D^2F(\nu,x,y)\rVert_{\mathrm{op}} \le K
\qquad \nu\in\cP_2(\R^d),\ x,y\in\R^d.
\end{equation}
We verify the assumptions of Theorem~\ref{thm:entropic-turnpike} at
equilibrium.
Appendix~\ref{app:displacement-estimates} gives the details, including
the proof of Lemma~\ref{lem:exm-ground-state}.

By Lemma~\ref{lem:exm-ground-state},
there exists a minimizer $m_*$ of $\frac12\mathcal{I}(\cdot\vert\dd x) + F$
that satisfies the Hessian bounds
\begin{equation}
\label{eq:ground-state-hessian}
\sqrt\lambda\,\Id \le -\nabla^2\log m_* \le \sqrt K\,\Id.
\end{equation}
Hence, by the Bakry--\'Emery criterion,
the log-Sobolev inequality~\eqref{eq:ls} holds with $\rho=\sqrt\lambda$.
In addition, by Lemma~\ref{lem:disp-coercivity}(a), $m_*$ is unique,
and the lower bound in~\eqref{eq:mf-eb} holds with $\eta=\lambda/(\lambda+K)$.

A particular example is given by the cost of potential and pairwise
interaction:
\[
F(\nu) = \int_{\R^d} U(x)\,\nu(\dd x) + \frac12\iint_{\R^d\times\R^d} W(x
-y)\,\nu(\dd x)\,\nu(\dd y),
\]
where $U,W\in\mathcal C^2(\R^d)$ are such that $W$ is even and
\[
\lambda\Id \le \nabla^2U \le K_U\Id\quad\text{and}\quad 0\le \nabla^2W
\le K_W\Id,
\]
and we may take $K=K_U+K_W$.

Let $m_0 = m_T = m_*$, and let $P_{\mathrm{ref}}$ be the stationary diffusion
with invariant distribution $m_*$ and drift $\nabla\log m_*$.
Since $\sqrt{m_*}$ satisfies the Euler--Lagrange
equation~\eqref{eq:disp-ground-equation} with constant $c_*\in\R$,
equation~\eqref{eq:stationary-tilt} holds again,
so~\eqref{eq:reference-tilt} holds with $a_0 = m_*^{-1/2}$ and
$a_T = e^{c_*T/2}m_*^{1/2}$ (or $\varphi_0 = -\log m_*$ and
$\varphi_T = \log m_* + c_*T$) (see Section~\ref{sec:exm-torus}
and~\cite[Theorems~1 and~2]{LeonardGirsanov}).
Note that the drift $\nabla\log m_*$ is unbounded,
but grows at most linearly, by the Hessian bound
in~\eqref{eq:ground-state-hessian}.
Since $m_*$ has a Gaussian tail, we have
\[
\int{\lvert\nabla\log m_*\rvert^2}\dd m_* < \infty.
\]
Thus, by Girsanov's theorem and It\^o's formula,
\[
\mathcal{H}(P_{\mathrm{ref}}\vert R)
= \frac T4\int{\lvert\nabla\log m_*\rvert^2}\dd m_* < \infty.
\]
Thus, Assumption~\ref{assu:Ref} holds.
As~\eqref{eq:stationary-tilt} holds again,
$P_{\mathrm{ref}}$ is the unique finite-cost minimizer
of~\eqref{eq:mf-schrodinger} (Corollary~\ref{cor:mf-uniqueness}).
Moreover, by~\eqref{eq:ground-state-hessian},
the endpoint potentials $\varphi_0$ and $\varphi_T$ are unbounded,
but at most quadratic, unlike in the torus case.
Since $u_*\in\mathcal C^2(\R^d)$ and $m_*$ has a Gaussian tail,
we have $\varphi_e\in L^1(m_*)$,
and $\sum_{i\in[N]}\lvert\varphi_e(x^i)\rvert$ is integrable with respect to
$m_e^N$, satisfying the integrability requirement of Assumption~\ref{assu:End}
(note that $m_0^N,m_T^N\in\cP_2(\R^{dN})$).
Hence, Assumption~\ref{assu:End} reduces to
$\mathcal{H}(m_e^N\vert m_*^{\otimes N}) < \infty$ for $e=0,T$.
Finally, Lemma~\ref{lem:disp-coercivity}(b) gives the particle energy
bound~\eqref{eq:eb} at $m_t = m_*$ directly,
with constants that only depend on $d$, $\lambda$, and $K$ (and therefore,
not on $N$ and $T$).
Consequently, the application of Theorem~\ref{thm:entropic-turnpike} is
straightforward.

\begin{prop}[Entropic turnpike for displacement convex costs]
\label{prop:exm-disp-entropic}
Suppose that Assumption~\ref{assu:Cost},~\eqref{eq:disp-hyp},
and \eqref{eq:disp-regularity} hold.
Let $m_*$ be the unique minimizer of
$\frac12 \mathcal{I}(\cdot\vert \dd x) + F$ (given by
Lemmas~\ref{lem:exm-ground-state} and \ref{lem:disp-coercivity}).
Then, there exist constants $c,C>0$ depending only on $d$, $\lambda$,
and $K$, such that for all $N\ge 1$, $T\ge c^{-1}$,
and for all endpoint distributions $m_0^N,m_T^N\in\cP_2(\R^{dN})$ with
$\mathcal{H}(m_e^N\vert m_*^{\otimes N})<\infty$ for $e=0,T$, we have
\[
\mathcal{H}(m_t^N\vert m_*^{\otimes N})
\le C\bigl(e^{-ct}\mathcal{H}(m_0^N\vert m_*^{\otimes N}) + e^{-c(T-t)}
\mathcal{H}(m_T^N\vert m_*^{\otimes N}) + 1\bigr)
\]
for all $t\in[0,T]$, where $P_{\mathrm{opt}}^N$ is the unique finite-cost
optimizer of~\eqref{eq:ps-schrodinger} with $m_0 = m_T = m_*$,
and $m_t^N = P_{\mathrm{opt},t}^N$ are the marginals of $P_{\mathrm{opt}}^N$.
\end{prop}

\begin{rem}
The argument here uses no ergodic corrector.
To approach the mean-field dissipation rate via Theorem~\ref{thm:transfer},
one would also need a corrector satisfying Assumption~\ref{assu:Eq} and
the regularity discussed in Remark~\ref{rem:torus-euclidean}.
\end{rem}

\section{Relative formulations}
\label{sec:relative-formulations}

To prove Theorem~\ref{thm:relative-formulations} and
Corollary~\ref{cor:relative-equivalence},
we will use the results of Appendix~\ref{app:finite-entropy-diffusions} with
$S=P_{\mathrm{ref}}^{\otimes N}$.
In the one-particle case, \eqref{eq:reference-tilt} has the form of
Assumption~\ref{assu:Diff} with $W=R$,
$V_r(x) = \frac12\delta F_r(m_r, x)$, and endpoint factors $a_0, a_T$.
By Assumptions~\ref{assu:Ref} and \ref{assu:Cost},
$P_{\mathrm{ref}}$ has finite path second moment and finite relative entropy,
and the second moment of $m_r$ is bounded,
so $V$ is spatially continuous and has quadratic bounds.
Moreover, Assumption~\ref{assu:Diff} is stable under restricting to a time
interval and tensor products.
It follows that Assumption~\ref{assu:Diff} holds for every
$P_{\mathrm{ref},[s,t]}^{\otimes N}$ that we will use below.

\begin{proof}[Proof of Theorem~\ref{thm:relative-formulations}]
\proofstepfirst{(a) Change of reference}
Set $S = P_{\mathrm{ref}}^{\otimes N}$ and $W = R^{\otimes N}$.
By Assumptions~\ref{assu:Ref} and~\ref{assu:End}, the endpoint factors
$a_0, a_T$ in~\eqref{eq:reference-tilt} are finite and positive at the
particle endpoints, with integrable logarithms.
The running potential is integrable by the quadratic bounds and the finite
second moment of the path.
If $\mathcal H(P^N \vert P_{\mathrm{ref}}^{\otimes N}) < \infty$,
it follows by Lemma~\ref{lem:reference-properties}(ii) that
\begin{multline*}
2 \mathcal H(P^N \vert R^{\otimes N})
= 2 \mathcal H(P^N \vert P_{\mathrm{ref}}^{\otimes N})\\
\adjustbin+ \Expect_{P^N} \sum_{i=1}^N \biggl(\varphi_0(X_0^i)
+ \varphi_T(X_T^i) - \int_0^T \delta F_r(m_r, X_r^i) \dd r\biggr).
\end{multline*}
This identity also holds if $\mathcal H(P^N \vert R^{\otimes N}) < \infty$.
Indeed, since the $a_e$ are positive $m_e$-almost everywhere and
$m_e^N \ll m_e^{\otimes N}$, the density in~\eqref{eq:reference-tilt} is
positive $P^N$-almost surely, so $P^N \ll P_{\mathrm{ref}}^{\otimes N}$.
The desired identity follows by subtracting the $P^N$-integrable log-density
from both sides.
We conclude that the two relative entropies are finite simultaneously.
We next consider the running costs,
which are the same up to an integrable term,
which follows from the modulated interaction definition
\begin{multline*}
N F_r(\mu_{\x})
= N F_r(\mu_{\x} \vert m_r) + N F_r(m_r) + \sum_{i=1}^N \delta F_r(m_r, x^i) \\
\adjustbin- N \langle \delta F_r(m_r, \cdot), m_r \rangle.
\end{multline*}
The finite cost of $P_{\mathrm{ref}}$ implies that $r \mapsto F_r(m_r)$ belongs
to $L^1(0,T)$, and the quadratic growth of $\delta F_r(m_r, \cdot)$ and the
second moments of the path imply that the two running integrals differ by an
integrable term and their positive parts are bounded by
Assumption~\ref{assu:Cost}.
The terms linear in $\delta F_r(m_r, \cdot)$ cancel in the sum of the entropy
and running cost.
We find that the two objective functionals have the same effective domain,
and on that domain they differ by the finite constant
\[
\sum_{e \in \{0, T\}} \int_{\X^N} \sum_{i=1}^N \varphi_e(x^i) \, m_e^N(\dd \x)
+ N \int_0^T \bigl(F_r(m_r) - \langle \delta F_r(m_r, \cdot), m_r
\rangle\bigr) \dd r,
\]
which is independent of $P^N$.

\proofstep{(b)--(d) Path laws and marginal flows}
The time-symmetric entropy identity in Lemma~\ref{lem:relative-entropy}(i) is
valid only for Markov distributions.

For (b), assume $P^N \in \cP_2(\mathcal C([0,T]; \X^N))$ with
$\mathcal{H}(P^N \vert P_{\mathrm{ref}}^{\otimes N}) < \infty$.
By Corollary~\ref{cor:markovization},
there is a Markov distribution $\bar P^N$ with the same marginals as $P^N$ and
no larger relative entropy.
Since $P^N$ has finite second moment along its paths,
the marginals of $\bar P^N$ are $W_2$-continuous.
For $\bar P^N$, the relative velocity, continuity equation,
finite kinetic energy, and finite time-integral of the Fisher information
follow immediately, so the resulting control is admissible.
Also, the relative entropy identity guarantees
that~\eqref{eq:path-action-comparison} holds with equality for $\bar P^N$,
which then implies the inequality in~\eqref{eq:path-action-comparison} for
$P^N$.
If $P^N$ is already Markov, then we can simply take $\bar P^N = P^N$ and the
equality is preserved.

The statement in (c) follows from Lemma~\ref{lem:relative-entropy}(ii) for
$P^N$ with prescribed marginals,
relative velocity $w^N$ and finite relative entropy with respect to
$P_{\mathrm{ref}}^{\otimes N}$ and drift
$(b_{\mathrm{ref}, r})^{\oplus N} + w_r^N + \nabla
\log\frac{\nu_r^N}{m_r^{\otimes N}}$.
The assumptions in the lemma are satisfied since $(\nu^N, w^N)$ is admissible.
The endpoint and time-integrated second moments of $P^N$ are finite since
$\nu^N$ is $W_2$-continuous, so Lemma~\ref{lem:reference-properties}(ii)
implies $P^N \in \cP_2(\mathcal C([0,T]; \X^N))$.
Finally, we check the entropy chain rule in (d),
which holds between any two time points of $[s,t]$, including the endpoints.
This follows by Lemma~\ref{lem:relative-entropy}(ii) with
$P_{\mathrm{ref}, [s,t]}^{\otimes N}$.
\end{proof}

\begin{proof}[Proof of Corollary~\ref{cor:relative-equivalence}]
It remains to compare the modulated path
problem~\eqref{eq:ps-schrodinger-modulated} and the control problem in both
directions.
Theorem~\ref{thm:relative-formulations}(a) already compares the two
path problems.
Let $(\nu^N, w^N)$ be an admissible control connecting $m_0^N$ and $m_T^N$.
There is a Markov realization $P^N \in \cP_2(\mathcal C([0,T]; \X^N))$ with the
same marginals and
$\mathcal{H}(P^N \vert P_{\mathrm{ref}}^{\otimes N}) < \infty$ by
Theorem~\ref{thm:relative-formulations}(c).
Adding the modulated interaction to~\eqref{eq:path-action-comparison} gives
\begin{multline*}
2\mathcal{H}(P^N \vert P_{\mathrm{ref}}^{\otimes N}) + N \int_0^T
\Expect_{\nu_r^N}[F_r(\mu_{\vect X} \vert m_r)] \dd r\\
=  \mathcal{H}(m_0^N \vert m_0^{\otimes N}) + \mathcal{H}(m_T^N \vert
m_T^{\otimes N}) + \mathcal A_N^{0,T}(\nu^N, w^N),
\end{multline*}
where the endpoint entropies are finite by Assumption~\ref{assu:End}.
On the other hand, let $P^N$ be a competitor in the effective domain
of~\eqref{eq:ps-schrodinger-modulated}.
It admits an admissible control with the same marginals (and hence the same
running interaction) such that the relative action plus the two endpoint
entropies is no larger than the path
objective~\eqref{eq:ps-schrodinger-modulated} of $P^N$ by
Theorem~\ref{thm:relative-formulations}(b).
Thus the two path problems have the same set of finite-cost minimizers,
possibly empty, and their marginal flows are precisely those of finite-cost
optimal controls.
Note that each admissible control on $[0,T]$ has finite relative entropy at any
time by Theorem~\ref{thm:relative-formulations}(d),
so its restriction to any subinterval $[s,u] \subset [0,T]$ is also
admissible.
Concatenating admissible controls at matching endpoints preserves admissibility
and adds relative actions.
As a consequence, the optimal controls of finite cost are also locally
optimal.
Otherwise, if a segment of the optimal control could be replaced by an
admissible segment of the same endpoints and strictly lower cost,
then the total action would be reduced.
\end{proof}

For $N = 1$, the same reference measure change,
together with~\eqref{eq:ls} and \eqref{eq:mf-eb},
identifies the reference distribution as the unique optimal solution of the
mean-field problem.
The examples in Section~\ref{sec:exm} both rely on this fact.

\begin{cor}[Optimality of the mean-field reference]
\label{cor:mf-uniqueness}
Let the state space $\X$ be $\T^d$ or $\R^d$ and let $(F_t)_{t\in [0,T]}$
satisfy Assumption~\ref{assu:Cost}.
Assume that $P_{\mathrm{ref}} \in \cP_2(\mathcal C([0,T];\X))$ with marginals
$m_t = P_{\mathrm{ref},t}$ has finite cost in~\eqref{eq:mf-schrodinger}.
Moreover, assume that $P_{\mathrm{ref}}$ satisfies~\eqref{eq:reference-tilt}
for some $\varphi_e \in L^1(m_e)$, $e = 0,T$.
If there exist $\rho,\eta > 0$ such that for all $0<t<T$,
$m_t$ satisfies~\eqref{eq:ls} and the lower bound in~\eqref{eq:mf-eb} for
$m = m_t$, $F = F_t$, then $P_{\mathrm{ref}}$ is the unique finite-cost
minimizer of~\eqref{eq:mf-schrodinger}.
\end{cor}

\begin{proof}[Proof of Corollary~\ref{cor:mf-uniqueness}]
For $N = 1$, by our hypotheses Assumption~\ref{assu:Ref} holds and
Assumption~\ref{assu:End} holds with $m_0^1 = m_0$ and $m_T^1 = m_T$.
Let $P \in \cP_2(\mathcal C([0,T];\X))$ with finite cost and $P_0 = m_0$,
$P_T = m_T$.
The entropy change of reference in the proof of
Theorem~\ref{thm:relative-formulations}(a) gives
$\mathcal H(P\vert P_{\mathrm{ref}})<\infty$.
Subtracting the identity for $P_{\mathrm{ref}}$ from that for $P$ cancels
the endpoint terms.
Adding the difference of the mean-field running costs gives
\begin{multline*}
2\mathcal{H}(P\vert R) + \int_0^T F_t(P_t)\dd t - \biggl(2
\mathcal{H}(P_{\mathrm{ref}}\vert R) + \int_0^T F_t(m_t)\dd t\biggr)\\
= 2\mathcal{H}(P\vert P_{\mathrm{ref}}) + \int_0^T F_t(P_t\vert m_t)\dd t.
\end{multline*}
Next, by Theorem~\ref{thm:relative-formulations}(b),
\[
2\mathcal{H}(P\vert P_{\mathrm{ref}})
\ge \frac12\int_0^T\mathcal{I}(P_t\vert m_t)\dd t.
\]
Using the two functional inequalities, we obtain
\[
2\mathcal{H}(P\vert P_{\mathrm{ref}}) + \int_0^T F_t(P_t\vert m_t)\dd t
\ge \eta\rho\int_0^T \mathcal{H}(P_t\vert m_t)\dd t \ge 0,
\]
which shows that $P_{\mathrm{ref}}$ minimizes~\eqref{eq:mf-schrodinger}.
Moreover, if another measure $P$ with finite cost is a minimizer,
then equality forces $P_t = m_t$ for almost all $t \in [0,T]$,
and hence $F_t(P_t\vert m_t) = 0$.
Therefore, $\mathcal{H}(P\vert P_{\mathrm{ref}}) = 0$ and,
hence, $P = P_{\mathrm{ref}}$, which shows that $P_{\mathrm{ref}}$ is the
unique finite-cost minimizer.
\end{proof}

\section{Entropic turnpike}
\label{sec:entropic-turnpike}

To prove Theorem~\ref{thm:entropic-turnpike} for a possibly time-dependent
reference flow, we bound the optimal action on each subinterval $[s,u]$.
By~\eqref{eq:eb} and~\eqref{eq:ls}, its density is at least
$\eta_N\rho h_r-\Dcoer$.
Local optimality gives an upper bound in terms of the entropies at $s$
and $u$ and the defect $\Dup$.
For this bound we construct a flow that reaches the reference flow at a
prescribed time by accelerating the relaxation
(Section~\ref{sec:accelerated-flows}).
The same construction gives a finite-cost competitor for the proof of
well-posedness.
In Section~\ref{sec:discrete-comparison} we combine the bounds on a
partition of $[0,T]$.

\subsection{Connection via accelerated flows}
\label{sec:accelerated-flows}

To bound the action on $[s,t]$, we connect both endpoints to the product
law $m_u^{\otimes N}$ at the midpoint $u=(s+t)/2$.
Under the uncontrolled reference evolution, entropy decays exponentially
by~\eqref{eq:ls}, but the law need not reach $m_u^{\otimes N}$ at time $u$.
We therefore accelerate the relaxation by a factor $q_r$ that blows up at
$r=u$.
Under the lower bound in~\eqref{eq:eb},
the resulting control gives a finite-cost competitor
for~\eqref{eq:ps-schrodinger}.

\begin{lem}[Connection to the reference flow]
\label{lem:accelerated-flow}
Assume Assumptions~\ref{assu:Cost} and \ref{assu:Ref}, \eqref{eq:ls},
and the upper bound in~\eqref{eq:eb}.
Fix $0<s<u<T$ and $\nu_s^N\in\cP_2(\X^N)$ with
$\mathcal{H}(\nu_s^N\vert m_s^{\otimes N})<\infty$.
Define $\omega_N=\sqrt{\rho^2+\rho M_N}$ and
$q_r=\frac{\omega_N}{\rho}\coth\bigl(\omega_N(u-r)\bigr)$, $s\le r<u$.
Then there exists an admissible control $(\tilde\nu^N,\tilde w^N)$ on $[s,u]$
with $\tilde\nu_s^N=\nu_s^N$, $\tilde\nu_u^N=m_u^{\otimes N}$, and
\[
\tilde w_r^N=-q_r\nabla\log\frac{\tilde\nu_r^N}{m_r^{\otimes N}}
\qquad \tilde\nu_r^N\dd r\text{-a.e.},
\]
such that $\dot{\tilde h}_r=-q_r\tilde i_r$ for almost every $r\in(s,u)$ and
$\mathcal A_N^{s,u}(\tilde\nu^N,\tilde w^N)\le q_s\tilde h_s+\Dup(u-s)$,
where $\tilde h_r=\mathcal{H}(\tilde\nu_r^N\vert m_r^{\otimes N})$ and
$\tilde i_r=\mathcal{I}(\tilde\nu_r^N\vert m_r^{\otimes N})$.
The same assertions hold for the time-reversed problem with
$\check m_r=m_{T-r}$, $\check v_r=-v_{T-r}$, $\check F_r=F_{T-r}$.
Moreover, for any $t\in(u,T)$, $\nu_r^N=\check\nu_{T-r}^N$ and
$w_r^N=-\check w_{T-r}^N$ turns admissible controls on $[T-t,T-u]$ into
admissible controls on $[u,t]$ with the same action.
\end{lem}

\begin{proof}[Proof of Lemma~\ref{lem:accelerated-flow}]
Given $\tilde w_r^N$, \eqref{eq:relative-continuity} yields
\[
\partial_r\tilde\nu_r^N
= q_r\Delta\tilde\nu_r^N - \nabla\cdot\bigl(\tilde\nu_r^N (v_r^{\oplus N} +
q_r\nabla\log m_r^{\otimes N})\bigr).
\]
As a first step, assume that this flow exists and satisfies the dissipation
identity $\dot{\tilde h}_r = -q_r\tilde i_r$.
The explosion of $q_r$ will then lead to bounds on the action and the entropy,
thus enforcing $\tilde\nu_u^N = m_u^{\otimes N}$.
Finally, we construct this flow, first for bounded initial density ratios,
and then generalize to arbitrary initial density ratios by truncation.

\proofstep{Step~1: Action and energy estimates}
By~\eqref{eq:relative-action}, the action density of
$(\tilde\nu_r^N, \tilde w_r^N)$ is
\[
\mathcal L_r(\tilde\nu^N, \tilde w^N)
= \frac{q_r^2 + 1}{2}\tilde i_r + N
\Expect_{\tilde\nu_r^N}[F_r(\mu_{\vect X}\vert m_r)].
\]
Temporarily assume that the flow exists on $[s, u)$ and satisfies
$\dot{\tilde h}_r = -q_r\tilde i_r$.
The Riccati equation for $q$, $\dot q_r = \rho(q_r^2 - 1) - M_N$ with
$q_r \ge 1$, will kill the coefficient of $\tilde h_r$.
Indeed, using~\eqref{eq:eb} for an upper bound on the interaction,
then $\dot{\tilde h}_r = -q_r\tilde i_r$,
and finally~\eqref{eq:ls} for the nonpositive coefficient $(1 - q_r^2)/2$ of
$\tilde i_r$, we have
\begin{align}
\nonumber
\mathcal L_r(\tilde\nu^N, \tilde w^N) + \frac{\dd}{\dd r}(q_r\tilde h_r)
&\le \frac{1 - q_r^2}{2}\tilde i_r + (M_N + \dot q_r)\tilde h_r + \Dup
\\
&\le \bigl(\rho(1 - q_r^2) + M_N + \dot q_r\bigr)\tilde h_r + \Dup
= \Dup.
\label{eq:proof-accelerated-flow-1}
\end{align}
In addition, \eqref{eq:ls} implies $\dot{\tilde h}_r \le -2\rho q_r\tilde h_r$,
so
\begin{equation}
\label{eq:proof-accelerated-flow-2}
\tilde h_r \le \tilde h_s
\biggl(\frac{\sinh(\omega_N(u - r))}{\sinh(\omega_N(u - s))}\biggr)^{\!2}.
\end{equation}
Since $q_r \ge 1$ and $q_r \to \infty$ as $r \uparrow u$,
this bound implies that $\tilde h_r = O((u - r)^2)$ and $q_r\tilde h_r \to 0$
as $r \uparrow u$.
Integrating~\eqref{eq:proof-accelerated-flow-1} thus establishes the action
bound of the lemma.
Finally, since $\dot q_r = O((u - r)^{-2})$ and $\tilde h_r = O((u - r)^2)$,
we have
\begin{equation}
\label{eq:proof-accelerated-flow-3}
\int_s^u q_r^2\tilde i_r\dd r
= q_s\tilde h_s + \int_s^u \dot q_r\tilde h_r\dd r < \infty
\end{equation}
as well, which is the integral bound of~\eqref{eq:relative-admissibility}.

\proofstep{Step~2: Construction with bounded density ratios}
The main idea is to first construct a diffusion whose marginals are
$m_r^{\otimes N}$ and then reweight its initial law.
The following diffusion equation is satisfied by the product marginals
$m_r^{\otimes N}$ on each compact subinterval of $[s, u)$, with
\[
\text{drift}
= (b_{\mathrm{ref}, r})^{\oplus N} + (q_r - 1)\nabla\log{m_r^{\otimes N}}.
\]
Since $q$, which is locally bounded on $[s, u)$,
satisfies $q_r \ge 1$, it remains to show that the drift has finite energy in
$m_r^{\otimes N}$, at least on each compact subinterval of $[s, u)$.
The energy of the first term $(b_{\mathrm{ref}, r})^{\oplus N}$,
is controlled by $\mathcal{H}(P_{\mathrm{ref}} \vert R)$,
since the Brownian motion has zero drift,
cf.\ Lemma~\ref{lem:reference-properties}(i).
For the second term, decompose the score function as
\[
\nabla\log m_r = \nabla\log(m_r / R_r) + \nabla\log R_r.
\]
The first part has finite energy under $m_r$,
cf.~\eqref{eq:relative-finite-energy} in
Appendix~\ref{app:finite-entropy-diffusions}.
The second part is shown to have finite energy under $m_r$,
by finding a representation for $R_r$, which is the law of $Y + Z_r$,
where $Y$ has distribution $m_0$ and $Z_r$ is a centered Gaussian with
covariance $2r$, independent of $Y$.
By Jensen's inequality, $\lvert\nabla\log R_r\rvert^2$ is not larger than the
conditional expectation of $\lvert Z_r\rvert^2/(4r^2)$, given $Y + Z_r$,
so $\lvert\nabla\log R_r\rvert^2$ has exponential moments that are uniformly
bounded in $r$, over $[s, u]$, under $R_r$.
Moreover,
$\mathcal{H}(m_r \vert R_r) \le \mathcal{H}(P_{\mathrm{ref}} \vert R)$,
for $s > 0$, so by the entropy inequality
$\int{\lvert\nabla\log R_r\rvert^2}\dd m_r$ is uniformly bounded over $[s, u]$.

On $[s,v]$ with $v<u$, change time to
$\tau(r)=\int_s^r q_\ell\dd\ell$.
The diffusion coefficient becomes $\sqrt2$ and the drift is divided by
$q_r$, so its energy remains finite.
Lemma~\ref{lem:finite-energy}(ii) with Brownian reference started from
$m_s^{\otimes N}$ gives a Markov realization with finite relative entropy.
Uniqueness in this class (Step~5 of its proof) gives consistency in $v$.
Tilt this law by the bounded initial ratio
$(\dd\nu_s^N/\dd m_s^{\otimes N})(X_s)$.
The marginal density ratios are conditional expectations of this tilt.

Both laws have finite entropy relative to the same Brownian law and
their forward drifts agree.
By Lemma~\ref{lem:relative-entropy}(i) applied to each with that reference,
their reversed drifts differ by $2\nabla\log(\tilde\nu_r^N/m_r^{\otimes N})$.
Subtract the two Girsanov log densities relative to the common reversed
Brownian law and take expectation under the tilted law.
The bounded tilt preserves square integrability of both drift
perturbations, so the stochastic integral has zero mean.
The path entropy equals the initial entropy, and hence
\[
\tilde h_s=\tilde h_v+\frac14\int_s^v 4\tilde i_r q_r\dd r,
\]
since $\dd\tau=q_r\dd r$.
By Step~1, \eqref{eq:proof-accelerated-flow-2} and
\eqref{eq:proof-accelerated-flow-3} therefore hold on $[s, u)$,
by exhausting $[s, u)$.
Since $q_r \ge 1$, the relative velocity
$\tilde w_r^N = -q_r\nabla\log(\tilde\nu_r^N / m_r^{\otimes N})$
satisfies~\eqref{eq:relative-admissibility}.
Moreover, by~\eqref{eq:proof-accelerated-flow-2} and the tensorized Talagrand
inequality for $m_r^{\otimes N}$,
\[
W_2(\tilde\nu_r^N, m_u^{\otimes N})
\le \sqrt{2\tilde h_r/\rho} + W_2(m_r^{\otimes N}, m_u^{\otimes N}) \to 0
 \qquad\text{as } r \uparrow u.
\]
On each $[s,v]$ with $v<u$, the bounded tilt preserves the finite
second moment of the path supremum from Lemma~\ref{lem:finite-energy}(ii).
Path continuity and dominated convergence thus give $W_2$-continuity of
$\tilde\nu^N$ on $[s,u)$.
In total, $(\tilde\nu^N, \tilde w^N)$ is an admissible control as claimed.

\proofstep{Step~3: General finite-entropy initial laws}
Since the only dependence of the estimates of Step~1 on the initial law is
through $\tilde h_s$, it remains to approximate $\nu_s^N$ by probability laws
with bounded density ratios, and then take limits.
Let $p = \dd\nu_s^N / \dd m_s^{\otimes N}$,
and consider the sequence of cutoffs
\[
Z_n = \int (p \wedge n) \dd m_s^{\otimes N}, \qquad p_n
= \frac{p \wedge n}{Z_n}, \qquad \nu_s^{N,n} = p_n m_s^{\otimes N}.
\]
Since $Z_n \uparrow 1$, $p_n \le 2p$ for $n$ large,
so by the dominated convergence theorem,
$\nu_s^{N,n}$ converges to $\nu_s^N$ in $W_2$,
with $\mathcal{H}(\nu_s^{N,n} \vert m_s^{\otimes N}) \to \tilde h_s$.
Indeed the energy estimate of Step~1 therefore is uniform in $n$,
for the flow $\nu^n$ of Step~2 starting from $\nu_s^{N,n}$,
with $p_r^n = \dd\nu_r^n / \dd m_r^{\otimes N}$.

It follows from Step~2 that $p_r^n$ is the conditional expectation of $p_n$
under a diffusion that does not depend on $n$.
Therefore for all $r < u$ we have
\[
\lVert p_r^n - p_r^k \rVert_{L^1(m_r^{\otimes N})}
\le \lVert p_n - p_k \rVert_{L^1(m_s^{\otimes N})}.
\]
Hence $\nu_r^n$ converges, uniformly in $r < u$,
in total variation to a limit $\tilde\nu_r^N$.

To upgrade this to $W_2$-convergence in $\R^{dN}$ we need uniform control of
the tails of the second moments.
Since $\int 2p \log(2p) \dd m_s^{\otimes N} < \infty$,
by de la Vall\'ee Poussin's theorem we can find a convex function $\Psi$ that
grows superlinearly compared to $z \log z$, such that
\[
\int \Psi(2p) \dd m_s^{\otimes N} < \infty.
\]
By the conditional Jensen inequality,
$\int \Psi(p_r^n) \dd m_r^{\otimes N}$ is uniformly bounded in $n$ and $r$.
This means that for $\alpha > 0$ small,
\[
\int_{\lvert \x \rvert > L}{\lvert \x \rvert^2} p_r^n \dd m_r^{\otimes N}
\le \frac{1}{\alpha} \int_{\lvert \x \rvert > L}{(p_r^n \log p_r^n)^+} \dd
m_r^{\otimes N} + \frac{1}{\alpha}
\int_{\lvert \x \rvert > L}{e^{\alpha \lvert \x \rvert^2}} \dd m_r^{\otimes N},
\]
making the second moment tails uniformly small as $L \to \infty$,
since by~\eqref{eq:ls} we have uniform Gaussian moments of $m_r^{\otimes N}$ on
$[s,u]$.
The continuity equation yields local equicontinuity in time,
so that $\nu^n$ converges to $\tilde\nu^N$ uniformly in $W_2$,
on $[s,u]$ including the endpoints.

We now need to pass the bounds from Step~1 to the limit.
First fix a compact interior cylinder $[a,b] \times B$,
with $s < a < b < u$, and let $\varphi$ be a smooth vector field with support
in $[a,b] \times B$.
Using that $v_r^{\oplus N}$ and $\nabla \log m_r^{\otimes N}$ are bounded on
$[a,b] \times B$ (see Lemma~\ref{lem:reference-properties}(i)),
we get by integration by parts that
\[
\int_a^b \int{\varphi \cdot \nabla \log\frac{\nu_r^n}{m_r^{\otimes N}}} \dd
\nu_r^n \dd r = - \int_a^b
\int{\bigl(\nabla \cdot \varphi + \varphi \cdot \nabla \log
m_r^{\otimes N}\bigr)} \dd \nu_r^n \dd r,
\]
and the right-hand side converges to the same expression for $\tilde\nu^N$.
For each $n$, Cauchy--Schwarz bounds the left-hand side by
\[
\lVert\varphi\rVert_{L^2(q_r^{-2}\nu_r^n\dd r)}
\biggl(\int_s^u q_r^2\tilde i_r^n\dd r\biggr)^{\!1/2},
\]
where $\tilde i_r^n = \mathcal{I}(\nu_r^n \vert m_r^{\otimes N})$ and the
second factor is uniformly bounded in $n$
(cf.~\eqref{eq:proof-accelerated-flow-3}).
Passing to the limit $n\to\infty$, we have
$\lVert\varphi\rVert_{L^2(q_r^{-2}\nu_r^n\dd r)}\to
\lVert\varphi\rVert_{L^2(q_r^{-2}\tilde\nu_r^N\dd r)}$, so the limiting
right-hand side is bounded by
$\lVert\varphi\rVert_{L^2(q_r^{-2}\tilde\nu_r^N\dd r)}
\bigl(\liminf_n\int_s^u q_r^2\tilde i_r^n\dd r\bigr)^{1/2}$.
By Riesz representation in $L^2(q_r^{-2}\tilde\nu_r^N\dd r)$ (and the chain
rule on $\sqrt{\dd\tilde\nu_r^N/\dd m_r^{\otimes N}+\varepsilon}$ as in
Lemma~\ref{lem:relative-entropy}(i)), $\tilde\nu^N$ has weak scores
$\nabla \log (\tilde\nu_r^N / m_r^{\otimes N})$ on $(s,u)$ that satisfy
\[
\int_s^u q_r^2 \tilde i_r \dd r
\le \liminf_n \int_s^u q_r^2 \tilde i_r^n \dd r.
\]
Since the transport flux $\nu^n v^{\oplus N}$ converges on every compact
interior cylinder (by total variation convergence),
the continuity equation~\eqref{eq:relative-continuity} holds for
$\tilde w_r^N = -q_r \nabla \log (\tilde\nu_r^N / m_r^{\otimes N})$ in the
limit.

The bounds of Step~1 now pass on to the limit by uniform bounds and lower
semicontinuity (in particular,~\eqref{eq:relative-admissibility} holds on
$[s,u]$).
Then Theorem~\ref{thm:relative-formulations}(d) gives
$\dot{\tilde h}_r = -q_r \tilde i_r$,
so the bounds of Step~1 hold with initial entropy $\tilde h_s$.
On an interior interval, the time-reversed reference has current velocity
$\check v_r = -v_{T-r}$ and forward drift
$\check v_r + \nabla \log \check m_r$, both with finite energy by Step~2.
Constructing the same thing in reversed time and flipping back to original time
gives a flow with opposite relative velocity that preserves action.
\end{proof}

\begin{prop}[Entropy bound on the minimal action]
\label{prop:connection}
Suppose that Assumptions~\ref{assu:Cost} and \ref{assu:Ref} hold and
\eqref{eq:ls} and the upper bound in~\eqref{eq:eb} hold.
Then, for $0 \le s < t \le T$ and for $\nu_s^N, \nu_t^N \in \cP_2(\X^N)$ with
$\mathcal{H}(\nu_e^N \vert m_e^{\otimes N}) < \infty$ for $e = s,t$,
\begin{multline}
\label{eq:connection-upper}
\mathsf V_N(s,\nu_s^N;t,\nu_t^N)
\le\biggl(\sqrt{1+\frac{M_N}{\rho}}+\frac{2}{\rho(t-s)}\biggr)
\bigl(\mathcal{H}(\nu_s^N\vert m_s^{\otimes N})
+\mathcal{H}(\nu_t^N\vert m_t^{\otimes N})\bigr)\\
\adjustbin+\Dup(t-s).
\end{multline}
\end{prop}

\begin{proof}[Proof of Proposition~\ref{prop:connection}]
Fix $s < t$ and $\nu_s^N, \nu_t^N$.
We construct $\nu^N$ by joining two flows at $m_u^{\otimes N}$,
where $u = (s+t)/2$:
\[
\nu_s^N \xrightarrow{\text{accelerated flow}} m_u^{\otimes N}
\xleftarrow{\text{accelerated flow}} \nu_t^N.
\]
Write
\[
h_r = \mathcal{H}(\nu_r^N \vert m_r^{\otimes N}) \quad \text{and} \quad i_r
= \mathcal{I}(\nu_r^N \vert m_r^{\otimes N}),
\]
where in particular $h_{e} = \mathcal{H}(\nu_e^N \vert m_e^{\otimes N})$ for
$e = s,t$.

We use Lemma~\ref{lem:accelerated-flow} forward on $[s,u]$ and backward
on $[u,t]$.
Since the lemma requires an interior starting time, we first follow the
uncontrolled reference evolution for a short time at each end.
This also covers $s = 0$ and $t = T$.

\emph{Left half of the flow.} Let $\varepsilon > 0$ be such that
$\varepsilon < u-s$.
We evolve $\nu_s^N$ under $(P_{\mathrm{ref}}^{\otimes N})_{[s,r_0]}$,
where $r_0 = s + \varepsilon$.
The resulting $W_2$-continuous flow $\nu^N$ is given by a relative velocity of
the form
\[
-\nabla \log (\nu_r^N / m_r^{\otimes N}).
\]
This follows from Corollary~\ref{cor:endpoint-evolution},
since~\eqref{eq:ls} and bounded second moments give uniform Gaussian
moments in the interior, extending to the endpoints by lower semicontinuity.
For the entropy and the Fisher information of this flow we have
\[
h_{r_0} \le h_s \quad \text{and} \quad \int_s^{r_0} i_r \dd r
= h_s - h_{r_0},
\]
which follows from~\eqref{eq:reference-evolution} in
Appendix~\ref{app:finite-entropy-diffusions}.
Moreover, the action of this uncontrolled part of the flow on $[s,r_0]$ is at
most
\[
h_s - h_{r_0} + \varepsilon M_N h_s + \varepsilon \Dup,
\]
because of the upper bound in~\eqref{eq:eb}.

We now apply Lemma~\ref{lem:accelerated-flow} to the part of the flow between
$r_0$ and $u$.
It gives an upper bound of
\[
q_{r_0} h_{r_0} + \Dup(u-r_0)
\]
for the action of the accelerated flow from $\nu_{r_0}^N$ to $m_u^{\otimes N}$.
Therefore the action of the whole left half of the flow (i.e.,\ on the time
interval $[s,u]$) is bounded from above by
\[
\begin{aligned}
        & h_s - h_{r_0} + \varepsilon M_N h_s + \varepsilon \Dup + q_{r_0}
h_{r_0} + \Dup(u-r_0) \\
      & \le h_s + (q_{r_0}-1) h_{r_0} + \varepsilon M_N h_s + \Dup(u-s) \\
      & \le (q_{r_0} + \varepsilon M_N) h_s + \Dup(u-s),
\end{aligned}
\]
since $h_{r_0} \le h_s$.

\emph{Right half of the flow.} In an analogous way,
we use the terminal case of Corollary~\ref{cor:endpoint-evolution} to evolve
$\nu_t^N$ backward to $t-\varepsilon$ and the time-reversed flow from
Lemma~\ref{lem:accelerated-flow} to construct the part of the flow between $u$
and $t-\varepsilon$.
Combining the left half and the right half of the flow (i.e.,\ gluing both
halves at $m_u^{\otimes N}$) and letting $\varepsilon \downarrow 0$ gives
\[
\mathsf V_N(s,\nu_s^N;t,\nu_t^N)
\le \frac{\omega_N}{\rho} \coth\Bigl(\frac{\omega_N(t-s)}{2}\Bigr) (h_s +
h_t) + \Dup(t - s),
\]
which implies~\eqref{eq:connection-upper}, because $\coth x \le 1 + x^{-1}$.
\end{proof}

\begin{cor}[Existence and uniqueness of the optimizer]
\label{cor:particle-wellposedness}
Suppose Assumptions~\ref{assu:Cost}, \ref{assu:Ref} and \ref{assu:End},
and \eqref{eq:ls} and \eqref{eq:eb} hold.
Then for any $T > 0$ the particle Schr\"odinger
problem~\eqref{eq:ps-schrodinger} has a unique optimal solution of finite cost.
Moreover, the optimal solution is Markovian and,
if both endpoint laws are symmetric, then so is the optimal solution.
\end{cor}

\begin{proof}[Proof of Corollary~\ref{cor:particle-wellposedness}]
The modulated problem~\eqref{eq:ps-schrodinger-modulated} is an entropy
minimization problem with respect to $P_{\mathrm{ref}}^{\otimes N}$ tilted by
the running interaction.

\proofstepfirst{Step~1: A finite-cost competitor}
Let $(\nu^N, w^N)$ be the admissible control connecting $m_0^N$ to $m_T^N$
constructed in the proof of Proposition~\ref{prop:connection}.
To prove that $(\nu^N, w^N)$ has finite action, we check integrability
of both parts of the potential $V$ along $\nu^N$.
Write
$V_r(\x) = N F_r(\mu_{\x} \vert m_r)$ and
$i_r = \mathcal{I}(\nu_r^N \vert m_r^{\otimes N})$.
It follows from the lower bound in~\eqref{eq:eb},
Assumption~\ref{assu:Cost}, and the moment bound of the reference that there
exists some $C<\infty$ such that
\begin{align*}
\Expect_{\nu_r^N} V_r &\ge -\frac{1-\eta_N}{2} i_r - \Dcoer,\\
V_r^+(\x) &\le C\biggl(1 + \sum_i{\langle x^i\rangle_\X^2}\biggr) + N\lvert
F_r(m_r)\rvert.
\end{align*}
Observe that the map $r\mapsto F_r(m_r)$ is integrable since $P_{\mathrm{ref}}$
has finite cost.
Moreover, $\nu^N$ is $W_2$-continuous.
Therefore,
\[
\int_0^T \Expect_{\nu_r^N} V_r^+ \dd r < \infty.
\]
By admissibility, both the kinetic energy of $(\nu^N, w^N)$ and the time
integral of Fisher information are finite.
It thus follows that
\begin{align*}
\int_0^T \Expect_{\nu_r^N} V_r^- \dd r&
\le \int_0^T \Expect_{\nu_r^N} V_r^+ \dd r + \frac{1-\eta_N}{2}\int_0^T i_r
\dd r + \Dcoer T\\
&< \infty.
\end{align*}
Thus the relative action of $(\nu^N, w^N)$ is finite.

By Theorem~\ref{thm:relative-formulations}(c), a Markov law $\bar P^N$
realizes $(\nu^N, w^N)$ and has finite entropy relative to
$P_{\mathrm{ref}}^{\otimes N}$.
By Lemma~\ref{lem:reference-properties}(ii) in
Appendix~\ref{app:finite-entropy-diffusions},
which applies by Assumptions~\ref{assu:Ref} and \ref{assu:End}, we have
\[
\mathcal{H}(\bar P^N \vert R^{\otimes N}) < \infty,
   \qquad \bar P^N \in \cP_2(\mathcal C([0,T];\X^N)).
\]
Thus $\bar P^N$ is a competitor with finite cost in~\eqref{eq:ps-schrodinger}
by Theorem~\ref{thm:relative-formulations}(a).

\proofstep{Step~2: Entropy minimization with a tilted reference}
To normalize $e^{-G/2}S$, we prove the stronger assertion that
$e^{-pG/2}$ is $S$-integrable for some $p>1$.
We use the margin $p>1$ in the next step.
By~\eqref{eq:path-action-comparison} we have
\[
2\mathcal{H}(P^N \vert S) + p\Expect_{P^N} G \ge -p\Dcoer T,
\]
whenever $P^N \in \cP_2(\mathcal C([0,T];\X^N))$ has
$\mathcal{H}(P^N \vert S) < \infty$ and $G$ is integrable.
Here we write
\begin{align*}
S & = P_{\mathrm{ref}}^{\otimes N},\\
G & = \int_0^T V_r(\vect X_r) \dd r,
\end{align*}
and $p>1$ is a fixed exponent such that $p(1-\eta_N) < 1$.
The preceding inequality follows from the lower bound in~\eqref{eq:eb}.

Consider compact subsets $K \subset \X^N$ and let
\[
Q_K = Z_K^{-1} \one_{B_K} e^{-pG/2} S,
\]
whenever $Z_K > 0$.
Here, $B_K$ is the set of paths on $[0,T]$ that remain in $K$ and
\[
Z_K = \Expect_S\bigl[\one_{B_K} e^{-pG/2}\bigr].
\]
By Assumption~\ref{assu:Cost}, $V_r$ is locally bounded uniformly in time.
Thus $Q_K$ has bounded density relative to $S$, and the preceding
inequality applies to $Q_K$ with left-hand side
\[
2\mathcal{H}(Q_K \vert S) + p\Expect_{Q_K} G = -2\log Z_K.
\]
Hence $Z_K \le e^{p\Dcoer T/2}$.
Exhausting the state space by compact sets and using monotone convergence gives
\[
0 < Z_p \coloneqq \Expect_S e^{-pG/2} \le e^{p\Dcoer T/2} < \infty.
\]
Thus $Z = \Expect_S e^{-G/2}$ satisfies $Z \in (0,\infty)$ and so
\[
\hat S = Z^{-1} e^{-G/2} S
\]
is a probability measure.
We now show that $\mathcal H(\cdot\vert\hat S)$ admits a unique minimizer $Q$
among path laws with marginals $Q_0 = m_0^N$ and $Q_T = m_T^N$.
Indeed, by the entropy inequality
\[
\Expect_{P^N} f \le \mathcal{H}(P^N \vert S) + \log \Expect_S e^f
\]
with $f = (p-1)G^-/2$, we have
\[
\Expect_{P^N} G^- \le \frac{2}{p-1}\Expect_{P^N} f
\le \frac{2}{p-1}\bigl(\mathcal H(P^N\vert S) + \log \Expect_S
e^{(p-1)G^-/2}\bigr).
\]
Moreover,
\[
\Expect_S e^{(p-1)G^-/2} \le 1 + \Expect_S e^{-pG/2} = 1 + Z_p.
\]
This shows that $\Expect_{P^N}G^-$ is bounded from above in terms of
$\mathcal H(P^N\vert S)$.
Note that $\Expect_{P^N}G^+$ is finite since $P^N$ has finite second moments in
its effective domain.
In particular,
\[
2\mathcal{H}(P^N\vert S) + \Expect_{P^N} G
= 2\mathcal{H}(P^N\vert \hat S) - 2\log Z
\]
for any $P^N$ in the effective domain of~\eqref{eq:ps-schrodinger-modulated}.
Since $\bar P^N$ has finite entropy relative to $\hat S$ and the endpoint
constraint set is weakly closed, weak lower semicontinuity and compactness
of the sublevel sets of $\mathcal{H}(\cdot\vert\hat S)$ give a minimizer
$Q$ (see~\cite[Lemma~2.4]{LeonardSurvey}).
Strict convexity gives uniqueness.

\proofstep{Step~3: The original path class and uniqueness}
It remains to show that $Q$ lies in the effective domain
of~\eqref{eq:ps-schrodinger}.
Tensorizing~\eqref{eq:ls} and using the bounded second moments of the
reference process gives uniform Gaussian moments of $m_r^{\otimes N}$
for $0<r<T$, hence also at the endpoints by lower semicontinuity.
Since $Z_p < \infty$, the marginals of $\hat S$ inherit uniform Gaussian
moments (with a smaller exponent) by H\"older's inequality.
By the variational characterization of the entropy,
the second moments of $Q_r$ are uniformly bounded in $r$,
and hence $\Expect_Q G^+ < \infty$.
Moreover,
\[
\Expect_{\hat S} \exp((p-1)G^-\!/2)
   \le \frac{1 + Z_p}{Z},
\]
by decomposing $G$ into its positive and negative parts and using that
\[
e^{-G/2}e^{(p-1)G^-/2}=e^{-pG/2}\qquad\text{when }G<0.
\]
We thus have
\[
\Expect_Q G^- < \infty, \quad \mathcal{H}(Q \vert S) < \infty.
\]
It follows from Lemma~\ref{lem:reference-properties}(ii) and
Assumption~\ref{assu:End} that
\[
Q \in \cP_2(\mathcal C([0,T];\X^N)),
\quad \mathcal{H}(Q \vert R^{\otimes N}) < \infty,
\]
and by Theorem~\ref{thm:relative-formulations}(a) that $Q$ is the unique
finite-cost optimizer for~\eqref{eq:ps-schrodinger}.
The Markovization with respect to $R^{\otimes N}$ (which satisfies
Assumption~\ref{assu:Diff} with $\alpha_e = 1$ and $V = 0$) preserves all
marginals and does not increase the objective by
Corollary~\ref{cor:markovization} and so $Q$ is Markovian by uniqueness.
Finally, $Q$ is symmetric whenever $m_0^N$ and $m_T^N$ are symmetric by
permutation invariance and uniqueness.
\end{proof}

\subsection{Discrete comparison}
\label{sec:discrete-comparison}

The proof of Theorem~\ref{thm:entropic-turnpike} passes from average
action on each cell of a partition of $[0,T]$ to pointwise entropy bounds.
We state the next lemma for any nonnegative functional satisfying a chain
rule and a first-order functional inequality, so that it also applies to
free energy in Section~\ref{sec:free-energetic-turnpike}.

\begin{lem}[Riccati lower bound]
\label{lem:weighted-action}
Let $(\nu^N,w^N)$ be an admissible control on $[s,u]$,
and let $\phi\ge 0$ be an absolutely continuous function on $[s,u]$.
For any vector field $\xi$ satisfying
$\dot\phi_r=\int \xi_r\cdot w^N_r\dd\nu_r^N$, denote the dissipation as
\[
\mathcal D_r=\frac12\int {\lvert \xi_r\rvert^2}\dd\nu_r^N.
\]
If a measurable integrand $\ell$ satisfies,
for some $\lambda>0$ and $\Delta\ge 0$,
\[
\ell_r\ge \frac12\int {\lvert w_r^N\rvert^2}\dd\nu^N_r+\mathcal D_r,\qquad
\mathcal D_r\ge \lambda\phi_r-\Delta,
\]
then for any differentiable weight function $\theta$ with
$\lvert\theta\rvert\le1$ and $\dot\theta=\lambda(1-\theta^2)$, we have
\[
\int_s^u\ell_r\dd r
\ge \theta(u)\phi_u-\theta(s)\phi_s-\frac{\Delta}{\lambda}\bigl(\theta(u)
-\theta(s)\bigr),
\]
and for $s<u$,
\begin{equation}
\label{eq:weighted-pointwise}
\phi_t\le \frac{\Delta}{\lambda}+\frac{1}{\tanh(\lambda(u-s))}
\int_s^u\ell_r\dd r,\qquad t\in[s,u].
\end{equation}
\end{lem}

\begin{proof}[Proof of Lemma~\ref{lem:weighted-action}]
We may assume that $\int_s^u\ell_r\dd r<\infty$.
It follows from the Cauchy--Schwarz inequality and the assumption that
$\dot\phi$
is integrable on $[s,u]$.
The choice of the weight function $\theta$ is such that $\theta\dot\phi$
completes the square in $\ell$, i.e.,
\[
\ell_r-\theta(r)\dot\phi_r
\ge \frac12\lVert w_r^N-\theta(r)\xi_r\rVert_{L^2(\nu_r^N)}^2+(1-\theta(r)^2)
\mathcal D_r.
\]
Using the fact that $\mathcal D_r\ge \lambda\phi_r-\Delta$ and
$1-\theta^2=\dot\theta/\lambda$, we have
\[
\ell_r-\theta(r)\dot\phi_r\ge \dot\theta(r)\phi_r-\Delta(1-\theta(r)^2).
\]
Hence the first bound in the lemma follows by integration on $[s,u]$.
To prove~\eqref{eq:weighted-pointwise}, we set
\[
\theta_-(r)=\tanh(\lambda(r-s)),\qquad\theta_+(r)=\tanh(\lambda(r-u))
\]
on $[s,t]$ and $[t,u]$ respectively.
Notice that $\theta_-(s)=\theta_+(u)=0$.
Applying the first inequality in the lemma with $\theta_-$ on $[s,t]$ and with
$\theta_+$ on $[t,u]$, and summing up, we obtain
\[
\int_s^u\ell_r\dd r
\ge \bigl(\tanh(\lambda(t-s))+\tanh(\lambda(u-t))\bigr)\Bigl(\phi_t
-\frac{\Delta}{\lambda}\Bigr),
\]
and \eqref{eq:weighted-pointwise} follows from the addition formula
$\tanh a+\tanh b\ge \tanh(a+b)$ together with $\int_s^u\ell_r\dd r\ge0$.
\end{proof}

\begin{proof}[Proof of Theorem~\ref{thm:entropic-turnpike}]
Well-posedness and Markovianity follow immediately from
Corollary~\ref{cor:particle-wellposedness}.
Symmetry is also immediate.
We first bound the action of the optimal control from above and below on
sufficiently long subintervals (Step~1).
Next, we translate the double-sided bounds on the action into a recurrence
relation for averaged values on cells of a partition (Step~2).
Finally, Lemma~\ref{lem:weighted-action} allows us to recover the pointwise
entropy estimates (Step~3).

\proofstep{Step~1: Entropy and action bounds}
We start by noticing that with the fundamental time scale
$\tau = (4c_{N})^{-1} = \frac{2\sqrt{1+M_{N}/\rho}}{\eta_{N}\rho}$, we have
\[
\mathcal L_{r} + \Dcoer \ge \frac12 \int {\lvert w_{\mathrm{opt},
r}^{N}\rvert^{2}} \dd m_{r}^{N} + \frac12\eta_{N} i_{r} \ge \eta_{N} \rho
h_{r},
\]
where we used~\eqref{eq:ls} and \eqref{eq:eb}.
Here, as previously, the optimal relative velocity is denoted by
$w_{\mathrm{opt}, r}^{N}$, and
$h_{r} = \mathcal{H}(m_{r}^{N} \vert m_{r}^{\otimes N})$ and
$i_{r} = \mathcal{I}(m_{r}^{N} \vert m_{r}^{\otimes N})$ denote the relative
entropy and relative Fisher information, respectively.
The optimal action density is given by
\[
\mathcal L_{r}
= \frac12 \int {\lvert w_{\mathrm{opt}, r}^{N}\rvert^{2}} \dd m_{r}^{N} +
\frac12 i_{r} + N \Expect_{m_{r}^{N}}[ F_{r}(\mu_{\vect X} \vert m_{r}) ].
\]

The pair $(m^{N}, w_{\mathrm{opt}}^{N})$ is an admissible control with finite
entropy at all times, and it minimizes the relative action on every subinterval
$[s,u]$.
Hence, the action of $(m^{N}, w_{\mathrm{opt}}^{N})$ on $[s,u]$ coincides with
the minimal action $\mathsf V_{N}(s, m_{s}^{N}; u, m_{u}^{N})$ by
Corollary~\ref{cor:relative-equivalence}.

Next, we upper bound the action on each sufficiently long subinterval.

If $u - s \ge 2\tau$, then the prefactor in~\eqref{eq:connection-upper} is no
greater than $2\sqrt{1+M_{N}/\rho} = \eta_{N} \rho \tau$.
Therefore, by Proposition~\ref{prop:connection}, we conclude that
\[
\int_{s}^{u} \mathcal L_{r} \dd r
\le 2\sqrt{1+\frac{M_{N}}{\rho}} \, (h_{s} + h_{u}) + \Dup(u - s).
\]

\proofstep{Step~2: Discrete comparison}
Next, we compare the average entropy on each cell with the action on that cell.
As in the lower bound of Step~1,
we control the average entropy by the action on the cell.
As in the upper bound of Step~1,
we control the action by the entropies at some times in the two neighboring
cells.

Let $n = \lfloor T/(4\tau) \rfloor \ge 1$ and
$\delta = T/n \in [4\tau, 8\tau]$.
Partition $[0,T]$ into $n$ intervals $J_{j} = [j\delta, (j+1)\delta]$.
Define
$G_{j} = \frac{1}{\eta_{N} \rho \delta} \int_{J_{j}} (\mathcal L_{r} + \Dcoer)
\dd r$.

For each interior cell $1 \le j \le n-2$,
let $s \in J_{j-1}$ and $u \in J_{j+1}$.
Then $J_{j} \subset [s,u]$ and $\delta \le u - s \le 3\delta$.
Hence, Step~1 gives
\[
\eta_{N} \rho \delta G_{j} \le \int_{s}^{u} (\mathcal L_{r} + \Dcoer) \dd r
\le \eta_{N} \rho \tau (h_{s} + h_{u}) + 3 (\Dcoer + \Dup) \delta.
\]

Since $\frac1\delta \int_{J_{k}} h_{r} \dd r \le G_{k}$ for $k = j-1$ and
$k = j+1$, averaging over $s \in J_{j-1}$ and $u \in J_{j+1}$ gives
\[
G_{j} \le \frac\tau\delta (G_{j-1} + G_{j+1}) +
\frac{3(\Dcoer + \Dup)}{\eta_{N}\rho}, \qquad \frac\tau\delta \le \frac14.
\]

If $n \ge 2$, fix $s = 0$ and average over $u \in J_{1}$ to get the same result
for the end cell $j = 0$, with $G_{-1} = h_{0}$.
Fix $u = T$ to obtain the symmetric result for $j = n-1$, with $G_{n} = h_{T}$.
If $n = 1$, Step~1 gives the same bound directly on $[0,T]$.
Hence, the inequality holds for all $0 \le j < n$,
with the convention that $G_{-1} = h_{0}$ and $G_{n} = h_{T}$.

This recursion is dominated by a simple function.
Let $\sigma = c_{N} \delta = \delta/(4\tau) \in [1,2]$,
and for $-1 \le j \le n$, set
\[
U_{j} = e^{-c_{N}(j+1)\delta} h_{0} + e^{-c_{N}(n-j)\delta} h_{T} +
\frac{6(\Dcoer + \Dup)}{\eta_{N}\rho}.
\]

Then $U_{-1} \ge h_{0} = G_{-1}$ and $U_{n} \ge h_{T} = G_{n}$.
Moreover, for $0 \le j < n$, we claim that
\[
U_{j} \ge \frac\tau\delta (U_{j-1} + U_{j+1}) + 3(\Dcoer +
\Dup)/(\eta_{N}\rho).
\]

The $h_{0}$-term is bounded as follows,
using $\cosh\sigma \le 2\sigma$ for $\sigma \in [1,2]$:
\[
\frac\tau\delta \bigl( e^{-c_{N} j\delta} + e^{-c_{N} (j+2)\delta} \bigr)
= \frac{\cosh\sigma}{2\sigma} e^{-c_{N}(j+1)\delta} \le e^{-c_{N}(j+1)\delta}.
\]

The same bound holds for the $h_{T}$-term,
and for the constant term we use the fact that $2\tau/\delta \le 1/2$ implies
$(2\tau/\delta) \cdot 6 + 3 \le 6$.

Therefore, the difference $d_{j} = G_{j} - U_{j}$ satisfies
$d_{-1}, d_{n} \le 0$, and $d_{j} \le \frac\tau\delta (d_{j-1} + d_{j+1})$ for
$0 \le j < n$.
Hence $d_{j} \le 0$ for $0 \le j < n$, by the discrete maximum principle:
if $\max_{j} d_{j} > 0$, then the maximum is attained for some $0 \le j < n$,
which implies that
$\max_{j} d_{j} \le (2\tau/\delta) \max_{j} d_{j} \le \frac12 \max_{j} d_{j}$,
a contradiction.
We conclude that $G_{j} \le U_{j}$ for $0 \le j < n$.

\proofstep{Step~3: Pointwise estimate}
Now, take $\phi = \sqrt{\eta_{N}} h$ and
$\xi_{r} = \sqrt{\eta_{N}} \nabla \log (m_{r}^{N}/m_{r}^{\otimes N})$ on the
cell $J_{j}$, and let the density be $\mathcal L_{r} + \Dcoer$.
Then all the assumptions of Lemma~\ref{lem:weighted-action} hold,
by Theorem~\ref{thm:relative-formulations}(d) and \eqref{eq:ls},
with $\lambda = \sqrt{\eta_{N}} \rho$ and $\Delta = 0$.
Hence, for any $t \in J_{j}$, we get
\[
h_{t} \le \frac{\sqrt{\eta_{N}} \rho \delta}{\tanh(\sqrt{\eta_{N}} \rho
\delta)} G_{j} \le 16 \coth(8) \sqrt{\frac{1+ M_{N}/\rho}{\eta_{N}}} G_{j},
\]
where the first inequality is~\eqref{eq:weighted-pointwise} with the choices
given above, and the second uses $\delta \le 8\tau$ and
$\sqrt{\eta_{N}} \rho \delta \ge 8$.
By Step~2, we get
\[
h_{t} \le 16 \coth(8) \sqrt{\frac{1+ M_{N}/\rho}{\eta_{N}}} \, \biggl(
e^{-c_{N} t} h_{0} + e^{-c_{N} (T-t)} h_{T} +
\frac{6(\Dcoer + \Dup)}{\eta_{N}\rho} \biggr),
\]
since $(j+1)\delta \ge t$ and $(n-j)\delta \ge T-t$.
This is~\eqref{eq:entropic-turnpike}, since $96 \coth(8) < 100$.
\end{proof}

\section{Free-energetic turnpike}
\label{sec:free-energetic-turnpike}

We prove Theorem~\ref{thm:free-energetic-turnpike} by comparing action
bounds as before, now using the modulated free energy $\mathcal F_{*,N}$
in place of relative entropy.
Throughout this section we impose Assumption~\ref{assu:Eq} and the
functional inequalities of Section~\ref{sec:mr-chaoticity}.

Up to a bounded diagonal term, Section~\ref{sec:free-energy} identifies
the effective potential energy with half the squared norm of the
Wasserstein gradient of the modulated free energy.
Along a gradient flow of $\mathcal F_{*,N}$, the action therefore equals
the free energy drop up to the integrated diagonal term.

In Section~\ref{sec:gradient-flows} we run a gradient flow from each
endpoint and join the branches over an interval of length
$L=\lambda_N^{-1}$ using Proposition~\ref{prop:connection}.
Lemma~\ref{lem:weighted-action} gives the lower bound.
Section~\ref{sec:continuous-comparison} compares the bounds over sliding
windows.

\subsection{Free energy structure}
\label{sec:free-energy}

We write $F_* = F(\cdot \vert m_*)$ and
$\chi_* = \chi(\cdot \vert m_*)$.
The following compatibility relation holds for the derivative of $\chi_*$ by
Assumption~\ref{assu:Eq}:
\[
D\chi_*(\nu, x) = D\chi(\nu, x) + \nabla\log m_*(x), \qquad D\chi_*(m_*, x)
= 0.
\]
Therefore, the function $\nabla\log m_*$ has at most linear growth and
\[
\lvert D\chi_*(\nu, x) \rvert
\le C\bigl(\langle x \rangle_\X + M_2(\nu)^{1/2}\bigr).
\]
We write $\mathcal E_*(\nu) = \frac12 \mathcal{I}(\nu \vert m_*) + F_*(\nu)$
for the functional appearing below.
The empirical corrector potential is defined by $U_N(\x) = N\chi_*(\mu_{\x})$
and the diagonal trace remainder by
\[
\mathcal R_N(\nu^N)
= \Expect_{\nu^N}\int \tr D^2\chi(\mu_{\vect X}, x, x)\,\mu_{\vect X}(\dd x).
\]
By~\eqref{eq:diagonal-bound},
\[
\lvert\mathcal R_N\rvert \le C_\chi.
\]

\begin{prop}[Free energy identities]
\label{prop:free-energy}
In view of Assumptions~\ref{assu:Cost}, \ref{assu:Ref} and \ref{assu:Eq},
the following statements hold.
\begin{enumerate}[(a)]
\item
For any $\nu \in \cP_2(\X)$,
\begin{equation}
\label{eq:mf-corrector-identity}
F_*(\nu) = \int \biggl(\frac12 \lvert D\chi_*(\nu, x) \rvert^2 - \nabla_x
\cdot D\chi_*(\nu, x) - \nabla\log m_*(x) \cdot D\chi_*(\nu,
x)\biggr)\,\nu(\dd x).
\end{equation}
If $\mathcal{I}(\nu \vert m_*) < \infty$, then
\begin{equation}
\label{eq:mf-free-energy-identity}
\frac12 \lVert D\mathcal F_*(\nu, \cdot) \rVert_{L^2(\nu)}^2
= \mathcal E_*(\nu).
\end{equation}

\item
For any $\nu^N \in \cP_2(\X^N)$ with finite relative Fisher information,
\begin{equation}
\label{eq:ps-free-energy-identity}
\frac12 \int {\lvert D\mathcal F_{*,N}(\nu^N, \cdot) \rvert^2} \dd\nu^N
= \frac12 \mathcal{I}(\nu^N \vert m_*^{\otimes N}) + N\Expect_{\nu^N}
F_*(\mu_{\vect X}) - \mathcal R_N(\nu^N).
\end{equation}
Along any admissible control $(\nu^N, w^N)$,
the action density in~\eqref{eq:relative-action} is invariant under time
reversal.
It is given by
\begin{equation}
\label{eq:free-energy-action}
\mathcal L_r(\nu^N, w^N)
= \frac12 \int \bigl(\lvert w_r^N \rvert^2 + \lvert D\mathcal F_{*,N}(\nu_r^N,
\cdot) \rvert^2\bigr) \dd\nu_r^N + \mathcal R_N(\nu_r^N).
\end{equation}

\item
Along any admissible control $(\nu^N, w^N)$ on $[s,t]$,
the function $r \mapsto \mathcal F_{*,N}(\nu_r^N)$ is absolutely continuous and
satisfies, for all $s \le a \le b \le t$,
\begin{equation}
\label{eq:free-energy-chain}
\mathcal F_{*,N}(\nu_b^N) - \mathcal F_{*,N}(\nu_a^N)
= \int_a^b \int D\mathcal F_{*,N}(\nu_r^N, \cdot) \cdot w_r^N \dd\nu_r^N \dd r.
\end{equation}
\end{enumerate}
\end{prop}

\begin{proof}[Proof of Proposition~\ref{prop:free-energy}]
\proofstepfirst{(a) Mean-field identities}
The corrector equation~\eqref{eq:ergodic-corrector} produces $F(\nu)$ modulo
constants.
The identity~\eqref{eq:mf-corrector-identity} gives the remainder after
subtracting the affine part evaluated at $m_*$.
It remains to determine this part, i.e., identify $\delta F(m_*, \cdot)$.
In the stationary setting, the reference velocity and drift are given by
\[
v_r = 0, \qquad b_{\mathrm{ref},r} = \nabla\log m_*.
\]
(See Lemma~\ref{lem:reference-properties}(i) and
Appendix~\ref{app:finite-entropy-diffusions}.)
The backward Feynman--Kac factor is given by
\[
h_r^+ = c_r \sqrt{m_*}.
\]
The function $\delta F(m_*, \cdot)$ is identified (modulo constants) by noting
that $h_r^+$ satisfies its equation with potential
$\frac12 \delta F(m_*, \cdot)$, see the proof of
Lemma~\ref{lem:reference-properties}(i).
We obtain
\[
\delta F(m_*, \cdot)
= \Delta\log m_* + \frac12 \lvert\nabla\log m_*\rvert^2 + \text{const}.
\]
We now plug $D\chi(\nu, \cdot) = D\chi_*(\nu, \cdot) - \nabla\log m_*$
into~\eqref{eq:ergodic-corrector}.
This gives $F(\nu)$ as the right side of~\eqref{eq:mf-corrector-identity} plus
the integral of $\Delta\log m_* + \frac12 \lvert\nabla\log m_*\rvert^2$ against
$\nu$, plus a constant.
In words, $F(\nu)$ agrees with the right side
of~\eqref{eq:mf-corrector-identity} plus
$\langle \delta F(m_*, \cdot), \nu\rangle$, plus a constant.
Evaluating the latter at $\nu = m_*$, we determine the constant,
using that $D\chi_*(m_*, \cdot) = 0$.
We obtain $F(m_*) + \langle \delta F(m_*, \cdot), \nu - m_*\rangle$ as the
affine functional.
All integrals are finite as a consequence of the continuity and growth bounds
in Assumption~\ref{assu:Eq}.
This proves~\eqref{eq:mf-corrector-identity} for all $\nu \in \cP_2(\X)$.
Next, if $\mathcal{I}(\nu \vert m_*) < \infty$,
we have $D\mathcal F_*(\nu, \cdot) = \nabla\log(\nu / m_*) + D\chi_*(\nu,
\cdot)$.
All integrals are finite as a consequence of the Cauchy--Schwarz inequality,
the finite second moment, the growth bound for $D\chi_*$,
and the space-truncation argument in (b) below for the weak score.
Hence,
\[
\int \nabla\log(\nu / m_*) \cdot D\chi_*(\nu, \cdot) \dd\nu
= -\int \bigl(\nabla_x \cdot D\chi_*(\nu, \cdot) + \nabla\log m_* \cdot
D\chi_*(\nu, \cdot)\bigr) \dd\nu.
\]
Expanding $\frac12 \lVert D\mathcal F_*(\nu, \cdot) \rVert_{L^2(\nu)}^2$ and
using~\eqref{eq:mf-corrector-identity},
we obtain~\eqref{eq:mf-free-energy-identity}.

\proofstep{(b) Particle identities}
At the particle level, the same calculation carries out with an extra trace
term on the diagonal.
The reason is that $D\chi_*(\mu_{\x}, x^i)$ also depends on $x^i$ through
$\mu_{\x}$.
Differentiating $U_N(\x) = N \chi_*(\mu_{\x})$ we obtain
\begin{align*}
\nabla_i U_N(\x) &= D\chi_*(\mu_{\x}, x^i),\\
\nabla_i \cdot D\chi_*(\mu_{\x}, x^i)
&= \nabla_x \cdot D\chi_*(\mu_{\x}, x^i) + \frac1N \tr D^2\chi(\mu_{\x}, x^i,
x^i),
\end{align*}
where we use the notation
$\operatorname{div}_{m_*^{\otimes N}} \nabla U_N = \Delta U_N + \nabla\log
m_*^{\otimes N} \cdot \nabla U_N$.
Summing over $i \in [N]$, applying~\eqref{eq:mf-corrector-identity} at
$\mu_{\x}$, we obtain
\[
\operatorname{div}_{m_*^{\otimes N}} \nabla U_N
= \frac12 \lvert\nabla U_N\rvert^2 - N F_*(\mu_{\x}) + \int \tr
D^2\chi(\mu_{\x}, x, x)\, \mu_{\x}(\dd x)
\]
which grows at most quadratically in $\x$.
On $\R^{dN}$, we write a weak integration by parts with respect to $\nu^N$.
To do so, we introduce a smooth cutoff function $\zeta_R$ on $\R^{dN}$ such
that $\zeta_R = 1$ on $B_R$, $\zeta_R = 0$ outside $B_{2R}$,
and $\lvert\nabla\zeta_R\rvert \le C / R$.
We compute
\[
\int \zeta_R \nabla\log(\nu^N / m_*^{\otimes N}) \cdot \nabla U_N \dd\nu^N
= -\int \zeta_R \operatorname{div}_{m_*^{\otimes N}} \nabla U_N \dd\nu^N -
\int \nabla \zeta_R \cdot \nabla U_N \dd\nu^N.
\]
Since $\nabla U_N$ grows at most linearly, the boundary error vanishes:
\[
\biggl\lvert \int \nabla \zeta_R \cdot \nabla U_N \dd\nu^N \biggr\rvert
\le C_N \int_{\{\lvert\x\rvert \ge R\}} \bigl( 1 + \lvert\x\rvert^2 \bigr)
\dd\nu^N \longrightarrow 0.
\]
On $(\T^d)^N$ we integrate by parts without the cutoff.
Computing
$D\mathcal F_{*,N}(\nu^N, \cdot) = \nabla\log(\nu^N / m_*^{\otimes N}) + \nabla
U_N$,
expanding the square, we obtain~\eqref{eq:ps-free-energy-identity}.
Substituting it into~\eqref{eq:relative-action},
we obtain~\eqref{eq:free-energy-action}.

\proofstep{(c) Free energy chain rule}
The entropy part of $\mathcal F_{*,N}$ is dealt with in
Theorem~\ref{thm:relative-formulations}(d).
It remains to treat the corrector part.
Using the continuity equation and testing with the spatially cutoff $U_N$,
we obtain
\[
\int U_N \dd\nu_b^N - \int U_N \dd\nu_a^N
= \int_a^b \int \nabla U_N \cdot w_r^N \dd\nu_r^N \dd r
\]
for all $a, b \in [s, t]$.
The right side is integrable by Cauchy--Schwarz and the bound on the second
moment.
Finally, the endpoints are identified by $W_2$-continuity of $\nu^N$ and the
quadratic growth of $U_N$.
Adding the entropy chain rule we obtain~\eqref{eq:free-energy-chain}.
\end{proof}

For all admissible controls $(\nu^N, w^N)$ on $[s, t]$ we have the action
formulation
\begin{equation}
\label{eq:free-energy-square}
\begin{aligned}
\mathcal A_N^{s,t}(\nu^N,w^N)
&=\mathcal F_{*,N}(\nu_s^N)-\mathcal F_{*,N}(\nu_t^N)\\
&\quad+\int_s^t\biggl(\frac12\int
{\lvert w_r^N+D\mathcal F_{*,N}(\nu_r^N,\cdot)\rvert^2}\dd\nu_r^N
+\mathcal R_N(\nu_r^N)\biggr)\dd r,
\end{aligned}
\end{equation}
by~\eqref{eq:free-energy-action} and \eqref{eq:free-energy-chain}.
The quadratic velocity terms disappear along the gradient flow velocities
$w_r^N = -D\mathcal F_{*, N}(\nu_r^N, \cdot)$.

For each $\nu^N \in \cP_2(\X^N)$ with finite relative Fisher information
satisfying~\eqref{eq:pl}, we have the gradient form of~\eqref{eq:pl}
\begin{equation}
\label{eq:pl-gradient}
\frac12 \int \lvert D\mathcal F_{*, N}(\nu^N, \cdot) \rvert^2 \dd\nu^N
\ge \lambda_N \mathcal F_{*, N}(\nu^N) - \Drel - C_\chi,
\end{equation}
by~\eqref{eq:ps-free-energy-identity}, \eqref{eq:pl},
and $\mathcal R_N \le C_\chi$.

\begin{lem}[Free energy gradient flow]
\label{lem:gradient-flow}
Assume Assumptions~\ref{assu:Cost}, \ref{assu:Ref}, and \ref{assu:Eq}.
For every $\nu^N \in \cP_2(\X^N)$ with
$\mathcal{H}(\nu^N \vert m_*^{\otimes N}) < \infty$,
there exists a $W_2$-continuous flow $\tilde \nu^N$ emanating from $\nu^N$ such
that, with $\tilde w_r^N = -D\mathcal F_{*, N}(\tilde \nu_r^N, \cdot)$,
$(\tilde \nu^N, \tilde w^N)$ is an admissible control on each finite interval
and satisfies
\begin{equation}
\label{eq:gradient-flow-dissipation}
\mathcal F_{*, N}(\tilde \nu_t^N) + \int_0^t
\int{ \lvert D\mathcal F_{*, N}(\tilde \nu_r^N, \cdot) \rvert^2 }
\dd \tilde \nu_r^N \dd r = \mathcal F_{*, N}(\nu^N)
\qquad t \ge 0.
\end{equation}
Moreover, $\tilde \nu^N$ can be chosen to be symmetric if $\nu^N$ is symmetric.
\end{lem}

\begin{proof}[Proof of Lemma~\ref{lem:gradient-flow}]
We introduce the gradient flow (Fokker--Planck equation)
\[
\partial_r \tilde \nu_r^N
= \Delta \tilde \nu_r^N - \nabla \cdot \bigl( \tilde \nu_r^N \bigl( \nabla
\log m_*^{\otimes N} - \nabla U_N \bigr) \bigr), \quad \tilde \nu_0^N = \nu^N,
\]
which is well-defined since $m_*$ is stationary.
The drift term is locally Lipschitz and of at most linear growth by
Assumption~\ref{assu:Eq}.
We thus derive the well-known second moment Gr\"onwall bound through a drift
truncation argument and It\^o's formula
\[
\sup_{0 \le r \le t} M_2(\tilde \nu_r^N)
\le C_{N,t} \bigl( 1 + M_2(\nu^N) \bigr), \quad t < \infty,
\]
and use it to show the existence of a $W_2$-continuous solution.
We further deduce that
\[
\int_0^t \int{ \lvert \nabla U_N \rvert^2 } \dd \tilde \nu_r^N \dd r < \infty
\qquad t < \infty.
\]
Applying Lemmas~\ref{lem:finite-energy}(ii) and \ref{lem:relative-entropy}(i),
we obtain an admissible control on time intervals of length at most $T$,
by using the reference measure $P_{\mathrm{ref}}^{\otimes N}$ and the drift
perturbation $- \nabla U_N$.
It has relative velocity
$- \nabla \log (\tilde \nu_r^N / m_*^{\otimes N}) - \nabla U_N = - D\mathcal
F_{*, N}(\tilde \nu_r^N, \cdot)$
and finite relative entropy at the end of the interval,
cf.\ Appendix~\ref{app:finite-entropy-diffusions}.
Additionally, iterating across consecutive intervals allows us to propagate
admissibility over time intervals of arbitrary length.
Taking $w^N = - D\mathcal F_{*, N}$ in the chain
rule~\eqref{eq:free-energy-chain} shows
that~\eqref{eq:gradient-flow-dissipation} holds.
The drift term is invariant under particle permutation.
The corresponding stochastic differential equation has unique pathwise
solutions; hence the marginals of the solution provide a symmetric flow
$\tilde \nu^N$ whenever $\nu^N$ is symmetric.
\end{proof}

\subsection{Connection via gradient flows}
\label{sec:gradient-flows}

We then bound the minimal action on $[s,u]$ from above.
To do so, we flow the two endpoints inward along the gradient flow of
$\mathcal F_{*,N}$, and then connect the two resulting interior states using
Proposition~\ref{prop:connection}.
By~\eqref{eq:free-energy-square},
the action for each branch reduces to the drop in free energy,
up to a diagonal term $\mathcal R_N$.
The connection cost is bounded by a constant times the sum of the
entropies of the two interior states.
By~\eqref{eq:ent}, their free energies control these entropies and decay
along the branches.

\begin{lem}[Free energy bound on the minimal action]
\label{lem:free-energy-upper}
Let Assumptions~\ref{assu:Cost}, \ref{assu:Ref}, and \ref{assu:Eq} hold,
and suppose that~\eqref{eq:ls}, the upper bound in~\eqref{eq:eb},
\eqref{eq:ent}, and \eqref{eq:pl} (possibly only on symmetric distributions)
hold.
Set
\begin{align*}
&L = \lambda_N^{-1},\quad \Delta = \Drel + C_\chi + \lambda_N\Dent, \\
&q  = \biggl( \frac{\sqrt{1 + M_N/\rho} + 2\lambda_N/\rho}{\alpha_N} - 1
\biggr)_{\!+}.
\end{align*}
Let $0 \le s < u \le T$ with $u-s \ge L$,
and let $\nu_s^N,\nu_u^N \in \cP_2(\X^N)$ with
$\mathcal{H}(\nu_e^N \vert m_*^{\otimes N}) < \infty$, $e=s,u$.
If~\eqref{eq:pl} only holds on symmetric distributions,
assume that both are symmetric.
We then have, with the shorthand $f_e = \mathcal F_{*,N}(\nu_e^N)$, $e=s,u$,
\begin{equation}
\label{eq:free-energy-upper-general}
\begin{aligned}
&\mathsf V_N(s,\nu_s^N; u,\nu_u^N) + C_\chi(u-s) \\
&\quad \le f_s + f_u + 2\Dent
+ q \bigl( e^{-2\lambda_N\tau_-} (f_s + \Dent) + e^{-2\lambda_N\tau_+}(f_u
+\Dent)
\bigr) \\
&\qquad + \frac{\Dup + C_\chi + 2q \Delta}{\lambda_N} + 2C_\chi(u-s-L),
\end{aligned}
\end{equation}
for all $\tau_-, \tau_+ \ge 0$ with $\tau_- + \tau_+ = u-s-L$.
In particular, for every $t \in [s,u]$,
\begin{align*}
&\mathsf V_N(s,\nu_s^N; u,\nu_u^N) + C_\chi(u-s) \\
&\quad \le f_s + f_u + 2\Dent
+ q e^2 \bigl( e^{-2\lambda_N(t-s)} (f_s + \Dent) + e^{-2\lambda_N(u-t)}(f_u
+\Dent)
\bigr) \\
&\qquad + \frac{\Dup + C_\chi + 2q \Delta}{\lambda_N} + 2C_\chi(u-s-L).
\end{align*}
\end{lem}

Observe that $\lvert \mathcal R_N \rvert \le C_\chi$,
and thus that the shifted action density $\mathcal L_r + C_\chi$ is
nonnegative, and matches the term $C_\chi(u-s)$ on the left-hand side.
Thus, Lemma~\ref{lem:weighted-action} can also be invoked to lower bound the
shifted action density.

\begin{proof}[Proof of Lemma~\ref{lem:free-energy-upper}]
We find the gradient flows $(\tilde \nu^{N,-}, \tilde w^{N,-})$ and
$(\tilde \nu^{N,+}, \tilde w^{N,+})$ from $\nu_s^N$ and $\nu_u^N$,
respectively, given by Lemma~\ref{lem:gradient-flow}.
We write $\tilde f_\pm(r)$ for the value
$\mathcal F_{*,N}(\tilde \nu_r^{N,\pm})$.
The flow is symmetric if the endpoints are symmetric.
Since the solutions are admissible,
they have finite relative Fisher information for almost every $r$ and again
by~\eqref{eq:pl-gradient} and \eqref{eq:gradient-flow-dissipation} we thus have
the estimate
\[
\dot{\tilde f}_\pm(r)
= -\int{\lvert D\mathcal F_{*,N}(\tilde \nu_r^{N,\pm},\cdot)\rvert^2}
\dd \tilde \nu_r^{N,\pm} \le -2\lambda_N \tilde f_\pm(r) + 2(\Drel + C_\chi)
\]
for almost every $r \ge 0$, so that by integration we have for all $r \ge 0$:
\begin{equation}
\label{eq:proof-free-energy-upper-1}
\begin{aligned}
\tilde f_-(r) + \Dent &\le e^{-2\lambda_N r} (f_s + \Dent)
+ \Delta/\lambda_N,\\
\tilde f_+(r) + \Dent &\le e^{-2\lambda_N r} (f_u + \Dent)
+ \Delta/\lambda_N.
\end{aligned}
\end{equation}
In particular, this shows that the action satisfies
\[
\mathcal A_N^{0,r}(\tilde \nu^{N,\pm}, \tilde w^{N,\pm}) + C_\chi r
\le \tilde f_\pm(0) - \tilde f_\pm(r) + 2C_\chi r
\]
for all $r \ge 0$ by~\eqref{eq:free-energy-square},
using that $\mathcal R_N + C_\chi \le 2C_\chi$.

The reference process is stationary,
so that we can start the gradient flows at any time.
By~\eqref{eq:free-energy-action} the action is unchanged under time reversal,
and so we can traverse the final gradient flow in reverse.
The path
\[
\nu_s^N
\xrightarrow[\tau_-]{\text{gradient flow}}
\tilde\nu_{\tau_-}^{N,-}
\xleftrightarrow[L]{\text{connection}}
\tilde\nu_{\tau_+}^{N,+}
\xleftarrow[\tau_+]{\text{gradient flow}}
\nu_u^N
\]
is admissible since the flows are $W_2$-continuous and match at the junctions.
We choose the nonnegative times $\tau_\pm$ such that
$\tau_- + \tau_+ = u - s - L$, to leave time $L$ for the connection segment.
The action of the extended path is the sum of the actions of the flows and the
connection since the last flow is traversed in reverse.

Given $\tau_\pm$, we can use Proposition~\ref{prop:connection} to find the
action of the connection segment,
and \eqref{eq:ent} to bound the relative entropy.
Since $\tilde f_\pm(\tau_\pm) + \Dent \ge 0$,
we have by Proposition~\ref{prop:connection}:
\begin{align*}
&\mathsf V_N(s+\tau_-, \tilde \nu_{\tau_-}^{N,-}; u - \tau_+, \tilde
\nu_{\tau_+}^{N,+})
+ C_\chi L\\
&\le \bigl(\sqrt{1 + M_N/\rho} + 2 \lambda_N/\rho\bigr)\sum_\pm
\mathcal{H}(\tilde \nu_{\tau_\pm}^{N,\pm} \vert m_*^{\otimes N}) + (\Dup +
C_\chi) L\\
&\le (1 + q) \bigl(\tilde f_-(\tau_-) + \tilde f_+(\tau_+) + 2\Dent\bigr)
+(\Dup + C_\chi) L.
\end{align*}
We can now sum the upper bounds for the action to get
\begin{align*}
\mathsf V_N(s,\nu_s^N; u, \nu_u^N) + C_\chi (u-s)
&\le f_s + f_u + 2\Dent + q\bigl(\tilde f_-(\tau_-) + \tilde f_+(\tau_+) +
2\Dent\bigr)\\
&\quad + (\Dup + C_\chi) L + 2C_\chi (u-s-L).
\end{align*}
The estimate~\eqref{eq:free-energy-upper-general} now follows
from~\eqref{eq:proof-free-energy-upper-1}.

We conclude by showing the second estimate in the lemma.
Given $t \in [s,u]$, we partition the time $u - s - L$ between the flows in
proportion to $t$:
\[
\tau_- = \Bigl(1 - \frac L{u-s}\Bigr) (t - s) \ge t - s - L,\quad
\tau_+ = \Bigl(1 - \frac L{u-s}\Bigr) (u - t) \ge u - t - L.
\]
Using that $\lambda_N L = 1$, we thus have
\[
e^{-2\lambda_N\tau_-} \le e^2 e^{-2\lambda_N (t-s)},\quad
e^{-2\lambda_N\tau_+} \le e^2 e^{-2\lambda_N (u-t)}.
\qedhere
\]
\end{proof}

\subsection{Continuous comparison}
\label{sec:continuous-comparison}

Lemmas~\ref{lem:free-energy-upper} and \ref{lem:weighted-action} can be used to
control the free energy at time $t$ in terms of the free energy at the
endpoints of \emph{any} window $[s,u]$ of length at least $L$ that includes
$t$.
The first lemma below turns such a type of window-boundary bound into a bound
on the whole time interval $[0,T]$.
The first lemma applied to the symmetric window bound leads to the turnpike
estimate with the prefactor $A_N$ at the endpoints.
The second lemma gives an asymmetric window bound that reduces this prefactor
to $1+\varepsilon$ for the long-time domain.

\begin{lem}[Continuous window comparison]
\label{lem:continuous-window}
Let $g\ge 0$ be a continuous function on $[0,T]$.
Assume that $\lambda,L>0$, $p\ge 1$, $\Delta,\Omega\ge 0$ and $T\ge L$.
Suppose that whenever $0\le s\le t\le u\le T$ with $u-s\ge L$,
\[
g_t\le p\bigl(e^{-2\lambda (t-s)}g_s+e^{-2\lambda (u-t)}g_u\bigr)+\Delta
+\Omega(u-s).
\]
Then for all $t\in [0,T]$,
\[
g_t\le 2p\bigl(e^{-2\beta t}g_0+e^{-2\beta (T-t)}g_T\bigr)+2\Delta+4\ell \Omega
\]
where $0<\beta<\lambda$,
\[
\ell=\max\biggl\{L,\frac{\log(4p)}{2(\lambda-\beta)}\biggr\}.
\]
\end{lem}

\begin{proof}[Proof of Lemma~\ref{lem:continuous-window}]
Let
\[
U(t)=2p\bigl(e^{-2\beta t}g_0+e^{-2\beta (T-t)}g_T\bigr)+2\Delta+4\ell \Omega
\]
and compare $g$ to $U$ using a monotone contraction.
If $T\le 2\ell$, $g\le U$ follows immediately from the assumption on
$[s,u]=[0,T]$.
Assume that $T> 2\ell$.
Set
\[
s(t)=\max(0,t-\ell) \qquad \text{and} \qquad u(t)=\min(T,t+\ell)
\]
so that $u(t)-s(t)\ge \ell\ge L$.
For any bounded function $h$ defined on $(0,T)$,
set $h(0)=g_0$ and $h(T)=g_T$, and define
\[
(\mathcal T h)(t)
=p e^{-2\lambda (t-s(t))}h(s(t))+p e^{-2\lambda (u(t)-t)}h(u(t))
+\Delta+\Omega(u(t)-s(t)).
\]
Then $g\le \mathcal T g$ on $(0,T)$.
Since each interior evaluation point is distance $\ell$ from $t$,
$\mathcal T$ is monotone and contractive in the supremum norm,
with contraction constant at most $2p e^{-2\lambda \ell }\le \frac12$.
It remains to verify that $\mathcal T U\le U$.
Indeed, for the interior window $[t-\ell,t+\ell]$,
$p e^{-2\lambda \ell }U(t\pm \ell)\le U(t)/4$ provided
$p e^{-2(\lambda-\beta)\ell }\le \frac14$,
which is the case from the selection of $\ell$,
and $\Delta+\Omega(u(t)-s(t))\le \Delta+2\ell \Omega\le U(t)/2$,
so $\mathcal T U(t)\le U(t)$.
For $t<\ell$, write $U=U_0+U_T+C$ where $U_0,U_T$ are the two exponential
boundary terms and $C=2\Delta+4\ell \Omega$.
Then $\mathcal T U(t)\le \frac34 U_0(t)+\frac14 U_T(t)+\frac34 C\le U(t)$ since
the boundary terms at the left satisfy $p e^{-2\lambda t}g_0\le U_0(t)/2$,
the interior terms are at most $U(t)/4$ and the remainder is at most $C/2$.
By symmetry, $\mathcal T U(t)\le U(t)$ for $t$ close to the right endpoint.
Hence $U$ is a supersolution, i.e., $\mathcal T U\le U$.
Since $\mathcal T$ is contractive in the supremum norm on $(0,T)$,
it has a unique bounded fixed point $g^\star$.
Then $g\le \mathcal T^n g$ and $\mathcal T^n U\le U$ for all $n$.
Since $\mathcal T^n g$ and $\mathcal T^n U$ both converge uniformly to
$g^\star$, it follows that $g\le g^\star\le U$.
\end{proof}

\begin{lem}[Asymmetric window estimate]
\label{lem:asymmetric-window}
Assume the hypotheses of Lemma~\ref{lem:free-energy-upper} and take
$L,\Delta,q$ as in its statement.
Let $A_N$ and $D_{N,\beta}$ be as in Theorem~\ref{thm:free-energetic-turnpike}
for some $0<\beta<\lambda_N$.
Let $(\nu^N,w^N)$ be admissible on $[0,T]$ and minimize the relative action
among all admissible controls with the same endpoints on each subinterval.
If~\eqref{eq:pl} holds only for symmetric distributions,
let $(\nu^N,w^N)$ have symmetric marginals.
Set
\[
g_r=\mathcal F_{*,N}(\nu_r^N)+\Dent.
\]
Then, for any $\varepsilon>0$,
\begin{multline}
\label{eq:free-energy-asymmetric-window}
g_t\le (1+\varepsilon/2)e^{-2\lambda_N (t-s)}g_s+K_\varepsilon
e^{-2\lambda_N (u-t)}g_u\\
\adjustbin+\frac52A_N(1+\varepsilon^{-1})D_{N,\beta}
+\frac{2C_\chi}{j_\varepsilon}(u-s)
\end{multline}
for all $0\le s\le t<u\le T$ with $u-t\ge R_\varepsilon+L$, where
\begin{align*}
R_\varepsilon&=\frac{\log(4A_N(1+\varepsilon^{-1})^2)}{2\lambda_N}, &
h_\varepsilon&=\frac\varepsilon{4(1+\varepsilon)},\\
j_\varepsilon&=h_\varepsilon(1-h_\varepsilon/4), &
K_\varepsilon&=32A_N^2(1+\varepsilon^{-1})^3.
\end{align*}
\end{lem}

The symmetric window bound in Step~2 of the proof of
Theorem~\ref{thm:free-energetic-turnpike} follows from
Lemma~\ref{lem:weighted-action} because the Riccati weight gives comparable
prefactors at both endpoints.
In Lemma~\ref{lem:asymmetric-window}, the weight on $[s,t]$ ends slightly
above $-1$, leaving a prefactor close to $1$ at $s$ and a large prefactor
$K_\varepsilon$ at $u$.
When $u$ is far from $t$, the factor $e^{-2\lambda_N(u-t)}$ absorbs the
latter.

\begin{proof}[Proof of Lemma~\ref{lem:asymmetric-window}]
Write $h=h_\varepsilon$ and $j=j_\varepsilon$.
Finally, set $\ell_r=\mathcal L_r(\nu^N,w^N)+C_\chi$.

\proofstep{Step~1: Lower bound}
We have
\[
\ell_r
\ge \frac12\int\Bigl(\lvert w_r^N\rvert^2+\lvert D\mathcal F_{*,N}
\bigl(\nu_r^N,\cdot\bigr)\rvert^2\Bigr)\dd\nu_r^N,
\]
where we used~\eqref{eq:free-energy-action} together with
$\mathcal R_N+C_\chi\ge0$.
As in the previous proof, \eqref{eq:ent} together with~\eqref{eq:pl-gradient}
implies that for almost all $r$,
\[
g_r\ge 0, \qquad \frac12\int
{\lvert D\mathcal F_{*,N}\bigl(\nu_r^N,\cdot\bigr)\rvert^2}\dd\nu_r^N
\ge \lambda_N g_r-\Delta.
\]
Together with~\eqref{eq:free-energy-chain},
the assumptions of Lemma~\ref{lem:weighted-action} are fulfilled with $\phi=g$,
$\xi=D\mathcal F_{*,N}$, the integrand $\ell$,
and the constants $\lambda_N$ and $\Delta$.
Now set
\[
\theta_-(r)=\tanh\bigl(\lambda_N(r-t)+a\bigr), \qquad \theta_+(r)
=\tanh\bigl(\lambda_N(r-t)+b\bigr),
\]
where $a$ and $b$ are such that $\tanh a=-1+h$ and $\tanh b=-1+h^2/4$,
so that $\theta_-(t)-\theta_+(t)=h-h^2/4=j$.
Each of these Riccati weights has increment at most $2$.
Applying Lemma~\ref{lem:weighted-action} on $[s,t]$ and $[t,u]$ and summing,
we conclude that
\begin{equation}
\label{eq:proof-asymmetric-window-1}
\int_s^u\ell_r\dd r
\ge j g_t-\theta_-(s)g_s+\theta_+(u)g_u-\frac{4\Delta}{\lambda_N}.
\end{equation}

\proofstep{Step~2: Upper bound}
On the upper-bound side, the idea is that the flow branch emanating from $s$
will go beyond $t$ by time $R_\varepsilon$,
so the free energy passed from $s$ will be small.
With this in mind, we set $\tau_-=t-s+R_\varepsilon$ and
$\tau_+=u-t-R_\varepsilon-L\ge0$.
Since $(\nu^N,w^N)$ minimizes the action on $[s,u]$, as $u-s\ge u-t\ge L$,
the left-hand side of~\eqref{eq:proof-asymmetric-window-1} is equal to
$\mathsf V_N(s,\nu_s^N;u,\nu_u^N)+C_\chi(u-s)$.
Applying~\eqref{eq:free-energy-upper-general} with $t,s,u,\tau_-,\tau_+$ as
above, we obtain
\begin{IEEEeqnarray*}{rCl}
\int_s^u\ell_r\dd r
&\le& g_s+g_u+q\bigl(e^{-2\lambda_N(t-s+R_\varepsilon)}g_s
+e^{-2\lambda_N(u-t-R_\varepsilon-L)}g_u\bigr)\\
&&\adjustbin+\frac{\Dup+C_\chi+2q\Delta}{\lambda_N}+2C_\chi(u-s).
\end{IEEEeqnarray*}
It follows that
\[
g_t
\le P_-g_s+P_+g_u+\frac{(2q+4)\Delta+\Dup+C_\chi}{\lambda_N j}
+\frac{2C_\chi}{j}(u-s),
\]
where
\[
P_-=\frac{1+\theta_-(s)}{j}+\frac qje^{-2\lambda_N(t-s+R_\varepsilon)}, \qquad
P_+=\frac{1-\theta_+(u)}{j}+\frac qje^{-2\lambda_N(u-t-R_\varepsilon-L)}.
\]

\proofstep{Step~3: The constants}
We have $1+\tanh x\le2e^{2x}$ and $e^{2a}=(1+\tanh a)/(1-\tanh a)=h/(2-h)$.
Therefore
\[
\frac{1+\theta_-(s)}{j}
\le \frac{2e^{2a}}{j}e^{-2\lambda_N(t-s)}
=\frac{e^{-2\lambda_N(t-s)}}{(1-h/2)(1-h/4)}.
\]
Similarly, since $1-\tanh x\le2e^{-2x}$ and $e^{-2b}=(2-h^2/4)/(h^2/4)$,
\[
\frac{1-\theta_+(u)}{j}\le\frac{2(2-h^2/4)}{(h^2/4)j}e^{-2\lambda_N(u-t)}.
\]
To bound $q/j$, recall that $A_N=16(1+q)$,
$1/h=4(1+\varepsilon^{-1})$, and $h\le1/4$.
We have $1/j\le\frac{16}{15h}\le8(1+\varepsilon^{-1})$,
so $q/j\le A_N(1+\varepsilon^{-1})/2$.
It follows from the definition of $R_\varepsilon$ that
\[
\frac qje^{-2\lambda_N R_\varepsilon}
\le \frac{1}{8(1+\varepsilon^{-1})}
\le\frac\varepsilon8, \qquad
\frac qje^{2\lambda_N(R_\varepsilon+L)}
\le2e^2A_N^2(1+\varepsilon^{-1})^3,
\]
where we used $\lambda_N L=1$ in the second estimate.
Thus, since
$1/((1-h/2)(1-h/4))\le1/(1-3h/4)\le1+h\le1+\varepsilon/4$,
\[
P_-\le(1+\varepsilon/2)e^{-2\lambda_N(t-s)}.
\]
Similarly, since
\[
2(2-h^2/4)/((h^2/4)j)\le16/(h^2j)\le2^{11}(1+\varepsilon^{-1})^3
\le8A_N^2(1+\varepsilon^{-1})^3
\]
and $8+2e^2\le32$,
\[
P_+\le K_\varepsilon e^{-2\lambda_N(u-t)}.
\]
Finally, we use
$\Delta/\lambda_N=(\Drel+C_\chi)/\lambda_N+\Dent\le D_{N,\beta}$ and
$(\Dup+C_\chi)/\lambda_N\le D_{N,\beta}$ to bound the constant term:
\[
(2q+5)D_{N,\beta}/j
\le\frac{16}{15h}(2q+5)D_{N,\beta}
\le\frac52A_N(1+\varepsilon^{-1})D_{N,\beta},
\]
which proves~\eqref{eq:free-energy-asymmetric-window}.
\end{proof}

\begin{proof}[Proof of Theorem~\ref{thm:free-energetic-turnpike}]
\proofstepfirst{Step~1: Existence and symmetry}
To apply Corollary~\ref{cor:particle-wellposedness}, we derive the lower
bound in~\eqref{eq:eb} with a qualitative constant from~\eqref{eq:ls},
\eqref{eq:ent}, and \eqref{eq:pl}.
We only consider measures $\nu^N$ with finite relative Fisher information.
Using~\eqref{eq:ls} and the linear growth of $\nabla U_N$,
we have by the tensorized Talagrand inequality
\[
\mathcal{I}(\nu^N\vert m_*^{\otimes N})
\le C\biggl(1+\mathcal{H}(\nu^N\vert m_*^{\otimes N})
+\int{\lvert D\mathcal F_{*,N}(\nu^N,\cdot)\rvert^2}\dd\nu^N\biggr).
\]
Using~\eqref{eq:ent}, \eqref{eq:pl}, and \eqref{eq:pl-gradient},
\begin{IEEEeqnarray*}{rCl}
\alpha_N \mathcal{H}(\nu^N\vert m_*^{\otimes N})
&\le&\mathcal F_{*,N}(\nu^N)+\Dent\\
&\le&\frac{1}{2\lambda_N}
\int{\lvert D\mathcal F_{*,N}(\nu^N,\cdot)\rvert^2}\dd\nu^N
+\frac{\Drel+C_\chi}{\lambda_N}+\Dent.
\end{IEEEeqnarray*}
Thus for some $C\ge1$,
\[
\mathcal{I}(\nu^N\vert m_*^{\otimes N})
\le C\biggl(1+\int{\lvert D\mathcal
F_{*,N}(\nu^N,\cdot)\rvert^2}\dd\nu^N\biggr).
\]
Since $\lvert\mathcal R_N\rvert\le C_\chi$,
using~\eqref{eq:ps-free-energy-identity} we get the lower bound
in~\eqref{eq:eb} with $\eta_N=C^{-1}$:
\[
\frac12 \mathcal{I}(\nu^N\vert m_*^{\otimes N})
+N\Expect_{\nu^N}F_*(\mu_{\vect X})
\ge\frac{1}{2C}\mathcal{I}(\nu^N\vert m_*^{\otimes N})
-\frac12-C_\chi.
\]
In fact, if~\eqref{eq:pl} is only imposed on symmetric distributions,
the lower bound extends to all measures $\nu^N\in\cP_2(\X^N)$,
since symmetrization preserves the interaction term and does not increase the
Fisher information, which enters the bound with the negative coefficient
$-(1-\eta_N)/2\le0$.
Thus we conclude from Corollary~\ref{cor:particle-wellposedness} that $m_t^N$
has existence, uniqueness, and the Markov property,
and symmetry in the case of symmetric endpoints.
In this case, all applications of~\eqref{eq:pl} below are applied only to
symmetric distributions.

\proofstep{Step~2: Comparing the action bounds}
As in the proof of Theorem~\ref{thm:entropic-turnpike},
we compare upper and lower bounds for the action of the optimal control over a
window, but this time in terms of the free energy instead of the entropy.
Let $L,\Delta,q$ be as in Lemma~\ref{lem:free-energy-upper},
and denote the optimal relative velocity by $w_{\mathrm{opt},r}^N$.
By Corollary~\ref{cor:relative-equivalence},
$(m^N,w_{\mathrm{opt}}^N)$ is admissible, has finite entropy at all times,
and minimizes the action on every subinterval $[s,u]$:
\[
\int_s^u\bigl(\mathcal L_r(m^N,w_{\mathrm{opt}}^N)+C_\chi\bigr)\dd r
=\mathsf V_N(s,m_s^N;u,m_u^N)+C_\chi(u-s).
\]
Lemma~\ref{lem:free-energy-upper} bounds this action from above whenever
$u-s\ge L$.
We write $f_r=\mathcal F_{*,N}(m_r^N)$.
From~\eqref{eq:free-energy-action}, $\mathcal R_N+C_\chi\ge0$,
\eqref{eq:ent}, and \eqref{eq:pl-gradient}, we have for almost all $r$ that
\[
f_r+\Dent\ge0
\qquad\text{and}\qquad
\frac12\int{\lvert D\mathcal F_{*,N}(m_r^N,\cdot)\rvert^2}\dd m_r^N
\ge\lambda_N\bigl(f_r+\Dent\bigr)-\Delta.
\]
Using~\eqref{eq:free-energy-chain},
we then deduce that $\phi=f+\Dent$, $\lambda=\lambda_N$,
and the action density $\mathcal L_r(m^N,w_{\mathrm{opt}}^N)+C_\chi$ satisfy
the hypotheses of Lemma~\ref{lem:weighted-action}.
The Riccati weights for $[s,t]$ and $[t,u]$ are
\begin{align*}
\theta_{-}(r)&=\tanh\bigl(\lambda_N(r-t)+\operatorname{arctanh}({1}/{2})\bigr)
\quad\text{and}\\
\theta_{+}(r)&=\tanh\bigl(\lambda_N(r-t)-\operatorname{arctanh}({1}/{2})\bigr),
\end{align*}
which respectively satisfy $\dot\theta=\lambda_N(1-\theta^2)$,
$\lvert\theta\rvert\le1$, and $\theta_{-}(t)-\theta_{+}(t)=1$.
Moreover, we have
\[
1+\theta_{-}(s)=\frac{6}{3+e^{2\lambda_N(t-s)}}
\le6e^{-2\lambda_N(t-s)}
\quad\text{and}\quad
1-\theta_{+}(u)\le6e^{-2\lambda_N(u-t)}.
\]
The increase in $\theta$ on either half of the window is at most $2$.
Hence for all $t\in[s,u]$ (with the endpoints $t=s,u$ by continuity),
we have
\begin{align}
&\int_s^u\bigl(\mathcal L_r(m^N,w_{\mathrm{opt}}^N)+C_\chi\bigr)\dd
r\nonumber\\
&\quad\ge f_t+\Dent+\bigl(1-6e^{-2\lambda_N(t-s)}\bigr)(f_s+\Dent)\nonumber\\
&\qquad{} +\bigl(1-6e^{-2\lambda_N(u-t)}\bigr)(f_u+\Dent)
-\frac{4\Delta}{\lambda_N}.
\label{eq:proof-free-energetic-turnpike-1}
\end{align}
Denoting $p=6+qe^2$, combining~\eqref{eq:proof-free-energetic-turnpike-1} with
Lemma~\ref{lem:free-energy-upper} (using $u-s-L\le u-s$) and canceling
$f_s+f_u+2\Dent$ yields
\begin{align}
f_t+\Dent
&\le p\bigl(e^{-2\lambda_N(t-s)}(f_s+\Dent)
+e^{-2\lambda_N(u-t)}(f_u+\Dent)\bigr)\nonumber\\
&\quad+\frac{(2q+4)\Delta+\Dup+C_\chi}{\lambda_N}
+2C_\chi(u-s).
\label{eq:proof-free-energetic-turnpike-2}
\end{align}

\proofstep{Step~3: Continuous comparison}
Fix $0<\beta<\lambda_N$.
Since $p\ge6$ and hence $\log(4p)>2$,
Lemma~\ref{lem:continuous-window} applies with window length
$\ell=\log(4p)/(2(\lambda_N-\beta))\ge L$.
Applying Lemma~\ref{lem:continuous-window} to $g_r=f_r+\Dent$
via~\eqref{eq:proof-free-energetic-turnpike-2}, we obtain
\begin{IEEEeqnarray*}{rCl}
f_t+\Dent
&\le&2p\bigl(e^{-2\beta t}(f_0+\Dent)+e^{-2\beta(T-t)}(f_T+\Dent)\bigr)\\
&&\adjustbin+\frac{(4q+8)\Delta+2(\Dup+C_\chi)}{\lambda_N}
+\frac{4\log(4p)C_\chi}{\lambda_N-\beta}.
\end{IEEEeqnarray*}
Plugging in $\Delta=\Drel+C_\chi+\lambda_N\Dent$,
we get in the additive error terms coefficients $4q+8$, $4q+8$, $2$,
and $4q+10$ for $\Dent$, $\Drel/\lambda_N$, $\Dup/\lambda_N$,
and $C_\chi/\lambda_N$, respectively.
These coefficients and $2p$ are all at most $16(1+q)$,
and $\log(4p)\le\log24+(e^2/6)q\le4(1+q)$.
Using the definition of $q$, we deduce that for all $r\in[0,T]$,
\begin{equation}
\label{eq:free-energy-coarse}
g_r\le A_N\bigl(e^{-2\beta r}g_0+e^{-2\beta(T-r)}g_T+D_{N,\beta}\bigr).
\end{equation}

\proofstep{Step~4: Improving the endpoint prefactor}
It remains to show that the prefactor $A_N$ in front of both endpoint terms in
the coarse bound~\eqref{eq:free-energy-coarse} can be reduced.
To this end, we plug the coarse bound into the asymmetric-window bound.
Fix $\varepsilon>0$.
Let $R_\varepsilon$, $j_\varepsilon$,
and $K_\varepsilon$ be as in Lemma~\ref{lem:asymmetric-window} and set
\[
\ell=\frac{\log(256A_N^3(1+\varepsilon^{-1})^4)}{2(\lambda_N-\beta)}.
\]
If $C_{N,\varepsilon,T}=A_N$, then~\eqref{eq:free-energy-coarse} already
directly implies the desired~\eqref{eq:free-energetic-turnpike}.
So, suppose $C_{N,\varepsilon,T}<A_N$.
Then $\varepsilon<A_N-1$ and $K_\varepsilon e^{-(\lambda_N-\beta)T}<1$ and
hence $\ell\ge R_\varepsilon+L$ and
$K_\varepsilon\ge e^{2\lambda_N(R_\varepsilon+L)}$.
This shows that $T>2(R_\varepsilon+L)$.
The optimal control $(m^N,w_{\mathrm{opt}}^N)$ satisfies the assumptions of
Lemma~\ref{lem:asymmetric-window} by Corollary~\ref{cor:relative-equivalence}.
Hence the asymmetric-window estimate~\eqref{eq:free-energy-asymmetric-window}
holds for $g=f+\Dent$ whenever $0\le s\le t<u\le T$ such that
$u-t\ge R_\varepsilon+L$.
By time-reversal symmetry, it suffices to consider the case $t\le T/2$.
Indeed, $m_*$ is stationary and \eqref{eq:free-energy-action} is invariant
under time reversal, so reversing the optimal control leads to an optimal
control for the time-reversed problem with the same constants.
Let $\delta=\min(\ell,T/2)\ge R_\varepsilon+L$.
Set $s=(t-\delta)_+$ and $u=t+\delta$; in particular, $u-s\le2\ell$.
We plug~\eqref{eq:free-energy-coarse}
into~\eqref{eq:free-energy-asymmetric-window} at $u$ (and at $s$ if $s>0$).
If $\delta=T/2$ (which implies $s=0$),
then the boundary terms contribute at most
\[
\biggl(1+\varepsilon/2+A_NK_\varepsilon e^{-(\lambda_N-\beta)T}\biggr)
e^{-2\beta t}g_0
+A_NK_\varepsilon e^{-(\lambda_N-\beta)T}e^{-2\beta(T-t)}g_T.
\]
The coefficients are all at most $C_{N,\varepsilon,T}$ and the propagation
defect is at most $A_ND_{N,\beta}$ because $K_\varepsilon e^{-\lambda_NT}\le1$.
Otherwise $\delta=\ell$.
Note that $1+\varepsilon/2\le A_N\le K_\varepsilon$ and
$A_NK_\varepsilon e^{-2(\lambda_N-\beta)\ell}
=\frac{1}{8(1+\varepsilon^{-1})}\le\frac\varepsilon8$.
If $s=0$, then the coefficients of the endpoint terms are at most
$1+5\varepsilon/8$ and $\varepsilon/8$.
Otherwise they are both at most
\[
A_N\bigl(1+\varepsilon/2+K_\varepsilon\bigr)e^{-2(\lambda_N-\beta)\ell}
\le\frac{1}{4(1+\varepsilon^{-1})}\le\frac\varepsilon4.
\]
In either case these coefficients are at most $C_{N,\varepsilon,T}$ and the
propagation defect is at most $A_ND_{N,\beta}$.
Since $D_{N,\beta}\ge C_\chi/(\lambda_N-\beta)$ and $A_N\ge16$,
the total additive error is
\begin{IEEEeqnarray*}{rCl}
\IEEEeqnarraymulticol{3}{l}{
A_ND_{N,\beta}
+\frac52A_N(1+\varepsilon^{-1})D_{N,\beta}
+\frac{4C_\chi\ell}{j_\varepsilon}}\\
\quad&\le& A_N(1+\varepsilon^{-1})D_{N,\beta}
\biggl(4+\frac{16}{A_N}\log(256A_N^3(1+\varepsilon^{-1})^4)\biggr)\\
&\le& A_N(1+\varepsilon^{-1})D_{N,\beta}
\bigl(18+4\log(1+\varepsilon^{-1})\bigr)\\
&\le&20A_N(1+\varepsilon^{-1})^2D_{N,\beta}.
\end{IEEEeqnarray*}
This proves~\eqref{eq:free-energetic-turnpike}.
\end{proof}

\section{Transfer of functional inequalities}
\label{sec:transfer}

To prove Theorem~\ref{thm:transfer}, we extend the conditional
approximation of~\textcite[Section~4]{crmfl} to nonpairwise functionals.
We replace the empirical measure~$\mu_{\vect X}$ of~$\vect X$ by the
conditional laws of the particles given their predecessors and apply the
mean-field inequalities to these laws.
The next two lemmas bound the error by quadratic forms associated
with~$K_A$, which we then control by relative entropy and Fisher
information.

Throughout the following lemmas,
we let~$A$ be an $(M_A,L_A)$-regular functional with associated
kernel~$K_A$;~$m\in\cP_2(\X)$; and~$\vect X=(X^1,\dots,X^N)$ be a random vector
with joint law~$\nu^N\in\cP_2(\X^N)$.
For~$j\in[N]$, we define the conditional law of~$X^j$ given its predecessors as
\[
\nu_j=\Law(X^j\vert\mathcal G_{j-1})
\]
where~$\mathcal G_j=\sigma(X^1,\dots,X^j)$,
with~$\mathcal G_0$ the trivial sigma-field, and the mean conditional law as
\[
\bar\nu=\frac1N\sum_{j\in[N]}\nu_j.
\]
Centering each component of~$K_A$ with respect to~$m$ does not change
the value of~$Q_{K_A}$ on~$\mathcal M_0(\X)$,
where for a symmetric
kernel~$U$,~$Q_U(\sigma)=\langle U,\sigma^{\otimes2}\rangle$
for~$\sigma\in\mathcal M_0(\X)$.
Moreover, the bounds on~$\Osc_2K_{A,\bd}$ and~$\nabla_{1,2}^2K_{A,\qd}$
lead to a kernel with at most quadratic growth.
We therefore let~$K_A$ be centered this way.

By definition of~$\nu_j$, we have
\[
\mu_{\vect X}-\bar\nu=\frac1N\sum_{j\in[N]}(\delta_{X^j}-\nu_j).
\]
This is the average of the measure-valued martingale
differences~$\delta_{X^j}-\nu_j$ with respect to the filtration
of~$(\mathcal G_j)_{j=0}^N$.
Consequently, the cross-terms in~$\Expect Q_U(\mu_{\vect X}-\bar\nu)$ cancel
out, for the quadratic form~$Q_U$ associated with a symmetric kernel~$U$ of at
most quadratic growth.
In other words, we have
\begin{equation}
\label{eq:martingale-orthogonality}
\Expect Q_U(\mu_{\vect X}-\bar\nu)
=\frac{1}{N^2}\sum_j\Expect Q_U(\delta_{X^j}-\nu_j).
\end{equation}
This is a classical martingale orthogonality argument that follows by
applying~\cite[Lemma~13]{crmfl}.

\begin{lem}[Taylor and Jensen bounds]
\label{lem:flat-taylor}
For all~$\nu,\nu'\in\cP_2(\X)$ and~$\sigma\in\mathcal M_0(\X)$, we have
\[
\lvert A(\nu\vert\nu')\rvert\le\frac12 Q_{K_A}(\nu-\nu'),
\qquad \lvert\langle\delta A(\nu)-\delta A(m),\sigma\rangle\rvert
\le\sqrt{Q_{K_A}(\nu-m)Q_{K_A}(\sigma)}.
\]
For any probability measures~$\nu_1,\dots,\nu_N$, we have
\[
\biggl\lvert\sum_jA(\nu_j\vert m)-NA(\bar\nu\vert m)\biggr\rvert
\le\frac12\biggl(\sum_jQ_{K_A}(\nu_j-m)-NQ_{K_A}(\bar\nu-m)\biggr),
\]
where~$\bar\nu=N^{-1}\sum_j\nu_j$.
\end{lem}

The three estimates above are deduced from~\eqref{eq:flat-hessian-control} via
the Taylor formula.
The third one is the Jensen gap of~$A$.

\begin{proof}[Proof of Lemma~\ref{lem:flat-taylor}]
For any $\sigma,\tau\in\mathcal M_0(\X)$, symmetry of $\delta^2A(\nu)$ on
$\mathcal M_0(\X)$, positivity of $K_A$, and
\eqref{eq:flat-hessian-control} give, by polarization and rescaling,
\[
\lvert \langle\delta^2A(\nu),\sigma\otimes\tau
\rangle\rvert\le\sqrt{Q_{K_A}(\sigma)Q_{K_A}(\tau)}.
\]
The first inequality follows from this and the integral Taylor expansion
\[
A(\nu\vert\nu')=\int_0^1(1-t)\langle\delta^2A(\nu'
+t(\nu-\nu')),(\nu-\nu')^{\otimes2}\rangle\dd
t.
\]
The second is immediate by integration along the line segment between $m$
and $\nu$.
For the third inequality, we recall that we have $\sum_j(\nu_j-\bar\nu)=0$ and
therefore we can expand around $\bar\nu$:
\[
\sum_jA(\nu_j\vert m)-NA(\bar\nu\vert m)=\sum_jA(\nu_j\vert\bar\nu).
\]
The last inequality is then deduced from the first inequality:
\begin{align*}
\biggl\lvert\sum_jA(\nu_j\vert m)-NA(\bar\nu\vert m)\biggr\rvert
&\le\frac12\sum_jQ_{K_A}(\nu_j-\bar\nu)\\
&=\frac12\biggl(\sum_jQ_{K_A}(\nu_j-m)-NQ_{K_A}(\bar\nu-m)\biggr).
\qedhere
\end{align*}
\end{proof}

The first approximation is achieved by replacing $\mu_{\vect X}$ by the
conditional mean $\bar\nu$.
This is sufficient to justify parts (a)--(c) of Theorem~\ref{thm:transfer}.

\begin{lem}[Approximation by the conditional average]
\label{lem:nonlinear-approx}
For any $\theta > 0$,
\[
N \bigl\lvert \Expect A(\mu_{\vect X}\vert m) - \Expect A(\bar\nu\vert m)
\bigr\rvert
\le \frac{\theta N}{2} \Expect Q_{K_A}(\bar\nu - m) + \frac{1+\theta^{-1}}{2N}
\sum_j \Expect Q_{K_A}(\delta_{X^j} - \nu_j).
\]
\end{lem}

\begin{proof}[Proof of Lemma~\ref{lem:nonlinear-approx}]
We expand around $\bar\nu$:
\[
A(\mu_{\vect X}\vert m) - A(\bar\nu\vert m)
= A(\mu_{\vect X}\vert\bar\nu) + \langle \delta A(\bar\nu) - \delta A(m),
\mu_{\vect X} - \bar\nu \rangle.
\]

We use Lemma~\ref{lem:flat-taylor} and Young's inequality with parameter
$\theta$:
\[
\lvert A(\mu_{\vect X}\vert m) - A(\bar\nu\vert m) \rvert
\le \frac{\theta}{2} Q_{K_A}(\bar\nu - m) + \frac{1+\theta^{-1}}{2}
Q_{K_A}(\mu_{\vect X} - \bar\nu).
\]

Taking expectations and using~\eqref{eq:martingale-orthogonality} yields the
claim.
\end{proof}

If $\nu^N$ is symmetric,
then in part (d) we will have to evaluate the mean-field
inequality~\eqref{eq:mf-pl} at each $\nu_j$.
This is because only when we evaluate at the conditionals does the entropy
chain rule recover the joint entropy without a Jensen gap.
Therefore, we want to compare $N\Expect A(\mu_{\vect X}\vert m)$ with the sum
over the conditionals.

\begin{lem}[Approximation by individual conditional laws]
\label{lem:graded}
Suppose $\nu^N$ is symmetric.
Then for any $\zeta>0$,
\begin{IEEEeqnarray*}{rCl}
\biggl\lvert N\Expect A(\mu_{\vect X}\vert m)
-\sum_j\Expect A(\nu_j\vert m)\biggr\rvert
&\le&\frac{\zeta N}{2}\Expect Q_{K_A}(\nu_N-m)\\
&&\adjustbin+\frac{5(1+\zeta^{-1})}{4N}
\sum_j\Expect Q_{K_A}(\delta_{X^j}-\nu_j).
\end{IEEEeqnarray*}
\end{lem}

\begin{proof}[Proof of Lemma~\ref{lem:graded}]
By Lemma~\ref{lem:flat-taylor} and Lemma~\ref{lem:nonlinear-approx},
it suffices to bound from above the Jensen gap
\[
G=\sum_{j}\Expect Q_{K_A}(\nu_{j}-m)-N\Expect Q_{K_A}(\bar\nu-m)\ge 0.
\]
Let us compute the Jensen gap $G$ by exploiting tower properties of the last
conditional law $\nu_N$:
\[
\Expect[\nu_N\vert \mathcal G_{j-1}]
=\Expect[\delta_{X^N}\vert \mathcal G_{j-1}]
=\Expect[\delta_{X^j}\vert \mathcal G_{j-1}]=\nu_j.
\]
Thus the above property yields
\[
\Expect{\langle K_A,(\nu_N-m)\otimes(\bar\nu-m)\rangle}
=\frac1N\sum_{j}\Expect Q_{K_A}(\nu_{j}-m),
\]
and
\begin{IEEEeqnarray*}{rCl}
\IEEEeqnarraymulticol{3}{l}{
\Expect{\langle K_A,(\nu_N-m)\otimes(\mu_{\vect X}-m)\rangle}}\\
\quad&=&\frac1N\sum_{j<N}
\Expect{\langle K_A,(\delta_{X^N}-m)\otimes(\delta_{X^j}-m)\rangle}+\frac1N
\Expect Q_{K_A}(\nu_N-m)\\
&=&\Expect Q_{K_A}(\mu_{\vect X}-m)-\frac1N\Expect Q_{K_A}(\delta_{X^N}-\nu_N).
\end{IEEEeqnarray*}
This is done using the pairing technique presented in
\textcite[Lemma~14]{crmfl}.
We obtain
\[
G=N\Expect{\langle K_A,(2\bar\nu-\nu_N-m)\otimes(\mu_{\vect X}
-\bar\nu)\rangle}+N\Expect Q_{K_A}(\mu_{\vect X}-\bar\nu)-\Expect
Q_{K_A}(\delta_{X^N}-\nu_N).
\]
Applying the tower property again to $\nu_N$ gives
\[
\Expect Q_{K_A}(2\bar\nu-\nu_N-m)=\Expect Q_{K_A}(\nu_N-m)-4G/N
\le \Expect Q_{K_A}(\nu_N-m).
\]
Dropping the last nonpositive term and
using~\eqref{eq:martingale-orthogonality},
the Cauchy--Schwarz and Young inequalities, we get
\begin{IEEEeqnarray*}{rCl}
G&\le& \frac{\zeta N}2\Expect Q_{K_A}(2\bar\nu-\nu_N-m)+\biggl(1
+\dfrac{1}{2\zeta}\biggr)N\Expect Q_{K_A}(\mu_{\vect X}-\bar\nu)\\
&\le& \frac{\zeta N}2\Expect Q_{K_A}(\nu_N-m)+\dfrac{2+\zeta^{-1}}{2N}\sum_{j}
\Expect Q_{K_A}(\delta_{X^j}-\nu_j).
\end{IEEEeqnarray*}
By Lemma~\ref{lem:flat-taylor},
\[
\biggl\lvert \sum_{j}\Expect A(\nu_j\vert m)-N\Expect A(\bar\nu\vert
m)\biggr\rvert\le \frac G2.
\]
Using Jensen's inequality conditional on $\mathcal G_{j-1}$ and the convexity
of $Q_{K_A}$, we deduce
\[
\Expect Q_{K_A}(\bar\nu-m)\le \Expect Q_{K_A}(\nu_N-m).
\]
By Lemma~\ref{lem:nonlinear-approx} with $\theta=\zeta/2$,
\[
N\bigl\lvert \Expect A(\mu_{\vect X}\vert m)-\Expect A(\bar\nu\vert
m)\bigr\rvert\le \frac{\zeta N}4\Expect Q_{K_A}(\nu_N-m)
+\dfrac{1+2\zeta^{-1}}{2N}\sum_{j}\Expect Q_{K_A}(\delta_{X^j}-\nu_j).
\]
Since
$(2+\zeta^{-1})/4+(1+2\zeta^{-1})/2=(4+5\zeta^{-1})/4\le 5(1+\zeta^{-1})/4$,
the triangle inequality yields the desired inequality.
\end{proof}

\begin{proof}[Proof of Theorem~\ref{thm:transfer}]
Without loss of generality, we assume that the corresponding joint entropy or
Fisher information is finite.
We evaluate the mean-field inequalities at conditional laws,
and compare with the particle quantity.
For (a)--(c), we evaluate at $\bar\nu$, but at each $\nu_j$ for (d).
The chain rule for the entropy with conditional Jensen's inequality yields
\begin{equation}
\label{eq:proof-transfer-1}
\mathcal H(\nu^N\vert m^{\otimes N})=\sum_j\Expect \mathcal H(\nu_j\vert m)
\ge N\Expect \mathcal H(\bar\nu\vert m).
\end{equation}
For the $j$th coordinate, slice the square root of the joint density
relative to $m^{\otimes N}$ with all other coordinates fixed.
By Sobolev slicing, the mean conditional Fisher information equals the
$j$th contribution to the joint information, since the normalizing
factor is independent of that coordinate.
Conditioning only on the past mixes these conditional laws.
Convexity of Fisher information, first for this mixture and then for
$\bar\nu$, gives
\begin{equation}
\label{eq:proof-transfer-2}
\mathcal I(\nu^N\vert m^{\otimes N})\ge\sum_j\Expect \mathcal I(\nu_j\vert m)
\ge N\Expect \mathcal I(\bar\nu\vert m).
\end{equation}

To bound the errors of Lemmas~\ref{lem:nonlinear-approx} and \ref{lem:graded},
let $U$ be a symmetric positive kernel satisfying the
$(M_U,L_U)$-bounds.
Denote $\ell_U=L_U/\rho$.
Since $m$ satisfies the $\rho$-log-Sobolev inequality,
which implies the Talagrand and Poincar\'e inequalities with constant $\rho$,
and since centering the components of $U$ with respect to $m$ makes $U$
positive on all finite signed measures without changing the value of
$Q_U$ on $\mathcal M_0(\X)$, it follows by \textcite[Lemma~15]{crmfl} that
\begin{equation}
\label{eq:proof-transfer-3}
Q_U(\nu-m)\le 2(M_U+\ell_U)\mathcal H(\nu\vert m),
\end{equation}
\begin{equation}
\label{eq:proof-transfer-4}
\sum_j\Expect Q_U(\delta_{X^j}-\nu_j)
\le 4(M_U+d\ell_U)N+4\ell_U \mathcal H(\nu^N\vert m^{\otimes N}).
\end{equation}
For any $(M_A,L_A)$-regular functional $A$ and any $\theta>0$,
by~\eqref{eq:proof-transfer-1}, Lemma~\ref{lem:nonlinear-approx} and the above
inequalities,
\begin{IEEEeqnarray}{rCl}
\IEEEeqnarraymulticol{3}{l}{
N\bigl\lvert\Expect A(\mu_{\vect X}\vert m)
-\Expect A(\bar\nu\vert m)\bigr\rvert}\nonumber\\
\quad&\le&\biggl(\theta(M_A+\ell_A)
+\frac{2(1+\theta^{-1})\ell_A}{N}\biggr)
\mathcal H(\nu^N\vert m^{\otimes N})\nonumber\\
&&\adjustbin+2(1+\theta^{-1})(M_A+d\ell_A).
\label{eq:proof-transfer-5}
\end{IEEEeqnarray}

\emph{(a)} Let $\eta\in(0,1]$.
With~\eqref{eq:mf-eb} and \eqref{eq:proof-transfer-2},
\[
\frac12 \mathcal I(\nu^N\vert m^{\otimes N})+N\Expect F(\bar\nu\vert m)
\ge \frac{\eta}{2} \mathcal I(\nu^N\vert m^{\otimes N}).
\]
Combining this with~\eqref{eq:proof-transfer-5} with $A=F$ and the tensorized
log-Sobolev inequality for $m$, i.e.,
$\mathcal H(\nu^N\vert m^{\otimes N})\le \mathcal I(\nu^N\vert m^{\otimes
N})/(2\rho)$,
yields
\begin{IEEEeqnarray*}{rCl}
\IEEEeqnarraymulticol{3}{l}{
\frac12 \mathcal I(\nu^N\vert m^{\otimes N})
+N\Expect F(\mu_{\vect X}\vert m)}\\
\quad&\ge&\frac{\eta}{2} \mathcal I(\nu^N\vert m^{\otimes N})
-\biggl(\theta(M_F+\ell_F)+\frac{2(1+\theta^{-1})\ell_F}{N}\biggr)
\mathcal H(\nu^N\vert m^{\otimes N})\\
&&\adjustbin-2(1+\theta^{-1})(M_F+d\ell_F)\\
&\ge&\frac{\eta_N}{2} \mathcal I(\nu^N\vert m^{\otimes N})-\Dcoer.
\end{IEEEeqnarray*}

\emph{(b)} With~\eqref{eq:mf-eb},
\eqref{eq:proof-transfer-1} and \eqref{eq:proof-transfer-5} with $A=F$,
\[
N\Expect F(\bar\nu\vert m)\le MN\Expect \mathcal H(\bar\nu\vert m)
\le M\mathcal H(\nu^N\vert m^{\otimes N}),
\]
\[
N\Expect F(\mu_{\vect X}\vert m)
\le M_N\mathcal H(\nu^N\vert m^{\otimes N})+\Dup.
\]

\emph{(c)} Let $\alpha\in(0,1]$.
With~\eqref{eq:mf-ent} and \eqref{eq:proof-transfer-1},
\[
\mathcal H(\nu^N\vert m^{\otimes N})+N\Expect \chi(\bar\nu\vert m)
\ge \alpha \mathcal H(\nu^N\vert m^{\otimes N}).
\]
Combining this with~\eqref{eq:proof-transfer-5} with $A=\chi$ yields
\[
\mathcal F_N(\nu^N;m)\ge \alpha_N \mathcal H(\nu^N\vert m^{\otimes N})-\Dent.
\]

\emph{(d)} For the error of Lemma~\ref{lem:graded} since
$N\Expect \mathcal H(\nu_N\vert m)\ge \mathcal H(\nu^N\vert m^{\otimes N})$ we
cannot use the entropy control.
However, since $\nu^N$ is symmetric,
we have the next exact identity for the Fisher information in the last
coordinate:
\[
\mathcal I(\nu^N\vert m^{\otimes N}) = N\Expect \mathcal I(\nu_N\vert m).
\]
With the logarithmic Sobolev inequality for $m$,
\eqref{eq:proof-transfer-3} and \eqref{eq:proof-transfer-4} yield,
for any $(M_A,L_A)$-regular functional $A$,
\begin{IEEEeqnarray*}{rCl}
N\Expect Q_{K_A}(\nu_N-m)
&\le& \frac{M_A+\ell_A}{\rho} \mathcal I(\nu^N\vert m^{\otimes N}),\\
\frac1N\sum_j\Expect Q_{K_A}(\delta_{X^j}-\nu_j)
&\le& 4(M_A+d\ell_A)+\frac{2\ell_A}{\rho N} \mathcal I(\nu^N\vert m^{\otimes
N}).
\end{IEEEeqnarray*}

With~\eqref{eq:mf-pl},
\eqref{eq:proof-transfer-1} and \eqref{eq:proof-transfer-2},
\[
\frac12 \mathcal I(\nu^N\vert m^{\otimes N})+\sum_j \Expect F(\nu_j\vert m)
\ge \lambda \mathcal H(\nu^N\vert m^{\otimes N})+\lambda \sum_j
\Expect\chi(\nu_j\vert m).
\]
By Lemma~\ref{lem:graded} and the above two displays,
the following bound holds for any $\zeta>0$,
\begin{IEEEeqnarray*}{rCl}
\mathcal E_N(\nu^N;m) &=& \frac12 \mathcal I(\nu^N\vert m^{\otimes N})+N\Expect
F(\mu_{\vect X}\vert m)\\ &\ge& \lambda \mathcal
F_N(\nu^N;m)-\frac{\zeta(M_\lambda+\ell_\lambda)+5(1
+\zeta^{-1})\ell_\lambda/N}{2\rho}
\mathcal I(\nu^N\vert m^{\otimes N})\\
&&\adjustbin-5(1+\zeta^{-1})(M_\lambda+d\ell_\lambda).
\end{IEEEeqnarray*}
Choosing $\theta>0$ in part (a) such that $\eta_N>0$,
we can absorb the Fisher information error term on the right-hand side of the
above display by using
$\frac12 \eta_N \mathcal I(\nu^N\vert m^{\otimes N})\le \mathcal
E_N(\nu^N;m)+\Dcoer$,
to get
\[
(1+z_N)\mathcal E_N(\nu^N;m)
\ge \lambda \mathcal F_N(\nu^N;m)-5(1+\zeta^{-1})(M_\lambda+d\ell_\lambda)
-z_N\Dcoer.
\]
Dividing by $1+z_N$ yields the inequality stated in the theorem.

Finally, for any $0<\lambda'<\lambda$,
choosing $\theta,\zeta>0$ small enough and $N$ large enough,
$\lambda_N\ge \lambda'$ and $\Drel$ is uniformly bounded in $N$.
\end{proof}

\appendix
\section{Mean-field estimates on the torus}
\label{app:torus-estimates}

We prove two results used in Section~\ref{sec:exm-torus}.
For an autonomous running cost with a Sobolev bound and a bound on the
negative part of its second flat derivative,
Proposition~\ref{prop:torus-corrector} gives a unique ergodic state and a
stationary corrector with the regularity required by
Assumption~\ref{assu:Eq} and Section~\ref{sec:mr-transfer}.
For time-dependent costs, Lemma~\ref{lem:torus-bridge} establishes
existence, the tilt representation~\eqref{eq:reference-tilt}, and a
uniform logarithmic Sobolev bound for the mean-field Schr\"odinger bridge.

We normalize the volume of the torus $\T^d = \R^d/\mathbb Z^d$ to $1$.
Fix $s > d/2$.
For a distribution $\sigma$ on $\T^d$,
we denote by $\hat\sigma(k)$ its Fourier coefficients
\[
\hat\sigma(k) = \langle e^{-2\pi i k\cdot x}, \sigma \rangle,
\]
and by $\lVert\sigma\rVert_{-s}$ its Sobolev norm
\[
\lVert\sigma\rVert_{-s}^2
= \sum_{k\in\mathbb Z^d} (1 + 4\pi^2\lvert k\rvert^2)^{-s}
\lvert\hat\sigma(k)\rvert^2.
\]
For a fixed $s>d/2$, we denote by $\mathcal H^{-s}_0$ the space of zero-mean
distributions
\[
\mathcal H^{-s}_0 = \{\sigma \in \mathcal H^{-s} : \langle 1, \sigma \rangle
= 0\}.
\]
Every finite signed measure belongs to $\mathcal H^{-s}$,
and $\cP(\T^d)$ is compact in $\mathcal H^{-s}$,
with a topology that coincides with the weak topology.

The reproducing kernel of $\mathcal H^s(\T^d)$ is given by
\begin{equation}
\label{eq:sobolev-kernel}
k_s(x,y) = \sum_{k\in\mathbb Z^d} (1 + 4\pi^2\lvert k\rvert^2)^{-s}
e^{2\pi i k\cdot(x-y)},
\end{equation}
which is real-valued, continuous and positive definite.
We have $Q_{k_s}(\sigma) = \lVert\sigma\rVert_{-s}^2$ and
$\Osc_2 k_s \le 4\mathsf{c}_s$, with $\mathsf{c}_s = k_s(x,x) < \infty$.

For any $\nu,m \in \cP(\T^d)$, we have
$\lvert\hat\nu(k) - \hat m(k)\rvert \le \lVert\nu - m\rVert_{\mathrm{TV}}$,
for any $k\ne 0$.
With Pinsker's inequality, this yields the Sobolev--Pinsker inequality
\begin{equation}
\label{eq:sobolev-pinsker}
\lVert\nu - m\rVert_{-s}^2 \le 2\mathsf{c}_s \mathcal{H}(\nu\vert m).
\end{equation}

Recall from Section~\ref{sec:mr-schrodinger-problems} that first-order flat
derivatives are only identified up to an additive constant,
and second-order ones up to functions of either spatial variable.
In Proposition~\ref{prop:torus-corrector} and its proof,
we understand first-order flat derivatives as elements of $\mathcal H^s/\R$,
normed using their zero-mean representative.
In the proof of Proposition~\ref{prop:torus-corrector},
whenever we need to choose a representative,
we center with respect to the ergodic state $m_*$ (i.e.,
we center the second-order derivative on each spatial variable).

Given a twice flat differentiable functional $F$,
we also need to consider the operator $A_\nu$,
representing $\delta^2 F(\nu)$ on $\mathcal H^{-s}_0$:
\[
A_\nu \sigma(x) = \langle \delta^2 F(\nu, x, \cdot), \sigma \rangle.
\]

A functional $F$ has \emph{Sobolev regularity} if the following holds.
\begin{itemize}
\item The functional $F$ is twice continuously flat differentiable along
probability segments (with empirical endpoints).
\item The maps $\nu \mapsto \delta F(\nu) \in \mathcal H^s/\R$ and
$\nu \mapsto A_\nu \in \mathcal L(\mathcal H^{-s}_0, \mathcal H^s/\R)$ are
continuous from $\mathcal H^{-s}$ to the topologies of the indicated norms.
\item There exist finite constants $C_F, B_F < \infty$ such that,
for any $\nu \in \cP(\T^d)$ and $\sigma \in \mathcal H^{-s}_0$,
\[
\lVert\delta F(\nu)\rVert_{\mathcal H^s/\R} \le C_F, \qquad
\bigl\lvert\langle A_\nu \sigma, \sigma \rangle\bigr\rvert
\le B_F \lVert\sigma\rVert_{-s}^2.
\]
\end{itemize}

\begin{prop}[Regularity of the stationary corrector]
\label{prop:torus-corrector}
Let $d$, $s$, $C_F$, $B_F$ be as above.
There exists $\kappa_0 = \kappa_0(d, s, C_F, B_F) > 0$ such that the following
holds.
Suppose $F$ has Sobolev regularity and there exists $0 \le \kappa \le \kappa_0$
such that, for any $\nu \in \cP(\T^d)$ and $\sigma \in \mathcal H^{-s}_0$,
\[
\langle A_\nu \sigma, \sigma \rangle \ge -\kappa \lVert\sigma\rVert_{-s}^2.
\]
Then, with $C = C(d, s, C_F, B_F)$, the following hold.
\begin{enumerate}[(a)]
\item The stationary functional $\frac12 \mathcal{I}(\cdot\vert\dd x) + F$ has
a unique minimizer, which is the ergodic state $m_*$,
with $\log m_* \in \mathcal H^{s+2}(\T^d)$,
such that there exists $\rho_0 = \rho_0(d, s, C_F) > 0$ with
$\kappa\mathsf{c}_s \le \rho_0/2$ for which
\[
\mathcal{I}(\cdot\vert m_*) \ge 2\rho_0 \mathcal{H}(\cdot\vert m_*).
\]
The normalized stationary corrector $\chi$ is finite and twice continuously
flat differentiable with $\chi(m_*) = 0$ and $\delta\chi(m_*) = -\log m_*$ (up
to a constant).
\item For any $\nu \in \cP(\T^d)$ and $\sigma \in \mathcal H^{-s}_0$,
\begin{equation}
\label{eq:chi-sobolev-bound}
\bigl\lvert\langle \delta^2\chi(\nu), \sigma^{\otimes 2} \rangle\bigr\rvert
\le C\lVert\sigma\rVert_{-s}^2.
\end{equation}
Furthermore, for any $\nu \in \cP(\T^d)$,
\begin{align}
&\chi(\nu\vert m_*) \ge -\frac{1}{4\mathsf{c}_s}\lVert\nu - m_*\rVert_{-s}^2,
\label{eq:chi-lower-bound}
\\
&\chi(\nu\vert m_*)
\le \frac{B_F\mathsf{c}_s}{2\rho}\mathcal{H}(\nu\vert m_*),
\label{eq:chi-upper-bound}
\end{align}
if $\mathcal{I}(\cdot\vert m_*) \ge 2\rho \mathcal{H}(\cdot\vert m_*)$
with $\rho>0$ and $\mathcal{H}(\nu\vert m_*) < \infty$.
\item The first-order flat derivatives $\delta\chi(\nu, \cdot)$ are uniformly
$\mathcal C^2$ on $\T^d$, and $\delta^2\chi$ has continuous mixed spatial
derivatives with
\begin{equation}
\label{eq:chi-mixed-bound}
\sup_{\nu, x, y}
{\bigl\lvert \nabla_x \nabla_y \delta^2\chi(\nu, x, y) \bigr\rvert} \le C,
\end{equation}
so that $F$ is $(M_F, 0)$-regular, with kernel $K_F = B_F k_s$,
and $\chi$ is $(M_\chi, 0)$-regular, with kernel $K_\chi = C k_s$,
where $M_F = B_F \mathsf{c}_s$, $M_\chi = C\mathsf{c}_s$,
and $L_F = L_\chi = 0$.
Moreover, $\chi$ satisfies~\eqref{eq:ergodic-corrector} and
Assumption~\ref{assu:Eq}, and \eqref{eq:diagonal-bound} holds with
$C_\chi \le dC$.
\end{enumerate}
If $F$ is also flat convex, then $\chi$ is flat convex and
$\chi(\cdot\vert m_*) \ge 0$.
\end{prop}

Our strategy is to construct $\chi_*$ as the value function of the
infinite-horizon control problem relative to $m_*$ (obtained as the limit of
the finite-horizon value functions), and then pass to $\chi$ by an affine
shift.
The flat derivatives are read off from the optimality system and its linearized
system.
When $\kappa$ is small, the solutions of the linearized system decay
exponentially in time.
The threshold $\kappa_0$ will be fixed in Step~4.

\begin{proof}[Proof of Proposition~\ref{prop:torus-corrector}]
Throughout the proof, the constant $C$ can be changed from step to step.
It depends only on $d$, $s$, $C_F$, and $B_F$.
Set $F_* = F(\cdot\vert m_*)$, $\chi_* = \chi(\cdot\vert m_*)$, and
\[
\mathcal E_*(\nu) = \frac12\mathcal{I}(\nu\vert m_*) + F_*(\nu).
\]

\proofstep{Step~1: The ergodic state}
First we construct $m_*$.
We have
\[
\lVert A_\nu \sigma \rVert_{\mathcal H^s/\R} \le B_F \lVert\sigma\rVert_{-s},
\]
and lower semicontinuity and compactness of Fisher information sublevel sets
yield a minimizer $m_*$,
\[
m_* \in \operatorname*{argmin}_{\nu\in\cP(\T^d)} \biggl\{ \frac12
\mathcal{I}(\nu\vert\dd x) + F(\nu) \biggr\}.
\]

Let us now prove the regularity of $m_*$.
The Euler--Lagrange equation associated with this minimization problem is
\[
-2\Delta w_* + \delta F(m_*)w_* = c w_*,
\]
where $w_* = \sqrt{m_*}$ and $c$ is some constant.
By the embedding $\mathcal H^s \hookrightarrow \mathcal C^0$ and the Harnack
inequality (see~\cite[Chapters~8--9]{GilbargTrudingerElliptic}),
$w_*$ is uniformly bounded from above and away from zero.
By elliptic bootstrapping in the algebra $\mathcal H^s$,
we deduce that $w_*$ is bounded in $\mathcal H^{s+2}$ and $\nabla\log m_*$ is
bounded in $\mathcal H^{s+1}$.
By the Holley--Stroock principle of perturbation of LSI \cite{HolleyStroockLSI}
(using that $m_*$ is bounded away from zero),
there exists some $\rho_0 = \rho_0(d, s, C_F) > 0$ such that every minimizer
satisfies
\[
\mathcal{I}(\cdot\vert m_*) \ge 2\rho_0 \mathcal{H}(\cdot\vert m_*).
\]

Let us now prove the uniqueness of the minimizer,
assuming the smallness of $\kappa$.
We center the flat derivatives (with respect to $m_*$) and introduce the
operator $L_* = \Delta + \nabla\log m_*\cdot\nabla$.
The Euler--Lagrange equation implies the exact modulation identity
\[
\mathcal E_*(\nu) = \frac12\mathcal{I}(\nu\vert m_*) + F_*(\nu)
= \frac12\mathcal{I}(\nu\vert\dd x) + F(\nu) - \Bigl(\frac12
\mathcal{I}(m_*\vert\dd x) + F(m_*)\Bigr).
\]
Taylor's formula and the lower bound for $A_\nu$ give
\[
F_*(\nu) \ge -\frac{\kappa}{2}\lVert\nu - m_*\rVert_{-s}^2
\ge -\kappa\mathsf{c}_s\mathcal{H}(\nu\vert m_*),
\]
using~\eqref{eq:sobolev-pinsker}.
Combining the previous estimates, we see that
\[
\mathcal E_*(\nu)
\ge \frac12\Bigl(1 - \frac{\kappa\mathsf{c}_s}{\rho_0}\Bigr)
\mathcal{I}(\nu\vert m_*).
\]
Assume that $\kappa\mathsf{c}_s \le \rho_0/2$.
For any minimizer $\nu$, we now get $\mathcal E_*(\nu) = 0$,
so that $\mathcal{I}(\nu\vert m_*) = 0$ and hence $\nu = m_*$.

\proofstep{Step~2: The finite-horizon problem}
Let us now prove the dynamic counterpart of the previous properties.
First, for $T > 0$, we let
\[
\chi_{*,T}(\nu)
= \inf_{\tilde\nu_0 = \nu} \int_0^T \biggl( \frac12 \int
{\lvert b_t \rvert^2}\dd\tilde\nu_t + F_*(\tilde\nu_t) \biggr)\dd t,
\]
with $\partial_t \tilde\nu = L_*^* \tilde\nu - \nabla\cdot(\tilde\nu b)$ and
$\tilde\nu_0 = \nu$.
Bounded action gives a uniform kinetic energy bound since $F_*$ is bounded.
Testing the equation with smooth functions gives narrow equicontinuity,
and the fluxes $j=b\tilde\nu$ are weakly compact as measures along a
subsequence.
Lower semicontinuity of the kinetic energy in $(\tilde\nu,j)$ and
continuity of $F_*$ give a minimizer $(m,mb)$, even for singular $\nu$.

Mix this pair with any competitor in the density and flux variables.
By convexity of the kinetic energy and differentiation of $F_*$ at $m_t$,
the minimizer also minimizes the cost with running potential
$f_t=\delta F(m_t)-\delta F(m_*)$ in place of $F_*$.
Solve the backward equation below with this fixed source by the exponential
transform of Step~3.
Testing the forward equation against $u$ writes the linearized cost as
\[
\langle u_0,\nu\rangle+
\frac12\int_0^T\int\lvert b_t+\nabla u_t\rvert^2\dd m_t\dd t.
\]
The bounded Lipschitz feedback $-\nabla u$ attains the lower bound.
Thus $b=-\nabla u$ almost everywhere and
\[
\begin{cases}
 -\partial_t u
= L_* u - \frac12\lvert\nabla u\rvert^2 + \delta F(m_t) - \delta F(m_*),
 &\text{with}\quad u_T = 0,\\
 \partial_t m = L_*^* m + \nabla\cdot(m\nabla u),
 &\text{with}\quad m_0 = \nu.
 \end{cases}
\]
Above, the limit of $\chi_{*,T}$ as $T \to \infty$ yields $\chi_*$,
and then $\chi$ after the affine translation of Step~11.
The regularity and uniqueness of the optimality system will be established in
Step~3, and Steps~5--6, respectively.

\proofstep{Step~3: Spatial regularity of the optimal drift}
To bound $u$ uniformly in time and over initial laws, we use the linear
equation for $\psi = e^{-u/2}$.
Fix $0 < \varepsilon < \min\{1/2, (s - d/2)/4\}$.
Then
\[
-\partial_t \psi
= \Delta\psi + \nabla\log m_*\cdot\nabla\psi - \frac12 f_t \psi,
\]
with $\lVert f_t \rVert_{\mathcal H^s/\R} \le 2C_F$ where
$f_t = \delta F(m_t) - \delta F(m_*)$.
By parabolic Harnack bounds (see~\cite[Sections~7--8]{AronsonNonnegative}),
we see that $\Osc u_t$ is uniformly controlled on unit time intervals (with
$u_T = 0$ near $T$).
After scaling constants, we have $C^{-1} \le \psi \le C$ on each unit interval.
For $\ell=\min\{1,T-t\}$, Duhamel's formula gives
\[
\psi_t = e^{\ell\Delta}\psi_{t+\ell}
+\int_0^\ell e^{r\Delta} \Bigl( \nabla\log m_*
\cdot\nabla\psi - \frac12 f\psi \Bigr)_{t+r}\dd r.
\]
The heat semigroup gains $2 - \varepsilon$ derivatives,
and $\lVert e^{r\Delta} \rVert_{\mathcal H^a \to \mathcal H^{a+2-\varepsilon}}
\le Cr^{-1+\varepsilon/2}$
(the kernel is integrable).
For $a\ge0$, multiplication by $f_t\in\mathcal H^s$ maps $\mathcal H^a$
to $\mathcal H^{\min(a,s)}$, whereas multiplication by
$\nabla\log m_*\in\mathcal H^{s+1}$ maps $\mathcal H^{a-1}$ to
$\mathcal H^{\min(a-1,s)}$ by Sobolev multiplication and duality.
Starting from $\psi \in L^\infty \subset \mathcal H^0$,
we thus gain $1-\varepsilon$ derivatives through each application of the
Duhamel formula, and after a finite number of iterations,
we deduce that $\psi_t \in \mathcal H^{s+2-\varepsilon}$ uniformly bounded.
The algebra property of $\mathcal H^{s+2-\varepsilon}$ allows us to conclude,
thanks to $u_t = -2\log\psi_t$:
\[
\sup_{T, \nu, \, 0\le t\le T}
{\lVert u_t \rVert_{\mathcal H^{s+2-\varepsilon}/\R}} \le C,
\]
and hence, by the Sobolev embedding ($s + 2 - \varepsilon > d/2 + 2$),
\[
\sup_{T, \nu, \, 0\le t\le T} {\lVert u_t \rVert_{\mathcal C^2/\R}} \le C.
\]

In particular, the drift in the operator
\[
L_t = \Delta + (\nabla\log m_* - \nabla u_t)\cdot\nabla
\]
is uniformly bounded in $\mathcal H^{s+1-\varepsilon}$,
hence in $\mathcal C^{1, \beta}$ for some $\beta > 0$.

\proofstep{Step~4: Semigroup estimates}
We prove that the evolution generated by $L_t$ contracts
$\mathcal H^{-s}_0$ exponentially, uniformly over the drifts in Step~3.

The dual operator to $P_{h,t}$ will be denoted by $P_{h,t}^*$ (forward
evolution of $L_t^*$).
Let $\sigma \in \mathcal H^{-s}_0$ (zero mass).
Then,
\[
\lVert P_{h,t}^*\sigma \rVert_{-s} \le \lVert\sigma\rVert_{-s}
 \sup_{\lVert\varphi\rVert_{\mathcal H^s} \le 1}
{\lVert P_{h,t}\varphi \rVert_{\mathcal H^s/\R}}.
\]

By exponential mixing of the drift on the torus,
\cite[Section~1B]{CardaliaguetPorrettaLongTime}, we have
\[
\Osc P_{h+1, t}\varphi \le C e^{-\omega(t-h)}\Osc\varphi
 \le C e^{-\omega(t-h)}\lVert\varphi\rVert_{\mathcal H^s}
\]
if $t - h \ge 1$.
For $\tau=t-h\le1$, we claim
\[
\lVert P_{h,t}\rVert_{\mathcal H^a\to\mathcal H^{a+\theta}}
\le C\tau^{-\theta/2},\qquad 0\le a\le s,\quad
0\le\theta\le2-\varepsilon.
\]
Indeed, for $0\le a\le s+1$ the drift term maps $\mathcal H^a$ to
$\mathcal H^{a-1}$ uniformly by Step~3.
Duhamel's formula thus bounds the $\mathcal H^a$ operator norm by one
plus its convolution with $Cr^{-1/2}$.
Iterating once gives a bounded kernel, so Gr\"onwall gives a uniform bound.
For a gain $\gamma<1$ the integral term is then bounded by
$C\int_0^\tau r^{-(1+\gamma)/2}\dd r$, and the heat term by
$C\tau^{-\gamma/2}$.
Apply this twice with $\gamma=\theta/2$ on the two half intervals.
These estimates follow first for smoothed coefficients and pass to the
limit by weak compactness and uniqueness.
Iterating also gives unit time smoothing from $L^2$ to $\mathcal H^s$.
Subtracting a constant before applying $P_{h,h+1}$ therefore gives
$\lVert P_{h,h+1}\psi\rVert_{\mathcal H^s/\R}\le C\Osc\psi$.
Combining with the oscillation estimate and using duality yields
\[
\lVert P_{h,t}^*\sigma\rVert_{-s}
\le Ce^{-\omega(t-h)}\lVert\sigma\rVert_{-s}.
\]

We next derive a control on the gradient.
From the Sobolev embedding
$\mathcal H^{1+d/2+\varepsilon} \hookrightarrow \mathcal C^1$,
this is $\lVert \nabla P_{h,t}\varphi \rVert_\infty \le
C(t-h)^{-\theta/2}\lVert\varphi\rVert_{\mathcal H^s}$
if $t-h \le 1$.
If $t-h \ge 1$, we use the exponential mixing.
More precisely, with
$\alpha = \max\{0, (1 + d/2 + \varepsilon - s)/2\} < \frac12$,
we have $\lVert \nabla P_{h,t}\varphi \rVert_\infty \le
g(t-h)\lVert\varphi\rVert_{\mathcal H^s}$
with $g(t) = C(1 + t^{-\alpha})e^{-\omega t} \in (L^1 \cap L^2)(0, \infty)$
(choose $\theta = 2\alpha$ if $t-h \le 1$).

This is the key estimate.
All these estimates hold uniformly over all admissible drifts
(and their convex combinations), and for the extension by $L_*$ beyond $T$.
We then define constants $B$ and $C_0$ independent of $\kappa$ (by taking
supremum on all generators $L$ of this type):
\[
B = \lVert g \rVert_{L^1(0, \infty)},
\]
\[
C_0 = \sup_{L, \, \sigma\in\mathcal H^{-s}_0, \, \lVert\sigma\rVert_{-s}=1}
 \int_0^\infty {\lVert P_{0,t}^*\sigma \rVert_{-s}^2}\dd t < \infty.
\]
We also use the following estimate.
Let $\nu_h \in \cP(\T^d)$.
We have
\begin{align*}
\Bigl\langle P_{h,t}^*\nabla\cdot(\nu_h q_h), \varphi \Bigr\rangle
&= -\int q_h \cdot \nabla P_{h,t}\varphi \dd\nu_h,\\
\Bigl\lVert P_{h,t}^*\nabla\cdot(\nu_h q_h) \Bigr\rVert_{-s} &\le
g(t-h)\lVert q_h \rVert_{L^2(\nu_h)},
\end{align*}
by duality and Cauchy--Schwarz.

We set
\begin{equation}
\label{eq:proof-torus-corrector-step-4-1}
\kappa_0 = \min\biggl\{ \frac{\rho_0}{2\mathsf{c}_s}, \frac{1}{4B^2},
\frac{3}{8C_0\mathsf{c}_s} \biggr\}.
\end{equation}
The first bound is the uniqueness condition from Step~1.
The second gives the coercivity in Step~5.
The third gives~\eqref{eq:chi-lower-bound} in Steps~9 and 11.

\proofstep{Step~5: The second-variation energy}
The second variation of the control problem in Step~2 is a quadratic
control problem whose value gives the second derivatives of $\chi_{*,T}$.
We prove coercivity and estimate this value.
For $\sigma \in \mathcal H^{-s}_0$, $q \in L^2(m_t \dd t)$,
we denote by $n$ the solution of
\[
\partial_t n = L_t^* n - \nabla\cdot (m_t q_t)\qquad  (n_0 = \sigma).
\]
We consider the functional
\[
Q(q) = \int_0^T \biggl( \int {\lvert q_t \rvert^2} \dd m_t + \langle A_{m_t}
n_t, n_t \rangle \biggr) \dd t.
\]

We can split the solution as $n = \zeta + \mathcal K q$ where
$\zeta_t = P_{0,t}^*\sigma$ and
$(\mathcal K q)_t = -\int_0^t P_{h,t}^*\nabla\cdot(m_h q_h)\dd h$.
By Young's inequality, we have
\[
\lVert \mathcal K q \rVert_{L^2_t \mathcal H^{-s}}
\le B \lVert q \rVert_{L^2(m_t\dd t)}.
\]

Let $Q_0$ be $Q$ if $\sigma = 0$.
Then, we have the coercivity
\[
Q_0(q) \ge (1-\kappa B^2)\lVert q \rVert_{L^2(m_t\dd t)}^2
 \ge \frac34 \lVert q \rVert_{L^2(m_t\dd t)}^2,
\]
by~\eqref{eq:proof-torus-corrector-step-4-1},
so $Q$ has a unique minimizer $q = -\nabla z$ where $(n, z)$ solves
\begin{align*}
-\partial_t z &= L_t z + A_{m_t} n_t, &\quad z_T &= 0,\\
\partial_t n &= L_t^* n + \nabla\cdot (m_t \nabla z), &\quad n_0 &= \sigma.
\end{align*}
In particular, $z_t = \int_t^T P_{t,h}(A_{m_h} n_h)\dd h$ (up to a constant),
and $\langle z_0, \sigma \rangle = Q(-\nabla z) = \inf_q Q(q)$.

By a time--space norm completion of the square, we get
\[
Q(q) \ge \lVert q \rVert^2 - \kappa(\lVert\zeta\rVert + B\lVert q \rVert)^2
 \ge -\frac{\kappa}{1-\kappa B^2}\lVert\zeta\rVert^2.
\]
By testing $q = 0$,
\[
\inf_q Q \le B_F \lVert\zeta\rVert^2.
\]
Since $\lVert\zeta\rVert^2 \le C_0\lVert\sigma\rVert_{-s}^2$, we derive
\[
-\frac{\kappa C_0}{1-\kappa B^2}\lVert\sigma\rVert_{-s}^2 \le
 \langle z_0, \sigma \rangle \le B_F C_0 \lVert\sigma\rVert_{-s}^2.
\]

From the coercivity of $Q_0$ and the Euler--Lagrange equations,
we have $\lVert q \rVert \le B_F B \lVert\zeta\rVert / (1-\kappa B^2)$.
Thus,
\[
\int_0^T \bigl( \lVert q_t \rVert_{L^2(m_t)}^2 + \lVert n_t \rVert_{-s}^2
\bigr)\dd t
 \le C \int_0^T {\lVert \zeta_t \rVert_{-s}^2}\dd t.
\]
This holds for any $\zeta \in L^2_t\mathcal H^{-s}_0$,
and for the averaged operator $A$ with the same bounds.

\proofstep{Step~6: Differentiability in the initial measure}
Suppose now we are given two optimality systems, $(m^j, u^j)$,
for $j = 0, 1$, starting from $\nu^j$.
Set $\bar m = \frac{m^0 + m^1}{2}$,
$\bar u = \frac{u^0 + u^1}{2}$, $n = m^1 - m^0$, $z = u^1 - u^0$.
Then $(n, z)$ solves
\begin{align*}
-\partial_t z &= \bar L_t z + \bar A_t n_t, &\quad z_T &= 0,\\
\partial_t n &= \bar L_t^* n + \nabla\cdot (\bar m_t \nabla z), &\quad n_0 &
= \nu^1 - \nu^0,
\end{align*}
where $\bar A_t = \int_0^1 A_{(1-\theta)m_t^0 + \theta m_t^1}\dd\theta$ and
$\bar L_t = \Delta + (\nabla\log m_* - \nabla \bar u_t)\cdot\nabla$.
Thus, we can apply Step~5 with the weight $\bar m_t$.
If $\nu^1 = \nu^0$, then $z = 0$ by the coercivity of $Q_0$,
and uniqueness of the optimal solution follows.
In general, by the energy bounds and Duhamel's formula, we have the stability
\[
\sup_{0\le t \le T} {\lVert n_t \rVert_{-s}} + \sup_{0\le t \le T}
{\lVert z_t \rVert_{\mathcal H^{s+2-\varepsilon}/\R}}
 \le C\lVert \nu^1 - \nu^0 \rVert_{-s}.
\]
Testing the optimal drifts against each other and using Taylor's formula,
we have
\[
\bigl\lvert \chi_{*,T}(\nu') - \chi_{*,T}(\nu) - \langle u_0, \nu' - \nu
\rangle \bigr\rvert \le C\lVert \nu' - \nu \rVert_{-s}^2.
\]
This proves the first order of the envelope identity,
that is, $\delta \chi_{*,T}(\nu) = u_0$ modulo $\R$.
For the second derivative, write $J\sigma=z_0^\sigma$ for the solution
operator of Step~5 with coefficients $(L,m,A)$, allowing also the averaged
coefficients above.
Denote by $J_{\nu,T}$ the operator along the optimal flow from $\nu$.
For two such systems indexed by $j=1,2$, write
$L_j=\Delta+b_j\cdot\nabla$ and $\delta b=b_1-b_2$, and similarly for
$m,A$.
With $n_1(0)=\sigma$, $n_2(0)=\tau$, differentiating
$\langle z_1,n_2\rangle-\langle z_2,n_1\rangle$ gives
\begin{IEEEeqnarray*}{rCl}
\IEEEeqnarraymulticol{3}{l}{
\langle J_1\sigma,\tau\rangle-\langle J_2\tau,\sigma\rangle}\\
\quad&=&\int_0^T\bigl(
\langle\delta b\cdot\nabla z_1,n_2\rangle
+\langle\delta b\cdot\nabla z_2,n_1\rangle\\
&&\adjustbin+\langle\delta A\,n_1,n_2\rangle
-\langle\delta m,\nabla z_1\cdot\nabla z_2\rangle\bigr)\dd t.
\end{IEEEeqnarray*}
Here we use symmetry of $A$.
One may first test away from zero and then use continuity at zero in
$\mathcal H^s/\R$ and $\mathcal H^{-s}_0$, respectively.
In particular, $J$ is symmetric.
By Step~5,
$\lVert n_1\rVert_{L^2_t\mathcal H^{-s}}\le C\lVert\sigma\rVert_{-s}$.
The same bound holds for $\nabla z_1$ in $L^2_t\mathcal H^s$ by the backward
formula and Young's inequality, since Step~4 gives an integrable kernel
$C(1+t^{-1/2})e^{-\omega t}$ for the gain of one derivative.
Thus the algebra property of $\mathcal H^s$ gives
\[
\lVert J_1-J_2\rVert_{\mathrm{op}}
\le C\sup_t\bigl(\lVert\delta b_t\rVert_{\mathcal H^s}
+\lVert\delta m_t\rVert_{-s}+\lVert\delta A_t\rVert_{\mathrm{op}}\bigr).
\]
By the stability estimate above and uniform continuity of $A$ on the compact
space $\cP(\T^d)$ in $\mathcal H^{-s}$, the operators $J_{\nu,T}$ are
equicontinuous in $\nu$, uniformly in $T$.
For the averaged coefficients, the same estimate gives
$\bar J\to J_{\nu^0,T}$ as
$\nu^1\to\nu^0$.
Since $u_0^1-u_0^0=\bar J(\nu^1-\nu^0)$ modulo constants, this identifies
$\delta^2\chi_{*,T}(\nu)=J_{\nu,T}$
(cf.~\cite[Proposition~5.3, equation~(90)]{CardaliaguetPorrettaLongTime}).

\proofstep{Step~7: Decay of the optimality systems}
Now we can pass to $T = \infty$.
The key point is to show the exponential decay, uniformly in $T$,
of the linearized system as well as the nonlinear system.
We set $L_t = L_*$, $A_{m_t} = 0$, $q_t = 0$ after $T$,
and take the continuation of the linearized system.
Then we have optimality for every tail interval $[h, \infty)$.
We can apply Step~5 with Duhamel's formula to find
\[
\int_h^\infty {\lVert n_t \rVert_{-s}^2} \dd t
 + \sup_{t\ge h}{\lVert n_t \rVert_{-s}^2} \le C\lVert n_h \rVert_{-s}^2,
\]
where we used $g \in L^1 \cap L^2$.
We can then estimate the tail integral
$Y(h) = \int_h^\infty {\lVert n_t \rVert_{-s}^2} \dd t$ by $-C\dot Y$.
That is, $Y$ decays exponentially fast.
The mean value over $[h-1, h]$ and a backward representation of $z_h$ give,
for some $\gamma > 0$,
\[
\lVert n_h \rVert_{-s} + \lVert z_h \rVert_{\mathcal H^{s+2-\varepsilon}/\R}
 \le Ce^{-\gamma h}\lVert \sigma \rVert_{-s}.
\]
By a similar argument (using the difference system in Step~6 and the stationary
solution $(m_*, 0)$), we can show
\[
\lVert m_h^{\nu, T} - m_* \rVert_{-s} + \lVert u_h^{\nu, T}
\rVert_{\mathcal H^{s+2-\varepsilon}/\R}
 \le Ce^{-\gamma h}\lVert \nu - m_* \rVert_{-s},
\]
for $0 \le h \le T$.

\proofstep{Step~8: Mixed spatial derivatives}
The direction $\varphi\mapsto\partial_i\varphi(y)$ need not belong to
$\mathcal H^{-s}_0$.
Instead, put $\sigma_h=(\delta_{y+he_i}-\delta_y)/h$ for $h\ne0$ and
$Z(\sigma)=\lVert P_{0,\cdot}^*\sigma\rVert_{L^2(0,T;\mathcal H^{-s})}$.
The backward formula and Step~5 give
\[
\bigl\lvert\langle J_{\nu,T}\sigma,\tau\rangle\bigr\rvert
=\biggl\lvert\int_0^T\langle A_{m_t}n_t^\sigma,
P_{0,t}^*\tau\rangle\dd t\biggr\rvert
\le C Z(\sigma)Z(\tau).
\]
For $0<\delta<\varepsilon$, the embedding in Step~4 also gives
$\lVert\nabla P_{0,t}\varphi\rVert_{\mathcal C^\delta}
\le Cg(t)\lVert\varphi\rVert_{\mathcal H^s}$.
Averaging the derivative along each segment and using $g\in L^2$ yields
\[
Z(\sigma_h)\le C,\qquad
Z(\sigma_h-\sigma_k)\le C(\lvert h\rvert^\delta+\lvert k\rvert^\delta).
\]
The same estimates hold in the other variable.
Thus the mixed difference quotients of the centered kernel converge
uniformly in $(x,y,\nu,T)$ as both increments tend to zero.
Taking one direction equal to $\delta_x-m_*$ gives the first spatial
derivatives as well.
This proves continuity and~\eqref{eq:chi-mixed-bound} for $\chi_{*,T}$.

\proofstep{Step~9: The infinite-horizon value}
We can now take a limit in the value function for $T \to \infty$.
Since $(m_*,0)$ is the unique solution of the finite-horizon system with
initial data $m_*$, we have
\[
\chi_{*,T}(m_*) = 0
\]
and
\[
\delta \chi_{*,T}(m_*) = 0 \pmod \R.
\]
By Step~5 and Taylor's formula, the inequality
\[
-\frac{\kappa C_0}{2(1-\kappa B^2)}
 \lVert \nu - m_* \rVert_{-s}^2
 \le \chi_{*,T}(\nu)
 \le \frac{B_F C_0}{2} \lVert \nu - m_* \rVert_{-s}^2
\]
holds uniformly in $T$.
For $S > 0$, we have the dynamic programming inequality
\[
\chi_{*,S}(m_T^{\nu,T+S})
 \le \chi_{*,T+S}(\nu) - \chi_{*,T}(\nu)
 \le \chi_{*,S}(m_T^{\nu,T}).
\]
By Step~7 at time $T$, we have
\[
\lvert \chi_{*,T+S}(\nu) - \chi_{*,T}(\nu) \rvert
 \le C e^{-2 \gamma T} \lVert \nu - m_* \rVert_{-s}^2.
\]
Hence, $\chi_{*,T}$ converges uniformly in $\cP(\T^d)$ to a continuous limit
$\chi_*$.
For $\chi_*$, we can use the bound
\[
\lvert F_* (\nu) \rvert \le \frac12 B_F \lVert \nu - m_* \rVert_{-s}^2
\]
and Step~7 to show that
\[
\int_H^T \biggl(
 \frac12 \lVert \nabla u_t^{\nu,T} \rVert_{L^2(m_t^{\nu,T})}^2
 + \lvert F_*(m_t^{\nu,T}) \rvert\biggr) \dd t
 \le C e^{-2\gamma H} \lVert \nu - m_* \rVert_{-s}^2.
\]
On compact time intervals the bounded drifts give narrow equicontinuity
of $m^{\nu,T}$.
By Step~3 and the backward equation, the time derivatives of $u^{\nu,T}$
are bounded in $\mathcal H^{s-\varepsilon}/\R$.
Interpolation and compact embedding thus give local uniform convergence
along a subsequence in $\mathcal C^2/\R$.
The forward equation and costs on bounded intervals pass to the limit,
and the tail bound shows that the limiting trajectory attains $\chi_*(\nu)$.
Moreover, any competitor has cost at least $\chi_{*,T}(\nu)$ on $[0,T]$.
Thus, $\chi_*$ agrees with the infinite-horizon value
\[
\chi_*(\nu) = \inf_{\tilde \nu_0 = \nu} \int_0^\infty
 \biggl(\frac12 \int {\lvert b_t \rvert^2} \dd \tilde\nu_t
 + F_*(\tilde \nu_t) \biggr)\dd t
\]
where
\[
\partial_t \tilde \nu_t = L_*^* \tilde \nu_t - \nabla \cdot (\tilde \nu_t b_t).
\]

\proofstep{Step~10: Convergence of the derivatives}
By Step~7 at $h=0$, $J_{\nu,T}$ maps the unit ball of $\mathcal H^{-s}_0$
into a bounded set in $\mathcal H^{s+2-\varepsilon}/\R$.
For the Fourier projection $\Pi_K$ onto modes of length at most $K$,
symmetry therefore gives
\[
\lVert J_{\nu,T}-\Pi_K J_{\nu,T}\Pi_K\rVert_{\mathrm{op}}
\le 2\lVert (1-\Pi_K)J_{\nu,T}\rVert_{\mathrm{op}}
\le C K^{-2+\varepsilon}.
\]
The compressed operators form a bounded set in a finite-dimensional
space for each $K$, so the family is relatively compact in operator norm.
By Step~6 and Arzel\`a--Ascoli, every sequence of horizons tending to
infinity has a subsequence along which $J_{\nu,T}$ converges uniformly in
$\nu$.
Since $\delta\chi_{*,T}(m_*)=0$ modulo constants, the identity
\[
\delta\chi_{*,T}(\nu)
=\int_0^1 J_{(1-r)m_*+r\nu,T}(\nu-m_*)\dd r
\]
gives uniform convergence of the first derivatives along this subsequence.
By Step~9 we may now pass to the limit in both flat derivative identities
on every probability segment.
The limits are unique, since derivatives toward $\delta_x$ determine the
first derivative modulo constants and, applied again, determine the
centered second derivative.
Hence the whole family converges.
The bound~\eqref{eq:chi-sobolev-bound} passes to the limit, as does
\eqref{eq:chi-mixed-bound}, since Step~8 allows us to interchange the
horizon and difference quotient limits.
The first derivatives converge also in $\mathcal C^2$ by interpolation
with the uniform $\mathcal H^{s+2-\varepsilon}$ bound of Step~3.

\proofstep{Step~11: The corrector equation}
We derive the corrector equation by dynamic programming after an affine
shift of $\chi_*$.
Let
\[
\chi(\nu) = \chi_*(\nu) - \int \log m_*(x) \, (\nu - m_*)(\dd x).
\]
Then $\chi(m_*) = 0$ and $\delta \chi(m_*) = - \log m_* \pmod \R$.
With these conventions, \eqref{eq:chi-lower-bound} holds by Step~9
with~\eqref{eq:proof-torus-corrector-step-4-1} as $T \to \infty$.
Further, $\chi(\nu\vert m_*) = \chi_*(\nu)$.
Testing $\chi_{*,T}(\nu)$ in Step~2 with $b = 0$ gives
\[
F_*(\tilde \nu_t) \le B_F \mathsf{c}_s e^{-2 \rho t} \mathcal H(\nu\vert m_*)
\]
along this flow by~\eqref{eq:sobolev-pinsker} and the exponential decay of
entropy under the log-Sobolev inequality.
Since $L_*$ is reversible with respect to $m_*$,
\eqref{eq:chi-upper-bound} holds.
If $F$ is flat convex, then $Q \ge 0$,
so that $\chi$ is flat convex and $\chi_*$ nonnegative.

For $\nu\in\cP(\T^d)$ put
\[
R(\nu)=F_*(\nu)+\int\bigl(L_*\delta\chi_*(\nu,x)
-\tfrac12\lvert\nabla\delta\chi_*(\nu,x)\rvert^2\bigr)\nu(\dd x).
\]
Along a short controlled arc starting at $\nu$, its cost up to $h$ plus
$\chi_*(\tilde\nu_h)-\chi_*(\nu)$ equals
\[
\int_0^h\biggl(R(\tilde\nu_t)+\frac12\int
\lvert b_t+\nabla\delta\chi_*(\tilde\nu_t,x)\rvert^2
\tilde\nu_t(\dd x)\biggr)\dd t.
\]
Indeed, apply the flat derivative identity on each partition interval
and test the forward equation with the resulting averaged derivative.
Continuity in $\mathcal C^2$ and finite kinetic energy justify passage
to the limit, including at a singular initial law.
By concatenation the expression is nonnegative, with equality along
the optimal arc of Step~9.
Dividing by $h$ and sending $h\downarrow0$ gives $R(\nu)\le0$ on this
arc and $R(\nu)\ge0$ using the frozen drift $-\nabla\delta\chi_*(\nu)$.
Thus $R(\nu)=0$.
This is just~\eqref{eq:mf-corrector-identity}.
Upon substituting $\delta \chi_* = \delta \chi + \log m_*$,
\eqref{eq:ergodic-corrector} follows.
Finally, the $(M,0)$-regularity and all requirements of
Assumption~\ref{assu:Eq} hold since $\Osc_2 k_s \le 4 \mathsf{c}_s$ and
$\lvert \tr D^2 \chi(\nu,x,x) \rvert \le dC$.
The growth and derivative bounds in Assumption~\ref{assu:Eq} follow from (b)
and (c) and compactness of $\cP(\T^d)$.
\end{proof}

\begin{lem}[Mean-field Schrödinger bridges]
\label{lem:torus-bridge}
(a) Let $\X = \T^d$ and $s > d/2$.
Assume that $(F_t)_{t \in [0,T]}$ satisfies Assumption~\ref{assu:Cost} and,
for all $t \in [0,T]$, $\nu \in \cP(\T^d)$, $\sigma \in \mathcal H^{-s}_0$,
\[
\Osc \delta F_t(\nu,\cdot) \le 2 C_1, \quad \bigl\lvert
 \langle \delta^2 F_t(\nu),\sigma^{\otimes 2} \rangle \bigr\rvert
 \le B_F \lVert \sigma \rVert_{-s}^2.
\]
Let $m_0$ and $m_T$ be in $\cP(\T^d)$ with $\log m_0$ and $\log m_T$ in
$L^\infty(\T^d)$.
Then there is at least one finite-cost minimizer $P_{\mathrm{ref}}$
of~\eqref{eq:mf-schrodinger}.
Moreover, every such minimizer satisfies~\eqref{eq:reference-tilt} with
$\varphi_0, \varphi_T \in L^\infty(\T^d)$.

(b) Under the hypotheses of~(a), let $T \ge 2/\pi^2$.
Let $p_\tau$ denote the heat kernel of $\Delta$ in $\T^d$ at time $\tau > 0$.
Every minimizer of~\eqref{eq:mf-schrodinger} has marginals
$m_t = P_{\mathrm{ref},t}$ satisfying, for all $t \in [0,T]$,
\[
\Osc \log m_t \le \Omega_0,
\]
where
\[
\Omega_0 = \max \{\Osc \log m_0, \Osc \log m_T\}
 + \frac {3 C_1}{\pi^2} + 2 \log
 \frac {\max p_{1/\pi^2}}{\min p_{1/\pi^2}},
\]
and also~\eqref{eq:ls} with
\begin{equation}
\label{eq:torus-bridge-lsi}
\rho = 4 \pi^2 e^{-\Omega_0}.
\end{equation}
\end{lem}

\begin{proof}[Proof of Lemma~\ref{lem:torus-bridge}]
\proofstepfirst{(a) Existence and tilt representation}
The existence of a finite-cost minimizer follows by the direct method.
It thus suffices to show that the running cost is bounded and weakly continuous
along minimizing sequences.
For this, note that $P^0 = \int \text{Brownian bridge}
\dd m_0 \otimes \dd m_T$ is a competitor with $\mathcal{H}(P^0 \vert R) =
\mathcal{H}(m_0 \otimes m_T \vert R_{0,T}) < \infty$ since $p_T > 0$ is
continuous on $\T^d \times \T^d$ and since $\log m_T \in L^\infty(\T^d)$.
We have, for all $\nu \in \cP(\T^d)$,
$\lvert F_t(\nu) \rvert \le \lvert F_t(\bar \nu) \rvert + 2 C_1$, where the
right-hand side is in $L^1(0,T)$ thanks to
Assumption~\ref{assu:Cost}.
By dominated convergence, $P \mapsto \int_0^T F_t(P_t)
\dd t$ is bounded and weakly continuous on $\cP(\mathcal C([0,T];\T^d))$.
Since the relative entropy $\mathcal{H}(\cdot \vert R)$ is also lower
semicontinuous and since its sublevel sets are relatively compact,
we obtain the existence of a minimizer $P_{\mathrm{ref}}$ with marginals
$m_t = P_{\mathrm{ref},t}$.
The tilting representation is proved by showing that a minimizer also minimizes
the relative entropy with a certain reference measure that is linearized around
its own marginals, i.e., that solves the classical Schr\"odinger problem.
Let $P_{\mathrm{ref}}$ be a minimizer.
We define
\[
\bar V_t(x) = \frac 12 \bigl(\delta F_t(m_t,x) -
 \int_{\T^d} \delta F_t(m_t,y) \dd y\bigr),
\]
so that $\lvert \bar V_t \rvert \le C_1$, and the measure
\[
\frac{\dd Q}{\dd R}(x_{[0,T]}) = \frac 1 Z
 \exp \biggl(- \int_0^T \bar V_t(x_t) \dd t \biggr).
\]
Let $P$ be a competitor, with $P_0 = m_0$,
$P_T = m_T$ and $\mathcal{H}(P \vert R) < \infty$.
Let $\varepsilon \in (0,1)$.
We set $P^\varepsilon = (1-\varepsilon) P_{\mathrm{ref}} + \varepsilon P$.
According to Lemma~\ref{lem:flat-taylor},
the objective can be rewritten around $Q$ in the following way:
\[
2 \mathcal{H}(P^\varepsilon \vert R) + \int_0^T F_t(P^\varepsilon_t) \dd t =
 2 \mathcal{H}(P^\varepsilon \vert Q)
 + \int_0^T F_t(P^\varepsilon_t \vert m_t) \dd t,
\]
up to an additive constant that does not depend on $\varepsilon$,
and such that $\lvert F_t(P^\varepsilon_t \vert m_t) \rvert =
O(\varepsilon^{2})$ uniformly in $t$.
By convexity of $\mathcal{H}(\cdot \vert Q)$ and optimality of
$P_{\mathrm{ref}}$ as $\varepsilon \downarrow 0$,
it follows that $P_{\mathrm{ref}}$ actually minimizes $\mathcal{H}(\cdot
\vert Q)$ among all measures with marginals $m_0$ and $m_T$.
Write $K=\dd Q_{0,T}/\dd(m_0\otimes m_T)$.
The bounds on $p_T$, $\dd Q/\dd R$, and $\log m_T$ give $0<c\le K\le C$.
To obtain the endpoint factors, minimize over bounded $f,g$ the functional
\[
\int e^{f(x)+g(y)}\dd Q_{0,T}(x,y)-\int f\dd m_0-\int g\dd m_T.
\]
For each pair in a minimizing sequence, minimize first in $f$, giving
\[
f(x)=-\log\int K(x,y)e^{g(y)}\dd m_T(y),\qquad \Osc f\le\log(C/c).
\]
Center $f$ by opposite constant shifts of $f$ and $g$.
Minimizing next in $g$ by the analogous formula gives a uniformly bounded
pair.
A weak limit in $L^2(m_0)\times L^2(m_T)$ of a subsequence is still bounded
and minimizes by convexity and lower semicontinuity (Fatou's lemma for
strong convergence).
At the minimum, variations in $f$ and $g$ show that
$P'=e^{f(X_0)+g(X_T)}Q$ has marginals $m_0,m_T$ at the endpoints.
For every competitor $P$ with these marginals,
\[
\mathcal H(P\vert Q)=\mathcal H(P\vert P')+\mathcal H(P'\vert Q).
\]
Thus $P_{\mathrm{ref}}=P'$, and substituting $\dd Q/\dd R$ gives
\eqref{eq:reference-tilt} with bounded log factors after absorbing the
normalizing constants.

\proofstep{(b) Uniform log-Sobolev bound}
We bound $\Osc \log m_t$ uniformly in $t$.
We use the observation that according to the Holley--Stroock principle,
this estimate can be obtained by estimating two Feynman--Kac factors of $m_t$.
Let $\tau_0 = 1/\pi^2$ and define $V_r = \frac 12 \delta F_r (m_r,\cdot)$,
so that $\Osc V_r \le C_1$.
By~(i) in Lemma~\ref{lem:reference-properties}, we have,
for $T \ge 2 \tau_0$, that $m_t = h_t^- h_t^+$ with
\begin{align*}
h_t^+(x) & = \Expect_x \biggl[a_T(B_{T-t})
\exp \biggl(- \int_0^{T-t} V_{t+r}(B_r)\dd r \biggr) \biggr],\\
h_t^-(x) & = \Expect_x \biggl[ (a_0 m_0)(B_t)
\exp \biggl(- \int_0^{t} V_{t-r}(B_r) \dd r \biggr) \biggr],
\end{align*}
where $B$ is the Brownian motion on $\T^d$ with generator $\Delta$,
and $a_0, a_T$ are the endpoint factors of~\eqref{eq:reference-tilt}
from~(a).
Let $L_0 = C_1 \tau_0 + \log (\max p_{\tau_0}/\min p_{\tau_0})$.
If $t \in [\tau_0,T]$, then we can condition on $B_{\tau_0}$ and
obtain $\Osc \log h_t^- \le L_0$.
By symmetry, the same holds for $\Osc \log h_t^+$ if $t \in [0,T-\tau_0]$.
Hence, $\Osc \log m_t \le 2 L_0$ on $[\tau_0,T-\tau_0]$.
If $t \in [0,\tau_0]$, then $\Osc \log h_0^- \le \Osc \log m_0 + L_0$
since $h_0^- = m_0/h_0^+$, and so $\Osc \log m_t \le \Osc \log m_0 + 2
L_0 + C_1 \tau_0$ since the Feynman--Kac weight can change the oscillation of
$\log h_t^-$ by at most $C_1 t$.
By time reversal, we get the corresponding bound on $[T-\tau_0,T]$.
All these bounds are bounded by $\Omega_0$,
which proves~\eqref{eq:ls} with the constant~\eqref{eq:torus-bridge-lsi} thanks
to the perturbation principle~\cite{HolleyStroockLSI} and since the log-Sobolev
constant for $(\T^d,\dd x)$ is $4\pi^2$ (see,
e.g., \cite[Propositions~5.2.7 and~5.7.5]{BGLMarkov}).
\end{proof}

\section{Estimates for displacement convex costs}
\label{app:displacement-estimates}

Under the hypotheses of Section~\ref{sec:exm-displacement}, we prove
curvature bounds for the ergodic state and the coercivity and particle
estimates needed for~\eqref{eq:eb}.

\begin{lem}[Curvature of the ergodic state]
\label{lem:exm-ground-state}
The functional
\[
\frac12 \mathcal{I}(\cdot \vert \dd x) + F
\]
admits a minimizer $m_* \in \cP_2(\R^d)$.
Every minimizer has a positive $\mathcal C^3$ density with $w_* = \sqrt {m_*}$
the ground state of the operator $\mathsf H_* = -2 \Delta + V_*$,
$V_* = \delta F(m_*, \cdot)$; that is there exists $c_* \in \R$ such that
\begin{equation}
\label{eq:disp-ground-equation}
-2 \Delta w_* + V_* w_* = c_* w_*, \qquad \sqrt \lambda \, \Id
\le -\nabla^2 \log m_* \le \sqrt K \, \Id.
\end{equation}
\end{lem}

\begin{proof}[Proof of Lemma~\ref{lem:exm-ground-state}]
We first prove the existence of minimizers by the direct method.
We then derive the ground state equation and finally compare $\sqrt {m_*}$ with
a Gaussian to obtain the curvature bounds.

A minimizing sequence of the functional
$\mathcal E = \frac12 \mathcal{I}(\cdot \vert \dd x) + F$ has bounded second
moment.
Indeed, write $R^2=\int\lvert x\rvert^2\dd\nu$ and $r=(2+R)^{-1}$.
By Assumption~\ref{assu:Cost} and flat differentiation from $\delta_0$,
$F((r\Id)_\#\nu)$ is uniformly bounded since $rR\le1$.
Applying~\eqref{eq:disp-hyp} to the coupling of $\delta_0$ and $\nu$ gives
$F(\nu)\ge\lambda(1-r)R^2/2-C/r\ge\lambda R^2/4-C'$.
It follows immediately that a minimizing sequence of $\mathcal E$ has bounded
second moment and bounded Fisher information.

We also prove the lower semicontinuity of $F$.
We claim that $X \mapsto F(\Law(X))$ is convex and continuous on an atomless
$L^2$ space, and hence weakly lower semicontinuous.
Indeed, if $\nu_n \to \nu$ weakly with bounded second moment,
then Skorohod's representation yields $X_n \to X$ almost surely and therefore
weakly in $L^2$.
The assumption~\eqref{eq:disp-hyp} implies that $F$ is convex and continuous
on this space, so that $F(\nu) \le \liminf_n F(\nu_n)$.
We conclude by lower semicontinuity of the Fisher information.

The curvature of $F$ is propagated to $V_* = \delta F(m_*, \cdot)$ by
considering a perturbation of $m_*$ by a small Dirac coupling.
Indeed, if $x, y \in \R^d$ are fixed and $r \in [0,1]$,
then let $z_r = (1-r)x + ry$ and consider the couplings
\[
\pi_\varepsilon
= (1-\varepsilon)(\Id, \Id)_\# m_* + \varepsilon \delta_{(x, y)}.
\]
Then
$F(\nu_{\varepsilon, r}) = F(m_*) + \varepsilon \langle V_*, \delta_{z_r} - m_*
\rangle +o(\varepsilon)$,
where $\nu_{\varepsilon, r} = (1-\varepsilon)m_* + \varepsilon \delta_{z_r}$.
Applying~\eqref{eq:disp-hyp} to $\pi_\varepsilon$,
dividing by $\varepsilon$, and letting $\varepsilon \downarrow 0$,
we conclude that
\[
\frac\lambda2 r(1-r) \lvert y-x \rvert^2
\le (1-r) V_*(x) + r V_*(y) - V_*(z_r)
\le \frac K2 r(1-r) \lvert y-x \rvert^2.
\]
This proves that $V_*$ is $\mathcal C^{1,1}(\R^d)$.
It grows quadratically and satisfies $\lambda \Id \le \nabla^2 V_* \le K \Id$
almost everywhere.

The ground state equation is derived by testing $\mathcal E$ with
$(1-\varepsilon)m_* + \varepsilon \nu$, where $\nu$ is a finite-energy measure.
In the limit $\varepsilon \to 0$,
using the flat convexity of the Fisher information,
we see that for every such $\nu$,
$0 \le \frac12 \mathcal{I}(\nu \vert \dd x) - \frac12 \mathcal{I}(m_* \vert \dd
x) + \int V_* \dd (\nu - m_*)$.
This identity implies that $w_*$ minimizes the quadratic form
\[
2 \int {\lvert \nabla w \rvert^2} \dd x + \int V_* w^2 \dd x
\]
on the $L^2$ unit sphere.
Indeed, observe first that
$\mathcal{I}(w^2 \vert \dd x) = 4 \int {\lvert \nabla w \rvert^2} \dd x$ for
$w \in \mathcal H^1(\R^d)$ with $\lVert w \rVert_{L^2} = 1$,
so that $\frac12 \mathcal{I}(w^2 \vert \dd x) + \int V_* w^2 \dd x$ coincides
with the previous quadratic form.

Shift $V_*$ and $c_*$ by the same constant so that $V_*\ge1$.
Since $V_*(x)\to\infty$ as $\lvert x\rvert\to\infty$, the form unit ball
has uniformly small $L^2$ tails.
Local Rellich compactness thus gives compact resolvent.
The Rayleigh minimizer solves $\mathsf H_*w_*=c_*w_*$, and elliptic
regularity gives $w_*\in\mathcal C^3$ since $V_*\in\mathcal C^{1,1}$
(see~\cite[Chapters~8--9]{GilbargTrudingerElliptic}).
The Feynman--Kac kernel is strictly positive.
Hence $w_*>0$ and the ground eigenvalue is simple, since taking the
absolute value of a sign-changing ground state would strictly increase
its semigroup quadratic form at fixed norm.

The curvature bounds are proved by showing that $w_*$ is log-concave and
log-convex with respect to two Gaussian functions.
We consider all $a \in \{\sqrt\lambda, \sqrt K\}$,
and set $h_a(x) = e^{-a\lvert x\rvert^2\!/4}$.
The Gaussian ground state transform implies that
\[
e^{dat} \frac{(e^{-t \mathsf H_*} h_a)(x)}{h_a(x)}
= \Expect \exp\biggl(-\int_0^t G_a(e^{-2as}x + Z_s^a) \dd s \biggr),
\]
where $G_a(x) = V_*(x) - \frac12 a^2 \lvert x\rvert^2$ and
$Z_s^a = 2 \int_0^s e^{-2a(s-r)} \dd B_r$.
In the case $a = \sqrt\lambda$, the convexity of $G_a$ implies that the
integrand
\[
(x, \text{Gaussian path}) \mapsto e^{-\int_0^t G_a(e^{-2as}x + Z_s^a) \dd s}
\]
is log-concave, and therefore, by the Gaussian Pr\'ekopa theorem (see,
e.g., \cite{BrascampLieb}) its expectation is log-concave in $x$.
For $a = \sqrt K$, the concavity of $G_a$ implies that
\[
(x, \text{Gaussian path}) \mapsto e^{-\int_0^t G_a(e^{-2as}x + Z_s^a) \dd s}
\]
is log-convex with respect to $x$ for each path.
Therefore its expectation is log-convex with respect to $x$,
by H\"older's inequality. (The finiteness of this expectation follows from
$V_* \ge 1$ and $h_a \le 1$.)
Since $e^{c_*t} e^{-t \mathsf H_*}h_a$ converges to
$\langle h_a, w_* \rangle w_*$ in $L^2$ as $t \to \infty$,
we conclude by taking a converging subsequence (a.e.\ for a suitable
subsequence) that $w_*/h_{\sqrt\lambda}$ is log-concave and $w_*/h_{\sqrt K}$
is log-convex.
This proves~\eqref{eq:disp-ground-equation}.
\end{proof}

\begin{lem}[Coercivity and particle bounds]
\label{lem:disp-coercivity}
Let $m_*$ be as in Lemma~\ref{lem:exm-ground-state}.
Then
\begin{enumerate}[(a)]
\item For every $\nu \in \cP_2(\R^d)$,
\begin{equation}
\label{eq:disp-mf-coercivity}
\frac12 \mathcal{I}(\nu\vert m_*) + F(\nu \vert m_*)
    \ge \frac{\lambda}{2(\lambda + K)} \mathcal{I}(\nu\vert m_*).
\end{equation}
In particular, $m_*$ is the unique minimizer of
$\frac12\mathcal{I}(\cdot\vert\dd x) + F$.
\item For every $N \ge 1$, \eqref{eq:eb} holds with $F_t = F$ and $m_t = m_*$
with constants
\[
\eta_N = \frac\lambda{\lambda + 2K}, \quad M_N = \frac K{\sqrt\lambda},
\quad \Dcoer = \Dup = \frac{34dK^2}{\lambda^{3/2}}.
\]
\end{enumerate}
\end{lem}

\begin{proof}[Proof of Lemma~\ref{lem:disp-coercivity}]
\proofstepfirst{(a) Mean-field coercivity}
The idea is to interpolate between $\nu$ and $m_*$ along a stationary coupling
so that the Fisher information is convex along the interpolation,
and gains $s(1-s)\Expect{\lvert U\rvert^2}$,
where $U$ is the difference between the scores of the stationary distributions,
while $F$ gains $\frac\lambda 2 s(1-s)\Expect{\lvert \xi \rvert^2}$,
where $\xi = X - Y$ is the coupling difference, because of~\eqref{eq:disp-hyp}.
These two pieces combine together into coercivity.

We use the following notation:
\[
F_* = F(\cdot \vert m_*), \quad b_* = \nabla \log m_*, \quad \mathcal E
= \frac12 \mathcal{I}(\cdot \vert \dd x) + F, \quad \mathcal E_*(\nu)
= \frac12 \mathcal{I}(\nu \vert m_*) + F_*(\nu).
\]

Assume first that $\nu$ is a smooth positive density on $\R^d$ with globally
Lipschitz score $b_\nu = \nabla \log \nu$.
Let $\Law(X,Y)$ be the stationary coupling obtained by synchronous coupling of
stationary Langevin diffusions with invariant distributions $\nu$ and $m_*$,
respectively.
It can be constructed by time-averaging the Feller transition kernels,
using the Krylov--Bogoliubov argument.
We define $\xi = X - Y$, $U = b_\nu(X) - b_*(Y)$, $Z_s = (1-s)Y + sX$,
and $\mu_s = \Law(Z_s)$.
For fixed $s$, apply It\^o's formula to a smooth compactly supported
function of $(1-s)Y+sX$ along the stationary joint process.
Since the noise is common, this gives
$\Delta\mu_s=\nabla\cdot(\beta_s\mu_s)$ weakly, where
\[
\beta_s(Z_s)=\Expect[(1-s)b_*(Y)+sb_\nu(X)\mid Z_s].
\]
Convolve $\mu_s$ and $\beta_s\mu_s$ with the same Gaussian of variance
$\varepsilon$, obtaining $p$ and $j$.
Testing $\Delta p=\nabla\cdot j$ against a truncation of $\log p$ gives
\[
\mathcal I(p\vert\dd x)\le\int\frac{\lvert j\rvert^2}{p}\dd x
\le\int\lvert\beta_s\rvert^2\dd\mu_s
\le\Expect\lvert(1-s)b_*(Y)+sb_\nu(X)\rvert^2.
\]
Indeed, for a fixed truncation level the spatial cutoff errors vanish
since $\nabla p,j\in L^1$.
Apply Cauchy--Schwarz on the untruncated region and let the level tend
to infinity, then use conditional Jensen twice.
Lower semicontinuity gives the same bound for $\mu_s$ as
$\varepsilon\downarrow0$.
Expanding, we have
\[
\mathcal{I}(\mu_s \vert \dd x)
\le (1-s) \mathcal{I}(m_* \vert \dd x) + s \mathcal{I}(\nu \vert \dd x) - s(1
-s)\Expect{\lvert U\rvert^2}.
\]
Combining with~\eqref{eq:disp-hyp} applied to $\Law(Y,X)$, we get
\[
\mathcal E(\mu_s)
    \le (1-s) \mathcal E(m_*) + s \mathcal E(\nu) - \frac{s(1-s)} 2 \bigl(
\Expect{\lvert U\rvert^2} + \lambda \Expect{\lvert \xi \rvert^2}\bigr).
\]
Since $\mathcal E(\mu_s) \ge \mathcal E(m_*)$, we divide by $s$,
let $s \downarrow 0$, and obtain
\[
\mathcal E(\nu) - \mathcal E(m_*)
    \ge \frac12 \bigl(\Expect{\lvert U\rvert^2} + \lambda
\Expect{\lvert \xi \rvert^2}\bigr).
\]
By using the equation~\eqref{eq:disp-ground-equation},
we know that $b_*$ is $\sqrt K$-Lipschitz, so
\begin{IEEEeqnarray*}{rCl}
\mathcal{I}(\nu \vert m_*) &=& \Expect{\lvert U + b_*(Y) - b_*(X) \rvert^2}\\
&\le& \Expect \bigl(\lvert U \rvert + \sqrt K \, \lvert \xi \rvert\bigr)^2\\
    &\le& \biggl(1 + \frac K\lambda\biggr) \bigl(\Expect{\lvert U\rvert^2} +
\lambda \Expect{\lvert \xi \rvert^2}\bigr),
\end{IEEEeqnarray*}
where the last inequality follows from Cauchy--Schwarz.
It remains to observe that
\begin{equation}
\label{eq:disp-modulation}
\mathcal E(\nu) - \mathcal E(m_*) = \mathcal E_*(\nu)
= \frac12 \mathcal{I}(\nu \vert m_*) + F_*(\nu),
\end{equation}
which follows from~\eqref{eq:disp-ground-equation} and integration by parts
with radial cutoffs.
Bringing all pieces together, we get
\[
\mathcal E_*(\nu)
\ge \frac12 \bigl(\Expect{\lvert U\rvert^2} + \lambda
\Expect{\lvert \xi \rvert^2}\bigr)
    \ge \frac{\lambda}{2(\lambda + K)} \mathcal{I}(\nu \vert m_*),
\]
which is~\eqref{eq:disp-mf-coercivity}.

We have proved~\eqref{eq:disp-mf-coercivity} for smooth positive densities
$\nu$ with globally Lipschitz score,
so it remains to extend this to arbitrary $\nu \in \cP_2(\R^d)$.
Suppose that $\mathcal{I}(\nu \vert m_*) < \infty$.
Approximating $\sqrt \nu$ in
$\mathcal H^1(\R^d) \cap L^2(\lvert x \rvert^2 \dd x)$ by smooth compactly
supported functions, and adding a vanishing Gaussian tail and normalizing to
get a smooth positive density with Lipschitz score,
we find a sequence of such densities $\nu_n$ that converges to $\nu$ in $W_2$
and for which
$\mathcal{I}(\nu_n \vert \dd x) \to \mathcal{I}(\nu \vert \dd x)$.
It follows from~\eqref{eq:disp-ground-equation},
together with the quadratic growth of $V_*$,
that $\mathcal{I}(\nu_n \vert m_*) \to \mathcal{I}(\nu \vert m_*)$ and
$F_*(\nu_n) \to F_*(\nu)$.
Passing to the limit in~\eqref{eq:disp-mf-coercivity},
this yields~\eqref{eq:disp-mf-coercivity} for $\nu$.

The uniqueness of $m_*$ follows from~\eqref{eq:disp-modulation}.

\proofstep{(b) Particle bounds}
We now repeat the argument of~(a) on $\R^{dN}$.
It is not always true that $m_*^{\otimes N}$ minimizes the particle functional,
so there is an additive error term somewhere represented by the mean of $g_N$
below, and the mean-squared of $\nabla g_N$.
We will show at the end that these errors are controlled.

We write $q = m_*^{\otimes N}$, and define the potential
\[
\mathcal V_N(\x) = N F(\mu_{\x})
\]
which is $\lambda$-convex and $K$-semiconcave on $\R^{dN}$
by~\eqref{eq:disp-hyp}.
Defining $g_N(\x) = N F_*(\mu_{\x})$,
we can use the same calculations on $\mathcal V_N$ as for the individual cases,
but the only difference is now that
$g_N(\x) = \mathcal V_N(\x) - \sum_i V_*(x^i)$ up to an additive constant,
and so we have a Hessian bound
\[
(\lambda - K) \Id \le \nabla^2 g_N \le (K - \lambda) \Id.
\]

As before, suppose $\nu^N$ is a smooth positive density with Lipschitz score,
and let $(X,Y)$ be a stationary synchronous coupling of $\nu^N$ with $q$.
The same calculation as in~(a) gives
\[
\mathcal J_N(\mu_s) - \mathcal J_N(q)
\le s \bigl( \mathcal J_N(\nu^N) - \mathcal J_N(q) \bigr) - \frac{s(1 - s)} 2
\Expect \bigl( \lvert U \rvert^2 + \lambda \lvert \xi \rvert^2 \bigr),
\]
where we have defined $\xi = X - Y$,
$U = \nabla \log \nu^N(X) - \nabla \log q(Y)$, and $\mu_s = \Law(Y + s \xi)$.
Moreover, for
$\mathcal J_N(\mu) = \frac12 \mathcal{I}(\mu \vert \dd \x) + \int \mathcal V_N
\dd \mu$,
\begin{IEEEeqnarray*}{rCl}
\mathcal J_N(\mu_s) - \mathcal J_N(q)
&=& \frac12 \mathcal{I}(\mu_s \vert q) + \Expect[g_N(Y + s \xi) - g_N(Y)]\\
&\ge& s \Expect[\nabla g_N(Y) \cdot \xi] - \frac{K - \lambda} 2 s^2 \Expect
{\lvert \xi \rvert^2}.
\end{IEEEeqnarray*}
Combining these two displays, dividing through by $s$ and letting
$s \downarrow 0$, and then applying Young's inequality, we find that
\[
\frac12 \mathcal{I}(\nu^N \vert q) + \Expect_{\nu^N} g_N
\ge \frac12 \Expect {\lvert U \rvert^2} + \frac \lambda 4 \Expect
{\lvert \xi \rvert^2} - \mathsf a_N - \frac{\mathsf b_N} \lambda.
\]
Here we have used the notation
\[
\mathsf a_N = \bigl\lvert \Expect_{m_*^{\otimes N}} g_N \bigr\rvert,
\qquad \mathsf b_N = \Expect_{m_*^{\otimes N}} {\lvert \nabla g_N \rvert^2},
\]
and we will now show that these are controlled.
Also, as $\nabla \log q$ is $\sqrt K$-Lipschitz, we have
\[
\mathcal{I}(\nu^N \vert q)
\le (1 + 2 K / \lambda) \Expect(\lvert U \rvert^2 + \frac \lambda 2 \lvert \xi
\rvert^2),
\]
so we can combine the previous display to conclude
\[
\frac12 \mathcal{I}(\nu^N \vert q) + \Expect_{\nu^N} g_N
\ge \frac{\lambda}{2(\lambda + 2 K)} \mathcal{I}(\nu^N \vert q) - \mathsf a_N
- \frac{\mathsf b_N} \lambda.
\]
The same argument as in~(a) then allows us to extend this to arbitrary
$\nu^N \in \cP_2(\R^{dN})$.

Under an optimal transport coupling, $(K-\lambda)$-semiconcavity of $g_N$,
Young's inequality, and the tensorized Talagrand inequality give
\[
\Expect_{\nu^N} g_N
\le \frac K{\sqrt \lambda} \mathcal{H}(\nu^N \vert m_*^{\otimes N}) + \mathsf
a_N + \frac{\mathsf b_N}{2 \lambda}.
\]
It remains to bound $\mathsf a_N$ and $\mathsf b_N$ uniformly in $N$.

As both $\mathsf a_N$ and $\mathsf b_N$ are controlled by the bias
$J_N(\nu) - F(\nu)$ and its derivatives at $m_*$,
let us begin by computing them.
Let $\Var(\nu)$ denote the total variance of $\nu$ and define
$J_N(\nu) = \int F(\mu_{\vect y}) \, \nu^{\otimes N}(\dd \vect y)$.
For independent $Y_1, \dots, Y_N \sim \nu$, set
$\nu_j = N^{-1} \sum_{i \le j} \delta_{Y_i} + (1 - j/N) \nu$.
Expanding $F(\nu_j) - F(\nu_{j-1})$ conditionally on $Y_1, \dots, Y_{j-1}$
using~\eqref{eq:disp-regularity} gives a centered linear term and a remainder
bounded by $\frac{K}{2N^2} \int {\lvert Y_j - z \rvert^2}\, \nu(\dd z)$.
Summing over $j$ as in~\cite{CSTWeakPOC} yields
\[
\lvert J_N(\nu) - F(\nu) \rvert \le K \Var(\nu) / N,
\]
so if $v_* = \Var(m_*)$, we have
$\lvert J_N(m_*) - F(m_*) \rvert \le \frac KN v_*$.

To obtain a bound for the derivative of $J_N(\nu) - F(\nu)$, note first that
perturbing any $\nu\in\cP_2(\R^d)$ as in the proof of
Lemma~\ref{lem:exm-ground-state} shows that $\delta F(\nu,\cdot)$ is
$\lambda$-convex and $K$-semiconcave, so $DF(\nu,x)$ exists everywhere, is
jointly continuous with linear growth on bounded-$M_2$ sets, and satisfies
$\nabla_i\mathcal V_N(\vect y)=DF(\mu_{\vect y},y_i)$ for
$\vect y=(y_1,\dots,y_N)$.
Differentiating the product measure in
$J_N(\nu)=N^{-1}\int\mathcal V_N(\vect y)\,\nu^{\otimes N}(\dd\vect y)$ gives,
for independent $Y_2,\dots,Y_N\sim\nu$,
$\delta J_N(\nu,x)=\Expect[\mathcal V_N(x,Y_2,\dots,Y_N)]$, and
differentiating under the expectation yields
\[
DJ_N(\nu,x)=\Expect\biggl[DF\Bigl(\frac1N\delta_x+\frac1N\sum_{j=2}^N
\delta_{Y_j},x\Bigr)\biggr].
\]
We now define the shifted bias
$\mathcal B_N(\nu) = J_N(\nu) - F(\nu) + \frac KN \Var(\nu)$, which is
nonnegative on $\cP_2(\R^d)$, and lift functionals $A\colon\cP_2(\R^d)\to\R$
to $\tilde A(X)=A(\Law(X))$ on an atomless space $L^2(\Omega;\R^d)$.
For $A\in\{F,J_N,\Var\}$, expanding $A(\Law(X+H))-A(\Law(X))$ via $\delta A$
and using joint continuity and linear growth of $DA$ shows that $\tilde A$ is
Fr\'echet differentiable with gradient $\nabla\tilde A(X)=DA(\Law(X),X)$.
Moreover, applying~\eqref{eq:disp-hyp} to $N$-fold product couplings shows that
the lift of $J_N$ is $K$-semiconcave,
and the lifts of $-F$ and $\Var$ are $(-\lambda)$-semiconcave and
$2$-semiconcave, respectively, so the lift of $\mathcal B_N$ is
$(K - \lambda + 2 K/N)$-semiconcave, and hence $3K$-semiconcave in particular.
For any differentiable nonnegative $L$-semiconcave function $f$ on a
Hilbert space, evaluating the semiconcavity bound at
$y = x - \nabla f(x) / L$ gives $\lVert \nabla f(x) \rVert^2 \le 2 L f(x)$.
Applying this to the $3K$-semiconcave lift of $\mathcal B_N$ at $X\sim m_*$
gives
\[
\lVert D \mathcal B_N(m_*) \rVert_{L^2(m_*)}^2 \le 6 K \mathcal B_N(m_*)
\le \frac {12 K^2} N v_*.
\]
Combining this bound with $D \Var(\nu,x) = 2(x - \int y \, \nu(\dd y))$
yields
\[
\lVert DJ_N(m_*) - DF(m_*) \rVert_{L^2(m_*)}^2
\le 2 \lVert D \mathcal B_N(m_*) \rVert_{L^2(m_*)}^2 + \frac {8 K^2}{N^2} v_*
\le \frac {32 K^2} N v_*.
\]

We can now control $\mathsf a_N$ and $\mathsf b_N$.
For independent $Y_1, \dots, Y_N \sim m_*$, the expectation formula for $DJ_N$
and symmetry give
$\Expect\bigl[DF(\mu_{\vect Y},Y_i) \mid Y_i\bigr] = DJ_N(m_*,Y_i)$.
From the bias bound above,
$\mathsf a_N = N \lvert J_N(m_*) - F(m_*) \rvert \le K v_*$.
By the conditional Efron--Stein inequality and \eqref{eq:disp-regularity},
together with the derivative bound above,
\[
\mathsf b_N \le K^2 v_* + N \lVert DJ_N(m_*) - DF(m_*) \rVert_{L^2(m_*)}^2
\le 33 K^2 v_*.
\]

As $v_* \le d / \sqrt \lambda$ by Poincar\'e,
we have the claimed constants in view of $\lambda \le K$.
\end{proof}

\section{Finite-entropy diffusions}
\label{app:finite-entropy-diffusions}

We collect the properties of finite-entropy path laws used in
Sections~\ref{sec:relative-formulations}--\ref{sec:free-energetic-turnpike}.
For a tilted Brownian reference law $S$, we relate path entropy to drift
energy and construct a Markov realization of the marginal flow.
For Markov laws, Lemma~\ref{lem:relative-entropy} averages the forward
and reversed Girsanov formulas to express relative entropy in terms of
relative velocity and marginal Fisher information.
We conclude with the case of one prescribed endpoint.

Fix $s < t$ and $\X = \R^n$ or $\T^n$.
All path laws are on $\mathcal C([s,t];\X)$ with diffusion coefficient
$\sqrt 2$.
We set $\langle x \rangle_\X^2 = 1 + \lvert x \rvert^2$ if $\X = \R^n$ and
$\langle x \rangle_\X = 1$ if $\X = \T^n$.

\subsection{Brownian tilts}
\label{sec:brownian-tilts}

\begin{textassu}{Diff}[Diffusion reference]
\label{assu:Diff}
Let $W$ denote Brownian motion with generator $\Delta$ and initial distribution
$\nu^W \in \cP_2(\X)$.
We will assume that the reference law $S \in \cP_2(\mathcal C([s,t];\X))$ has
finite relative entropy with respect to $W$,
that is, $\mathcal{H}(S\vert W) < \infty$, and can be represented by
\[
\frac{\dd S}{\dd W}
= \alpha_s(X_s) \alpha_t(X_t) \exp\biggl(-\int_s^t V_r(X_r)\dd r\biggr),
\]
where $V$ is a time-measurable, space-continuous potential satisfying
$\lvert V_r(x)\rvert \le C\langle x \rangle_\X^2$ and $\alpha_s$ and $\alpha_t$
are nonnegative Borel functions which are $S_e$-almost surely finite and
positive for $e=s,t$.
\end{textassu}

We write $\sigma_r=S_r$.
A path law solves the martingale problem with drift $b$ if for every
$\psi \in \mathcal C_c^\infty(\X)$ the process
\[
\psi(X_r)-\psi(X_s)-\int_s^r(\Delta\psi+b_q\cdot\nabla\psi)(X_q)\dd q
\]
is a local martingale.
We emphasize that Assumption~\ref{assu:Diff} is stable under restriction to
subintervals and tensor product, which will be verified in the next proof.

\begin{lem}[Reference drifts and path moments]
\label{lem:reference-properties}
(i) Suppose that Assumption~\ref{assu:Diff} holds.
Then $S$ and its time reversal are nonexplosive Markov diffusions with noise
$\sqrt 2$ whose drifts are locally bounded on compact subsets of
$(s,t)\times\X$, and $\sigma_r$ has a positive $\mathcal C^1$ density for every
$s<r<t$.
Let $h^+$ be the backward Feynman--Kac factor with terminal data
$h_t^+=\alpha_t$.
Then
\[
b_r^S=2\nabla\log h_r^+,\quad v_r^S=b_r^S-\nabla\log\sigma_r,
\]
and
\[
\mathcal{H}(S\vert W)
=\mathcal{H}(S_s\vert\nu^W)+\frac14\int_s^t
\int{\lvert b_r^S\rvert^2}\dd\sigma_r\dd r.
\]
If $\sigma_r=m$ is stationary and
$\lvert\nabla\log m(x)\rvert\le C\langle x\rangle_\X$,
then $v_r^S=0$ and $b_r^S=\nabla\log m$ for almost all $r$.
On compact, interior time intervals the forward and reversed equations stopped
upon exiting a bounded spatial domain have a unique weak solution from any
starting point.
Over $[s,t]$, uniqueness holds among laws absolutely continuous with respect to
$S$ sharing the same initial distribution,
in either time direction and for the reference transition laws from
$\sigma_e$-almost every starting point.

(ii) Suppose that Assumption~\ref{assu:Diff} holds,
and $P$ is a path law with $\mathcal{H}(P\vert S)<\infty$,
$P_s,P_t\in\cP_2(\X)$, and
$\int_s^t\int{\langle x\rangle_\X^2}\dd P_r\dd r<\infty$.
Then $P\in\cP_2(\mathcal C([s,t];\X))$.
If moreover $\log\alpha_e\in L^1(P_e)$ for $e=s,t$,
then $\mathcal{H}(P\vert W)<\infty$ and
\[
\mathcal{H}(P\vert W)
=\mathcal{H}(P\vert S)+\Expect_P\biggl[\log\alpha_s(X_s)+\log\alpha_t(X_t)-
\int_s^t V_r(X_r)\dd r\biggr].
\]
\end{lem}

\begin{proof}[Proof of Lemma~\ref{lem:reference-properties}]
\proofstepfirst{(i) Reference laws}
Most of~(i) follows from the Feynman--Kac factorization of $S$:
for each interior time $r$, $\dd S/\dd W$ decomposes into a past weight and a
future weight, and since, given $X_r$,
the past and future of Brownian motion are conditionally independent,
$S$ is Markov.
For $s\le u<v\le t$, let $p_{v-u}$ be the heat kernel on $\X$ and define the
Feynman--Kac propagator
\[
K_V(u,x;v,y)
=p_{v-u}(x,y)\Expect_{W_{[u,v]}^{x,y}}
\exp\biggl(-\int_u^v V_q(X_q)\dd q\biggr),
\]
where $W_{[u,v]}^{x,y}$ is the Brownian bridge from $(u,x)$ to $(v,y)$.
Define $h_r^+(x)=\int_\X K_V(r,x;t,y)\alpha_t(y)\dd y$ for $s\le r<t$ and
$h_r^-(y)=\int_\X\alpha_s(x)K_V(s,x;r,y)\nu^W(\dd x)$ for $s<r\le t$, with
boundary data $h_t^+=\alpha_t$ and $h_s^-=\alpha_s\nu^W$ (which may be a
measure).
By Tonelli's theorem and the Markov property of $W$, $\sigma_r=h_r^-h_r^+$ for
$s<r<t$, so $\int_\X h_r^-h_r^+\dd x=1$, and $h^\pm$ satisfy the semigroup
relations $h_u^+(x)=\int_\X K_V(u,x;v,y)h_v^+(y)\dd y$ and
$h_v^-(y)=\int_\X h_u^-(x)K_V(u,x;v,y)\dd x$.

On $\T^n$, $\lvert V\rvert\le C$ gives
$e^{-C(v-u)}p_{v-u}\le K_V(u,\cdot;v,\cdot)\le e^{C(v-u)}p_{v-u}$.
On $\R^n$, decomposing $X_q$ into its linear interpolation and a centered
Brownian bridge (see~(ii) below), Jensen's inequality gives, for all
$s\le u<v\le t$,
\[
K_V(u,x;v,y)\ge p_{v-u}(x,y)\exp\bigl(-C'(v-u)(\langle x\rangle_\X^2
+\langle y\rangle_\X^2+v-u)\bigr),
\]
while the Gaussian tail of the rescaled centered bridge supremum gives, for
$0<v-u\le\delta_0(n,C)$ small,
\[
K_V(u,x;v,y)\le A_{v-u}p_{v-u}(x,y)\exp\bigl(C'(v-u)(\langle x\rangle_\X^2
+\langle y\rangle_\X^2)\bigr).
\]
Since $S_s\ll\nu^W$, $S_t\ll W_t\ll\dd y$, and $\alpha_e>0$ $S_e$-a.e., there
exist bounded sets $B_s,B_t\subset\X$ and $c>0$ with $\nu^W(B_s)>0$,
$\lvert B_t\rvert>0$, $\alpha_s\ge c$ on $B_s$, and $\alpha_t\ge c$ on $B_t$.
Integrating the lower bound on $K_V$ over $B_t$ and $B_s$ yields
$h_r^+(x)\ge e^{-C_v\langle x\rangle_\X^2}$ for $s\le r\le v<t$ and
$h_r^-(y)\ge e^{-C'_a\langle y\rangle_\X^2}$ for $s<a\le r\le t$.
Together with $\int_\X h_r^-h_r^+\dd x=1$, this shows that $h_r^\pm\in
L^1_{\mathrm{loc}}(\X)$ for every $s<r<t$.
Moreover, for $[a,v]\subset(s,t)$ and $\delta>0$ small enough, comparing the
upper bound on $K_V(r,x;r+\delta,y)$ with the lower bound on
$K_V(r-\delta,x_*;r+\delta,y)$ for $x_*$ in a fixed open ball $B_0\subset\X$
gives $K_V(r,x;r+\delta,y)\le A'_\delta e^{B_\delta\langle
x\rangle_\X^2}K_V(r-\delta,x_*;r+\delta,y)$.
Multiplying by $h_{r-\delta}^-(x_*)h_{r+\delta}^+(y)$ and integrating over
$B_0\times\X$ yields $h_r^+(x)\le e^{C_{a,v}\langle x\rangle_\X^2}$ on
$[a,v]\times\X$, and symmetrically $h_r^-(y)\le e^{C_{a,v}\langle
y\rangle_\X^2}$.

For $b-r>0$ small, substituting
$e^{-\int_r^b V_q(X_q)\dd q}=1-\int_r^b V_u(X_u)e^{-\int_u^b
V_q(X_q)\dd q}\dd u$
into the expectation
$h_r^+(x)=\Expect_{W_r^x}[e^{-\int_r^b V_q(X_q)\dd q}h_b^+(X_b)]$
gives Duhamel's formula
\[
h_r^+(x)=\int_\X p_{b-r}(x,y)h_b^+(y)\dd y-\int_r^b\int_\X
p_{u-r}(x,y)V_u(y)h_u^+(y)\dd y\dd u,
\]
and analogously for $h^-$.
Since $\lvert\nabla_x p_\tau(x,y)\rvert\le C_n\tau^{-1/2}p_{2\tau}(x,y)$, for
$b-r$ small enough that $p_{2(u-r)}$ dominates the Gaussian growth of
$V_uh_u^+$, differentiating under the integral sign shows that $h^\pm$ and
$\nabla h^\pm$ are jointly continuous on $(s,t)\times\X$, while testing
Duhamel's formula shows that
\[
\partial_r h_r^+=-\Delta h_r^++V_rh_r^+,\quad\partial_rh_r^-
=\Delta h_r^--V_rh_r^-
\]
hold weakly on $(s,t)\times\X$.
Thus $\sigma_r=h_r^-h_r^+$ has a positive $\mathcal C^1$ density for every
$s<r<t$, and the forward and reversed drifts in original time,
\[
2\nabla\log h_r^+,\qquad2\nabla\log h_r^-,
\]
are locally bounded on $(s,t)\times\X$ (see~\cite{LeonardHTransforms}).

Localized in the forward equation by a stopping time at which the path remains
in a compact subset of $(s,t)\times\X$ (where $h^+$ and $1/h^+$ are bounded and
It\^o's formula applies to $h^+$ by spacetime mollification, as $V$ is
space-continuous), the Doob $h$-transform reduces uniqueness to the uniqueness
for Brownian motion.
The same holds for the reversed time, for $h^-$.

From almost every starting point,
each strict-prefix conditional law in either direction is equivalent to
Brownian motion, via the positive ratio of Feynman--Kac factors times the
running exponential.

The predictable representation property of Brownian motion implies that the
Radon--Nikodym martingale of each absolutely continuous competing law with the
same drifts and initial value is identically $1$.
Hence, by path continuity, uniqueness extends to $[s,t]$.
By Girsanov's theorem for finite-entropy laws,
see~\cite[Theorems~1 and~2]{LeonardGirsanov},
$\mathcal H(S\vert W)$ has the claimed formula.

For $s\le a<b\le t$, consider the Brownian motion $W^{\sigma_a}$ started from
$\sigma_a$ on $[a,b]$.

Then the Radon--Nikodym derivative is
\[
\frac{\dd S_{[a,b]}}{\dd W^{\sigma_a}}
= \frac{h_b^+(X_b)}{h_a^+(X_a)} \exp\biggl(-\int_a^b V_r(X_r) \dd r\biggr)
\]
as long as $h_a^+$ and $h_b^+$ are finite and positive at the reference
endpoints.
Stopping at levels of the integrated squared drift,
applying Girsanov's theorem, and passing to the limit by lower semicontinuity,
we get
\[
\mathcal H(S_{[a,b]}\vert W^{\sigma_a})
\le \frac14 \int_a^b \int{\lvert b_r^S\rvert^2} \dd \sigma_r \dd r < \infty.
\]
By the Markov property and the Feynman--Kac formula,
$S_{[a,b]}$ satisfies Assumption~\ref{assu:Diff} with endpoint factors
$1/h_a^+$ and $h_b^+$.

By the product structure, endpoint factors multiply while potentials and
entropies add.

The time reversal $W^\leftarrow$ is a semimartingale on $[s,t]$,
even for singular $\nu^W$.
Indeed, the reversed Brownian drift $2\nabla\log W_r$ satisfies
\[
\int{\lvert\nabla\log W_r\rvert} \dd W_r \le C(r-s)^{-1/2}.
\]

The time reversal $S^\leftarrow$ has the global semimartingale decomposition
with the interior drift $2 \nabla\log h_r^-$,
since by Girsanov's theory for finite entropy,
\[
\mathcal H(S^\leftarrow\vert W^\leftarrow) =\mathcal H(S\vert W) < \infty.
\]

The result is easily verified when $\sigma_r$ is stationary, $\sigma_r = m$.
Define
\[
\psi_r = 2 \log h_r^+ - \log m.
\]
Then $\nabla\psi_r = 0$, $v_r^S = 0$, $b_r^S = \nabla\log m$.

Indeed, $\nabla\psi_r\in L^2(m)$ for almost every $r$,
by the finite drift energy and linear growth of $\nabla\log m$.
Also $\nabla\cdot(m\nabla\psi_r)=0$ by stationarity.

Testing against $\zeta_R^2T_K(\psi_r)$ with $T_K(z) = \max(-K,\min(K,z))$,
on $\R^n$ where the localization is needed, then
\begin{align*}
& \int\zeta_R^2\one_{\{\lvert\psi_r\rvert < K\}} \lvert\nabla\psi_r\rvert^2
\dd m   =
-2\int\zeta_RT_K(\psi_r)\nabla\psi_r\cdot\nabla\zeta_R \dd m  \\
& \longrightarrow
0 \quad\text{as}\quad R\to\infty,
\end{align*}
with smooth cutoff functions $\zeta_R$ where
$\lvert\nabla\zeta_R\rvert \le C/R$ (the Cauchy--Schwarz inequality is used
here).
For $K\to\infty$, $\nabla\psi_r = 0$.
On $\T^n$, we do not need to cut off.

\proofstep{(ii) Path moments and change of reference}
The pathwise moment is automatic on $\T^n$.
For $\R^n$, we argue on short intervals by bounding the exponential moments of
the bridges of $S$, and then transferring the bounds to $P$ by the entropy
inequality.

Let $W_{[a,b]}^{x,y}$ be the Brownian bridge, under which
\[
X_r = \Bigl(1-\frac{r-a}{b-a}\Bigr)x + \frac{r-a}{b-a}y + Z_r,
\]
where $Z$ is a centered Brownian bridge on $[a,b]$.
Let $S_{a,b} = \Law_S(X_a, X_b)$ be the joint law.
Then, for $S_{a,b}$-almost every $(x,y)$,
conditioning on $(X_a, X_b) = (x,y)$,
the endpoint factors cancel with respect to $W_{[a,b]}^{x,y}$,
\[
\frac{\dd S_{[a,b]}^{x,y}}{\dd W_{[a,b]}^{x,y}} =
    \frac{\exp(-\int_a^b V_r(X_r)\dd
r)}{\Expect_{W_{[a,b]}^{x,y}}\exp(-\int_a^b V_r(X_r)\dd r)}.
\]
Since $\sup_{a\le r\le b}{\lvert X_r\rvert^2}\le2(\lvert x\rvert^2+\lvert
y\rvert^2)+2\sup_{a\le r\le b}{\lvert Z_r\rvert^2}$, the numerator is bounded
by $\exp\bigl(C(b-a)(1+2\lvert x\rvert^2+2\lvert y\rvert^2+2\sup_{a\le r\le
b}{\lvert Z_r\rvert^2})\bigr)$, while the denominator is bounded below by
$\exp\bigl(-C'(b-a)(1+\lvert x\rvert^2+\lvert y\rvert^2+b-a)\bigr)$ by Jensen's
inequality.
By Brownian scaling, $(b-a)^{-1/2}\sup_{a\le r\le b}{\lvert Z_r\rvert}$ has a
Gaussian tail depending only on $n$.
So for some $\delta, \eta > 0$, $A, B < \infty$,
depending only on $n$ and the quadratic bound of $V$, we have
\[
\log\Expect_{S_{[a,b]}^{x,y}}\exp
\bigl(\eta\sup_{a\le r\le b}{\lvert X_r\rvert^2}\bigr)
    \le A + B(\lvert x\rvert^2 + \lvert y\rvert^2),
\]
when $b-a \le \delta$.
Then, by disintegrating
$\mathcal{H}(P_{[a,b]}\vert S_{[a,b]})\le\mathcal{H}(P\vert S)$ over
$(X_a,X_b)$ and applying a variational bound on the entropy,
\[
\eta\Expect_P\sup_{a\le r\le b}{\lvert X_r\rvert^2}
    \le \mathcal{H}(P_{[a,b]}\vert S_{[a,b]})
      + A + B\biggl(\int{\lvert x\rvert^2}\dd P_a + \int{\lvert y\rvert^2}\dd
P_b\biggr).
\]
By summing over a partition of $[s,t]$ whose mesh is at most $\delta$ and whose
nodes have finite second moment under $P$, this proves
\[
P \in \cP_2(\mathcal C([s,t]; \X)).
\]
Assuming additionally that $\log\alpha_e \in L^1(P_e)$,
the integrability of $V$ and $\log\alpha_e$ implies that
$\log(\dd S/\dd W) \in L^1(P)$.
This gives $\mathcal{H}(P\vert W)<\infty$ and the stated identity.
\end{proof}

\subsection{Drift perturbations}
\label{sec:drift-perturbations}

Next, we make the connection between the relative entropy and the forward drift
energy explicit and construct a Markov realization of the Fokker--Planck flow.
This is achieved by conditioning the history-dependent drift on the current
state and obtaining a Markov law with the same marginals.

\begin{lem}[Drift energy and Markov realization]
\label{lem:finite-energy}
Suppose Assumption~\ref{assu:Diff} holds and the forward drift $b^S$ is as in
Lemma~\ref{lem:reference-properties}.
\begin{enumerate}[(i)]
\item For any law $P$ with $\mathcal{H}(P\vert S)<\infty$,
there exists a predictable drift perturbation $u$ relative to $S$ such that
\begin{equation}
\label{eq:drift-entropy}
\mathcal{H}(P\vert S)=\mathcal{H}(P_s\vert S_s)+\frac14\Expect_P\int_s^t{\lvert
u_r\rvert^2}\dd r<\infty.
\end{equation}
Reversing the time, a similar identity holds.
\item Given a Borel vector field $u$ and a curve
$\nu\in \mathcal C([s,t];\cP_2(\X))$ such that
\[
\partial_r\nu_r=\Delta\nu_r-\nabla\cdot(\nu_r(b_r^S+u_r)),
\]
we further suppose that
\[
\mathcal{H}(\nu_s\vert S_s)+\int_s^t\int{\lvert u_r\rvert^2}\dd\nu_r\dd
r<\infty.
\]
Then there exists a Markov diffusion law $P\in\cP_2(\mathcal C([s,t];\X))$ with
marginals $\nu_r$, drift $b^S+u$,
and entropy satisfying~\eqref{eq:drift-entropy}.
\end{enumerate}
\end{lem}

\begin{proof}[Proof of Lemma~\ref{lem:finite-energy}]
(i) This is a known result in the case of processes with finite entropy
(see~\cite[Theorems~1 and~2]{LeonardGirsanov}),
and the uniqueness statement among absolutely continuous laws is essentially
contained in Lemma~\ref{lem:reference-properties}(i).

(ii) In the statement of this item, we only know that $u$,
but not the whole drift $b^S+u$, has finite energy.
It is also not immediate that $b^S$ is square integrable under $\nu$ near $t$.
We divide the proof into five steps.
On each strict prefix $[s,v]$ of $[s,t]$ with $v<t$, we bound $b^S+u$,
and build a realization on it.
By taking the limit $v\uparrow t$,
we establish the path-moment bound and the Markov property.

\proofstep{Step~1: Bounds on the Feynman--Kac factor}
The energy of $b^S=2\nabla \log h^+$ under $\nu$ will be bounded in Step~2
through $\log h^+$ itself.

We start by establishing quadratic bounds on $\psi_r=\log h_r^+$,
which is finite on $(s,t)\times\X$.
It satisfies
\[
(\partial_r+\Delta)\psi=V-\lvert\nabla\psi\rvert^2=V-\frac14\lvert b^S\rvert^2
\]
(understood in the local parabolic mollification sense if $V$ is only
time-measurable).
From the exponential bounds on $h^+$ established in the proof of
Lemma~\ref{lem:reference-properties}(i), we have, for all $s<a<v<t$,
\begin{align*}
&\psi_r(x)\ge -C_v\langle x\rangle_\X^2\qquad\text{for $s<r\le v$},\\
&\lvert \psi_r(x)\rvert \le C_{a,v}\langle x\rangle_\X^2\qquad\text{for } a
\le r\le v.
\end{align*}

\proofstep{Step~2: Reference drift energy under $\nu$}
We use $\psi$ to test the Fokker--Planck equation for $\nu$,
which turns the equation for $\psi$ into a bound on
$\int\lvert b^S\rvert^2\dd \nu_r\dd r$.
Namely, we show that for every $v<t$,
\[
\int_s^v\int{\lvert b_r^S+u_r\rvert^2}\dd\nu_r\dd r<\infty.
\]
Indeed, fix $[a,v]\subset(s,t)$.
In $\R^n$, we test the Fokker--Planck equation with a spacetime mollification
of $\theta_L\psi$, where $\theta_L$ is a smooth cutoff equal to $0$ outside
$B_{2L}$, with $0\le\theta_L\le1$,
$\theta_L=1$ on $B_L$ and $\lvert\Delta\theta_L\rvert\le C/L^2$,
$\lvert \nabla\theta_L\rvert^2/\theta_L\le C/L^2$.
We have
\[
(\partial_r+\Delta)\psi=V-\frac14\lvert b^S\rvert^2
\]
in $L^1_r\mathcal C_x$, locally.
Through Young's inequality, the cross terms $b^S\cdot u$ and
$(1+\psi)b^S\cdot\nabla\theta_L$ can be absorbed into
$\int_a^v\int\theta_L\lvert b^S\rvert^2\dd\nu_r\dd r$,
and the remaining cutoff errors are bounded by
$C_{a,v}\int_a^v\int_{\{L\le\lvert x\rvert\le2L\}}\bigl(\langle x\rangle_\X^2
+\lvert u_r\rvert^2\bigr)\dd\nu_r\dd r$.
Hence, $\int_a^v\int\theta_L\lvert b^S\rvert^2\dd\nu_r\dd r$ is bounded
uniformly in $L$.
Letting $L\to\infty$ (or directly testing in $\T^n$),
we obtain
\[
\int\psi_v\dd \nu_v-\int\psi_a\dd
\nu_a=\int_a^v\int\Bigl(V+\frac14 \lvert b^S\rvert^2+\frac12 b^S\cdot
u\Bigr)\dd\nu_r\dd r.
\]
And since
$\frac14\lvert b^S\rvert^2+\frac12b^S\cdot u\ge\frac18\lvert
b^S\rvert^2-\frac12\lvert u\rvert^2$,
we deduce, uniformly in $a\downarrow s$,
\[
\frac18\int_a^v\int{\lvert b_r^S\rvert^2}\dd\nu_r\dd r\le C_v\sup_{s\le r\le
t} \int{\langle x\rangle_\X^2}\dd\nu_r+\frac12\int_s^v\int{\lvert u_r\rvert^2}
\dd\nu_r\dd r,
\]
using our bounds from Step~1.

\proofstep{Step~3: Realization on strict prefixes}
Notice that the full drift has finite energy on $[s,v]$.
We will implement the above principle by first computing the entropy of $Q^v$
relative to Brownian motion and then relative to $S$.
For $v<t$, the superposition
principle~\cite[Theorem~2.5]{TrevisanSuperposition} gives a diffusion law $Q^v$
on $[s,v]$ with marginals $\nu_r$ and drift $b^S+u$.
For each $M>0$, let $\tau_M$ be the first time that
$\int_s^r{\lvert(b_q^S+u_q)(X_q)\rvert^2} \dd q$ reaches $M$.
Let $Q^{v,M}$ be $Q^v$ up to $\tau_M$ and Brownian motion after.
The drift perturbation is now of bounded quadratic variation and its Dol\'eans
exponential is a true martingale under Brownian motion $W^{\nu_s}$ from
$\nu_s$.
By Girsanov and weak uniqueness of Brownian motion,
\[
\mathcal{H}(Q^{v,M}\vert W^{\nu_s})\le\frac14\int_s^v\int{\lvert b_r^S
+u_r\rvert^2}\dd\nu_r\dd r.
\]
By lower semicontinuity of entropy and the finite-entropy Girsanov theorem
\cite[Theorems~1 and~2]{LeonardGirsanov},
we conclude
\[
\mathcal{H}(Q^v\vert W^{\nu_s})=\frac14\int_s^v\int{\lvert
b_r^S+u_r\rvert^2} \dd\nu_r\dd r<\infty.
\]
Since $\nu_s\ll\sigma_s$, we have $0<h_s^+(x)<\infty$ for $\nu_s$-almost
every $x$, and disintegrating $Q^v$ and $S_{[s,v]}$ at $X_s=x$ gives
\[
\frac{\dd S^x_{[s,v]}}{\dd W^x}=\frac{h_v^+(X_v)}{h_s^+(x)}\exp\biggl(-\int_s^v
V_r(X_r)\dd r\biggr)>0.
\]
Note that $\log(\dd S^x_{[s,v]}/\dd W^x)$ is integrable under $Q^{v,x}$,
by Step~1 and the finite conditional second moments,
so that $\mathcal{H}(Q^{v,x}\vert S^x_{[s,v]})<\infty$.
Conditioning on $X_s=x$, the finite-entropy Girsanov theorem then gives
\[
\mathcal{H}(Q^{v,x}\vert S^x_{[s,v]})=\frac14\Expect_{Q^{v,x}}\int_s^v{\lvert
u_r(X_r)\rvert^2}\dd r.
\]
Integrating against $\nu_s$, we obtain the desired formula
\[
\mathcal{H}(Q^v\vert S_{[s,v]})=\mathcal{H}(\nu_s\vert\sigma_s)+\frac14
\int_s^v\int{\lvert u_r\rvert^2}\dd\nu_r\dd r.
\]

\proofstep{Step~4: Extension to the terminal time}
Let $\hat Q^v$ be the law obtained by extending $Q^v$ to $[s,t]$ using the
transition kernel of $S$.
As $\nu_v\ll\sigma_v$, we have
\[
\mathcal{H}(\hat Q^v\vert
S)=\mathcal{H}(Q^v\vert S_{[s,v]})
\le\mathcal{H}(\nu_s\vert\sigma_s)+\frac14\int_s^t\int{\lvert u_r\rvert^2}
\dd\nu_r\dd r<\infty.
\]
A subsequence of $\hat Q^v$ converges weakly to a law $P$ on $[s,t]$ with
marginals $\nu_r$ and $\mathcal{H}(P\vert S)<\infty$ as $v\uparrow t$.
The martingale problem passes to $P$ on $[s,t)$ by approximating $b^S+u$ in
$L^1(\nu_r\dd r)$ on each $[s,w]$ for $w<t$.
By finite-entropy Girsanov theory,
the global drift perturbation of $P$ relative to $S$ is $u$.
Since $\int_s^t{\lvert b_r^S(X_r)\rvert^2}\dd r<\infty$ $S$-almost surely,
hence $P$-almost surely, we conclude that the martingale problem
and \eqref{eq:drift-entropy} hold on $[s,t]$.

\proofstep{Step~5: Path moments and the Markov property}
The uniform bound on the second moments of $\nu_r$ and
Lemma~\ref{lem:reference-properties}(ii) give
$P\in\cP_2(\mathcal C([s,t];\X))$.
By part~(i), $\mathcal{H}(\cdot\vert S)$ is affine in convex combinations of
two finite-entropy laws with the same initial law and state drift $b^S+u$.
By the strict convexity of relative entropy,
this implies that there is a unique finite-entropy law with a given initial
law and state drift $b^S+u$.
For $P$-almost every past, the conditional laws of the future given the past
and given the present both have finite entropy,
and have the same state drift $b^S+u$, by the entropy decomposition.
Thus, they are equal, which establishes the Markov property of $P$.
\end{proof}

\begin{cor}[Markovization at fixed marginals]
\label{cor:markovization}
Assume that Assumption~\ref{assu:Diff} holds.
If $Q\in\cP_2(\mathcal C([s,t];\X))$ with $\mathcal H(Q\vert S)<\infty$ then
there is a Markovian law $\bar Q$ with the same marginals as $Q$ and
$\mathcal H(\bar Q\vert S)\le\mathcal H(Q\vert S)$.
Denote by $u_r$ the predictable drift perturbation of $Q$ with respect to $S$.
Then the drift of $\bar Q$ is $b_r^S(x)+\bar u_r(x)$ with
\[
\bar u_r(x)=\Expect_Q[u_r\mid X_r=x].
\]
\end{cor}

\begin{proof}[Proof of Corollary~\ref{cor:markovization}]
We will show that the marginals of $Q$ can be realized with the Markovian drift
$b^S+\bar u$.
Set $\nu_r=Q_r$.
Then $\nu_r$ is $W_2$-continuous and solves the Fokker--Planck equation with
drift $b^S+\bar u$.
Furthermore, we have by Jensen's inequality
\[
\int_s^t\int{\lvert\bar u_r\rvert^2}\dd\nu_r\dd r
\le\Expect_Q\int_s^t{\lvert u_r\rvert^2}\dd r.
\]
Realizing $(\nu,b^S+\bar u)$ via Lemma~\ref{lem:finite-energy}(ii) and
comparing this with part~(i) completes the proof.
\end{proof}

\subsection{Relative velocities and entropy}
\label{sec:relative-velocities}

The forward and reverse Girsanov identities give two expressions for the path
relative entropy.
Their average yields the path relative entropy in terms of the relative
velocity and the Fisher information of the marginal curve.
Meanwhile, their difference is the entropy chain rule.

\begin{lem}[Time-symmetric entropy identity]
\label{lem:relative-entropy}
Suppose Assumption~\ref{assu:Diff} holds and the current velocity $v^S$ is as
in Lemma~\ref{lem:reference-properties}.

(i) Let $P$ be a Markovian law with $\mathcal{H}(P\vert S)<\infty$ and write
$\nu_r=P_r$, $h_r=\mathcal{H}(\nu_r\vert\sigma_r)$,
$g_r=\nabla\log(\nu_r/\sigma_r)$, and $w_r=b_r^P-b_r^S-g_r$.
Then $g,w\in L^2(\nu\dd r)$ and
\[
\partial_r\nu_r+\nabla\cdot\bigl(\nu_r(v_r^S+w_r)\bigr)=0.
\]
Then we have
\[
2\mathcal{H}(P\vert S)
=h_s+h_t+\frac12\int_s^t\int(\lvert w_r\rvert^2+\lvert g_r\rvert^2)\dd\nu_r\dd
r,
\]
which is invariant under the simultaneous time reversal of $P$ and $S$.
For $s\le u\le v\le t$, we have $h\in AC([s,t])$ and
\[
h_v-h_u=\int_u^v\int g_r\cdot w_r\dd\nu_r\dd r.
\]
Furthermore,
\begin{equation}
\label{eq:relative-finite-energy}
\int_s^t\biggl(\int{\lvert w_r\rvert^2}\dd\nu_r+
\mathcal{I}(\nu_r\vert\sigma_r)\biggr)\dd r\le4\mathcal{H}(P\vert S).
\end{equation}

(ii) Conversely, suppose $\nu\in \mathcal C([s,t];\cP_2(\X))$ and $w$ is a
Borel field such that $\mathcal{H}(\nu_s\vert\sigma_s)<\infty$,
the weak score $g_r=\nabla\log(\nu_r/\sigma_r)$ exists,
the continuity equation above holds, and
\[
\int_s^t\int(\lvert w_r\rvert^2+\lvert g_r\rvert^2)\dd\nu_r\dd r<\infty.
\]
Then there exists a Markovian law $P$ with marginals $\nu_r$,
drift $b^S+w+g$, and $\mathcal{H}(P\vert S)<\infty$,
and all identities in part~(i) hold.
\end{lem}

\begin{proof}[Proof of Lemma~\ref{lem:relative-entropy}]
\proofstepfirst{(i) Interior identities}
To prove the entropy identity on $(s,t)$,
we first apply the time-reversal formula on compact interior subintervals,
and then identify the endpoint entropies.
Denoting by $u^+$ and $u^-$ the forward and reversed drift perturbations of $P$
relative to $S$ using the original time index,
we have $u^\pm\in L^2(\nu\dd r)$ by Lemma~\ref{lem:finite-energy}(i).
On $[u,v]\subset(s,t)$ write $b^\pm$ for the two drifts of $P$.
For a smooth vector field $a$ compactly supported in $(u,v)\times\X$,
the sum of the forward and reversed It\^o integrals of $a$ against the
coordinate process is minus its summed quadratic covariation with that
process.
Taking expectations gives
\[
\int_u^v\int (b^++b^-)\cdot a\dd\nu_r\dd r
=-2\int_u^v\int\nabla\cdot a\dd\nu_r\dd r.
\]
Indeed the two integrals use opposite orientations and opposite ends of
each partition interval.
The identity is local and also holds in periodic coordinates.
Since $\nu_r\ll\sigma_r$ and the reference drifts sum to
$2\nabla\log\sigma_r$, this gives
$\nabla(\nu_r/\sigma_r)=(\nu_r/\sigma_r)(u^++u^-)/2$ weakly for a.e.~$r$.
Applying the chain rule to $\sqrt{\nu_r/\sigma_r+\varepsilon}$ and
letting $\varepsilon\downarrow0$ gives $g=(u^++u^-)/2$ in $L^2(\nu\dd r)$.
Then $u^\pm=g\pm w$, and thus $g,w\in L^2(\nu\dd r)$.
Writing the Fokker--Planck equation using the current velocity
$b^P-\nabla\log\nu=v^S+w$ gives the continuity equation.
On $[u,v]$, the forward and reversed Girsanov identities yield
\[
\mathcal{H}(P_{[u,v]}\vert S_{[u,v]})
=h_u+\frac14\int_u^v\int{\lvert w_r+g_r\rvert^2}\dd\nu_r\dd r
=h_v+\frac14\int_u^v\int{\lvert w_r-g_r\rvert^2}\dd\nu_r\dd r.
\]
Adding and subtracting the above two equations gives the time-symmetric entropy
identity and the chain rule on $(s,t)$.

\proofstep{Identifying the endpoint entropies}
Notice that $g\cdot w\in L^1(\nu\dd r)$ implies that $h_r$ has finite limits at
$r=s$ and $r=t$.
By data processing and the forward Girsanov identity, we have
\[
h_r\le \mathcal{H}(P_{[s,r]}\vert S_{[s,r]})
=h_s+\frac14\int_s^r\int{\lvert w_q+g_q\rvert^2}\dd\nu_q\dd q.
\]
Thus $\limsup_{r\downarrow s}h_r\le h_s$.
Combining this with the lower semicontinuity of the relative entropy gives the
reverse inequality and hence $\lim_{r\downarrow s}h_r=h_s$.
By the reversed formula, we also have $h_r\to h_t$ as $r\uparrow t$.
Therefore we can extend the two identities to $[s,t]$ and conclude that
$h\in AC([s,t])$ with~\eqref{eq:relative-finite-energy}.

\proofstep{(ii) From relative velocities to a path law}
We rewrite the continuity equation as
$\partial_r\nu_r=\Delta\nu_r-\nabla\cdot\bigl(\nu_r(b_r^S+w_r+g_r)\bigr)$.
Since $w+g\in L^2(\nu\dd r)$, Lemma~\ref{lem:finite-energy}(ii) gives the
existence of a Markov realization $P$ with $\mathcal{H}(P\vert S)<\infty$ and
relative velocity $w$.
Moreover, applying part~(i) to $P$ finishes the proof.
\end{proof}

If we only specify a single endpoint marginal,
the entropy disintegration picks out the conditional bridge of $S$ emanating
from that endpoint.

\begin{cor}[Evolution from a prescribed endpoint]
\label{cor:endpoint-evolution}
Assume Assumption~\ref{assu:Diff}.
Fix $e \in \{s,t\}$ and let $\mu$ be a measure with
$\mathcal{H}(\mu\vert \sigma_e)<\infty$, and $p= \dd \mu/\dd \sigma_e$.
Let $\dd Q=p(X_e) \dd S$.
Then $Q$ is the (unique) minimizer of $\mathcal{H}(Q\vert S)$ under the
constraint $Q_e=\mu$.
Moreover, $Q$ is a Markov law that preserves the transition kernel of $S$ away
from $e$, and $\mathcal{H}(Q\vert S)=\mathcal{H}(\mu\vert \sigma_e)$.
Denote $\nu_r=Q_r$, $h_r=\mathcal{H}(\nu_r\vert \sigma_r)$,
$i_r=\mathcal{I}(\nu_r\vert \sigma_r)$, and $g_r=\nabla\log(\nu_r/\sigma_r)$.
For $e=s$, we have
$\partial_{r} \nu_r=\Delta \nu_r-\nabla\cdot (\nu_r b_r^{S})$.
For all $s \le a \le b \le t$,
\begin{equation}
\label{eq:reference-evolution}
\begin{aligned}
  e=s: \qquad & w_r=-g_r, \qquad h_b+\int_a^b i_r\dd r=h_a,\\
  e=t: \qquad & w_r=g_r, \qquad h_a+\int_a^b i_r\dd r=h_b.
 \end{aligned}
\end{equation}
The curve $\nu$ is $W_2$-continuous if the space is $\T^n$,
or if the space is $\R^n$ and
$\sup_{s \le r \le t} \int e^{c\lvert x\rvert^2}\dd \sigma_r< \infty$ for some
$c>0$.
\end{cor}

\begin{proof}[Proof of Corollary~\ref{cor:endpoint-evolution}]
The law $\dd Q=p(X_e) \dd S$ is the unique minimizer by disintegrating
$\mathcal{H}(Q\vert S)$ over $X_e$.
It inherits the transition kernel of $S$ away from $e$.
When $e=s$, the forward drift perturbation is zero, and when $e=t$,
the reversed drift perturbation is zero,
and this gives $w=-g$ or $w=g$ respectively.
Equation~\eqref{eq:reference-evolution} then follows from
Lemma~\ref{lem:relative-entropy}.
Path continuity implies weak continuity of $\nu_r$,
and hence $\nu_r$ is $W_2$-continuous when the space is $\T^n$.
When the space is $\R^n$, we have $Q \in \cP_2(\mathcal C([s,t];\X))$ by
Lemma~\ref{lem:reference-properties}(ii) and the $W_2$-continuity of $\nu_r$ by
dominated convergence since $h_r \le \mathcal{H}(Q\vert S)=h_e$ and the
variational entropy inequality yield
\[
c \int {\lvert x\rvert^2} \dd \nu_r
\le h_e+ \log \int e^{c\lvert x\rvert^2} \dd \sigma_r.
\qedhere
\]
\end{proof}

\sloppy
\printbibliography
\end{document}